\documentclass[11pt,a4paper]{article}
\usepackage[margin=29mm]{geometry}
\usepackage{tikz}
\usepackage{tikz-cd}
\usepackage{amsmath,amssymb,amsthm,booktabs,mathtools,mathrsfs}
\usepackage{Symbols}
\usepackage{PrymSymbols}
\usepackage[hidelinks]{hyperref}
\theoremstyle{plain}
\newtheorem{theorem}{Theorem}[section]
\newtheorem{lemma}[theorem]{Lemma}
\newtheorem{proposition}[theorem]{Proposition}
\newtheorem{corollary}[theorem]{Corollary}
\newtheorem{mainthm}{Theorem}

\theoremstyle{definition}
\newtheorem{definition}[theorem]{Definition}
\theoremstyle{remark}
\newtheorem*{remark}{Remark}

\title{Cyclic Triple Covers of Elliptic Curves\\and a Hermitian Modular Fourfold~I:\\The Prym Map}
\author{NAKANO Ryunosuke\\
	\small\href{mailto:nakano.ryunosuke.i3@elms.hokudai.ac.jp}{\texttt{nakano.ryunosuke.i3@elms.hokudai.ac.jp}}}
\date{}
\begin{document}
\maketitle

\begin{abstract}
	We study smooth cyclic triple covers of a complex elliptic curve that are branched at four points.
	Both the elliptic curve and the four branch points vary.
	We show that the polarized Prym variety with its induced automorphism determines the cover with its chosen deck generator.
	Moreover, the Prym map identifies the coarse moduli space of these covers with the complement of an irreducible divisor in a Hermitian modular fourfold.
	On a dense open subset of the moduli space, we recover the elliptic curve in Hesse form from three lines whose coefficients are values of theta functions on the Prym variety.
	These lines also recover the branch divisors and the cube root that defines the cover.
\end{abstract}

\section{Introduction}
The classical Torelli theorem recovers a smooth projective complex curve from its canonically polarized Jacobian \cite[Thm.~12.1, p.~202]{MilneJV}.
For a finite cover \(f\colon C\to E\), the Prym variety \(P=(\ker\Nm_f)^0\) is the identity component of the kernel of the norm \(\Nm_f\colon \Jac(C)\to\Jac(E)\).
For some cyclic covers of degree four of the complex projective line, theta constants associated with periods of Prym varieties give the inverse of the period map explicitly \cite[Thm.~1.1, p.~1278]{MT}\cite[Thm.~3.1, p.~27]{MN}.
For these covers, the Prym variety is that of the double cover \(C\to C/\langle\sigma^2\rangle\), where \(\sigma\) generates the deck group of the cover \(C\to\PP^1\).
The covers in \cite[Thm.~1.1, p.~1278]{MT} are branched at eight points, and for a suitable choice of \(\sigma\), the local monodromy at each of these points is \(\sigma\). It is shown there that automorphic forms built from these theta constants recover the eight branch points up to projective transformations.
These forms give the inverse of the period map on a ball quotient of dimension five.
The covers in \cite[(2.3), Def.~2.2 and Prop.~2.2, p.~7]{MN} are cyclic covers of degree four of the complex projective line that are branched at six points and given by the fourth roots of square-free quintic polynomials.
A M\"obius transformation sends three of the six branch points to \(0\), \(1\) and \(\infty\). It is shown in \cite[Thm.~3.1, p.~27]{MN} that the other three are then expressed by ratios of these theta constants on a ball quotient of dimension three.

In both papers, the covers are covers of the projective line, which has no moduli, and only their branch points vary.
Our starting point is to extend these reconstructions to cyclic covers of an elliptic curve \(E\).
Unlike the projective line, \(E\) has moduli, and it varies together with the branch points.
For such a cover, \(P\) is also the complementary abelian subvariety of \(f^*\Jac(E)\) with respect to the principal polarization of \(\Jac(C)\), where \(f^*\colon \Jac(E)\to\Jac(C)\) is the pullback.
Addition gives an isogeny from \(f^*\Jac(E)\times P\) onto \(\Jac(C)\).
We ask whether \(P\), with its polarization and the action of the deck group, still determines the elliptic curve and the cover, and in particular where the information on \(E\) remains in these data.
For double covers of elliptic curves with at least six branch points, the Prym map is studied in \cite[arXiv version, Thm.~1.1, p.~1]{MarcucciNaranjo} and \cite[Thm.~1.2, p.~545]{Ikeda}.
For double covers of curves of positive genus with at least six branch points, the Prym map is studied in \cite[arXiv version, Thm.~1.1, p.~2]{NO}.
For unramified cyclic triple covers of curves of genus four, the Prym map is studied in \cite[Main Theorem, p.~63]{Faber}.

In this paper, we study cyclic triple covers of complex elliptic curves branched at four points.
We fix a generator \(\sigma\) of the deck group.
The automorphism \(\rho=\sigma^*|_P\) of \(P\) has order three and preserves the polarization \(\lambda\) induced by the principal polarization of \(\Jac(C)\).
The local monodromy of \(f\) at a branch point is \(\sigma^m\) for some \(m\in\{1,2\}\), and we call \(m\) the exponent of the branch point. Two of the branch points, \(p_1\) and \(p_2\), have exponent one, and the other two, \(q_1\) and \(q_2\), have exponent two.
We set \(D_1=[p_1]+[p_2]\) and \(D_2=[q_1]+[q_2]\).
The cover is specified by a cube root \(L\) of \(\OO_E(D_1+2D_2)\).
The fourfold \(P\) has polarization type \((1,1,1,3)\), and the periods of \((P,\lambda,\rho)\) lie in the Hermitian symmetric domain \(I_{2,2}\).
Let \(\HH\) be the coarse moduli space of these covers with a chosen generator, where the points of \(D_1\) and those of \(D_2\) are not ordered.
The Prym map \(\PPm\colon \HH\to\AAp=\Gamma\backslash I_{2,2}\) sends a cover to the isomorphism class of \((P,\lambda,\rho)\), where \(\Gamma\) is the unitary group of the Hermitian lattice over \(\ZZ[\omega]\) in Section~\ref{sec:spaces} and \(\omega=(-1+\sqrt{-3})/2\).
For branched cyclic triple covers of elliptic curves, four branch points give the first case in which the family and its period domain have the same dimension, namely \(\dim\HH=\dim I_{2,2}=4\).
The codifferential of the Prym map is described in \cite[Thm.~3.3, (19), p.~165]{FT}, and for the covers in \(\HH\) it is surjective at a general cover by \cite[v2, Thm.~5.2, p.~17]{VS}.
In Section~\ref{sec:periods}, we determine the rank of the codifferential and show that the Prym map is dominant (Proposition~\ref{prop:prym-codifferential}).
It remains to determine whether the Prym map is injective and which periods occur.

To find \(E\) in the data \((P,\lambda,\rho)\), we use theta sections on \(P\).
The symmetric theta line bundle on \(P\) that induces \(\lambda\) and is fixed by \(\rho\) has three independent sections.
In Section~\ref{sec:torelli}, we pair these sections with the three coordinates of the embedding of \(E\) as a plane cubic curve.
We show there that the values of these sections at a fixed point of \(\rho\) outside their common zero locus are the coefficients of a line in the plane of this embedding.
In Section~\ref{sec:inverse}, we recover \(E\) in Hesse form together with the cover from three such lines, on a dense open subset of \(\HH\).
In Section~\ref{sec:open}, we use this reconstruction to show that the Prym map is birational.
In Section~\ref{sec:locus}, we determine the image of the Prym map by degenerations of the cover.
When \(E\) degenerates to an irreducible curve with one node and the cover is totally ramified over the node, the limit of the Prym varieties is still an abelian variety.
These limits give points of \(\AAp\), and the closure of the set of these points is the divisor \(D_9\) defined in Section~\ref{sec:locus}.

\begin{mainthm}\label{th:main}
	The Prym map induces an isomorphism of complex algebraic varieties
	\[
		\HH \ \simeq\ \AAp- D_9 .
	\]
	The divisor \(D_9\) is irreducible. Its closure in the Baily--Borel compactification \(\AAp^*\) is \(\AAp^*-\PPm(\HH)\).
\end{mainthm}

The inverse of this isomorphism is explicit.
We set \(a=L(-D_2)\in\Pic^0(E)\), \(b_1=p_1-q_1\) and \(b_2=p_1-q_2\).

\begin{mainthm}\label{th:inverse}
	On a dense open subset of \(\HH\), the three points \(V_0,V_1,V_2\) of the dual projective plane given by \eqref{eq:three-rows} determine the base curve \(E\) as the Hesse cubic \(E_k\) of parameter \(k\) given by \eqref{eq:hesse-inverse}. The lines defined by \(V_0,V_1,V_2\) meet \(E_k\) in points that give \(a\), \(b_1\) and \(b_2\), and these give the four branch points and the cube root \(L\) by \eqref{eq:recover}. Equation~\eqref{eq:cover-equation} gives the cover with its generator. The construction uses a symplectic basis of \(E[3]\), an ordering of the two points in each of \(D_1\) and \(D_2\), and points \(u_j\in E\) with \(3u_j=b_j\) for \(j=1,2\). Up to isomorphism, the cover with its generator does not depend on these choices.
\end{mainthm}

The lines defined by \(V_0,V_1,V_2\) in Theorem~\ref{th:inverse} also underlie the results of the sequel \cite{PartII}. There, five Hermitian theta constants give the coefficients of two of these lines. These theta constants give the \(j\)-invariant of \(E\) and a modular form of weight \(108\) whose nonvanishing locus is the image of the Prym map. The sequel also compares the theta sections that give these lines with elliptic theta functions, and this comparison gives the square of one of these theta constants in terms of periods.

\section{Cyclic Covers and Prym Varieties}\label{sec:spaces}
In this section, we construct \(\HH\) and the Prym map \(\PPm\).

\par\smallskip\noindent\textbf{Notation and conventions.}
For a polarized abelian variety of dimension \(g\), we take a basis \(\gamma=\Transpose{(A_1,\ldots,A_g,B_1,\ldots,B_g)}\) of the first homology with integral coefficients as a column and a basis \(\eta=(\eta_1,\ldots,\eta_g)\) of holomorphic differentials as a row.
For a polarization of type \(\Delta=\diag(d_1,\ldots,d_g)\), we choose the basis so that the alternating form of the polarization has the following pairings and matrix
\[
	A_j\cdot B_k=-d_j\delta_{jk},\qquad \mathcal J_\Delta=\begin{pmatrix}0&-\Delta\\ \Delta&0\end{pmatrix}.
\]
The period matrix \(\Pi\) with entries \(\Pi_{jk}=\int_{\gamma_j}\eta_k\) has \(2g\) rows. By the Riemann bilinear relations, the lower block of \(\Pi\) is invertible. We normalize this block to the identity matrix \(I_g\) of size \(g\) and denote the resulting matrix again by \(\Pi\). An identity matrix whose size is clear is also denoted by \(I\). Then we have \(\Pi=\binom{\tau}{I_g}\) with \(\Delta^{-1}\tau\in\mathfrak S_g\), where \(\mathfrak S_g\) denotes the Siegel upper half-space of degree \(g\).
A change \(\gamma'=M\gamma\) of such a basis satisfies
\[
	M\mathcal J_\Delta\Transpose M=\mathcal J_\Delta.
\]
For \(M=\left(\begin{smallmatrix}A_M&B_M\\C_M&D_M\end{smallmatrix}\right)\), we have \(M\Pi=\binom{A_M\tau+B_M}{C_M\tau+D_M}\), and the normalization of the lower block of \(M\Pi\) replaces \(\tau\) by \((A_M\tau+B_M)(C_M\tau+D_M)^{-1}\).

\subsection{Covers with a chosen generator}

Let \(f\colon C\to E\) be a cyclic triple cover branched at four points, and let \(\sigma\) be a generator of its deck group. We denote the exponents of the four branch points by \(m_j\in\{1,2\}\). We lift the two standard generators of \(\pi_1(E)\) to the fundamental group of \(E\) minus the four branch points. The commutator of these lifts is a product of loops about the four branch points. Since the deck group is abelian, the monodromy sends this commutator to the identity, and hence we have \(\prod_j\sigma^{m_j}=1\). Since \(\sigma\) has order three and \(m_j\in\{1,2\}\), we have \(3\mid\sum m_j\) and \(4\le\sum m_j\le8\). Hence we have \(\sum_jm_j=6\), and there are two branch points of each exponent. We denote the sums of the points of exponents one and two by \(D_1=[p_1]+[p_2]\) and \(D_2=[q_1]+[q_2]\), respectively. Since \(\deg(D_1+2D_2)=6\) and multiplication by three on \(\Pic^0(E)\) is surjective, the cube roots of \(\OO_E(D_1+2D_2)\) exist.

For comparison, let \(n^{(j)}\) be the number of branch points of exponent \(j\) for \(j=1,2\), and suppose that \(n^{(1)}+n^{(2)}>0\). The Riemann--Hurwitz formula gives \(g(C)\), and the computation of \(f_*\OO_C\) in the proof of Lemma~\ref{lem:prym-polarization} gives the dimensions of the eigenspaces of \(\sigma^*\) on \(H^0(C,\omega_C)\):
\[
	g(C)=n^{(1)}+n^{(2)}+1,\quad
	(\dim H^0(\omega_C)_{\bar\omega},\dim H^0(\omega_C)_\omega)
	=(d,2d-n^{(2)}),\quad d=\frac{n^{(1)}+2n^{(2)}}{3}.
\]
By varying \(E\) and the branch points modulo translation, we obtain \(1+n^{(1)}+n^{(2)}-1=n^{(1)}+n^{(2)}\) parameters. Up to exchanging the generator, the following table lists the first three cases. Its last two columns show that the family of covers and its period domain have the same dimension for \(n^{(1)}+n^{(2)}=4\).
\[
	\begin{array}{c|c|c|c|c}
		n^{(1)}+n^{(2)} & (m_j) & (d,2d-n^{(2)})& \dim\text{ family of covers}&\dim I_{d,\,2d-n^{(2)}}\\ \hline
		2&(1,2)&(1,1)&2&1\\
		3&(1,1,1)&(1,2)&3&2\\
		4&(1,1,2,2)&(2,2)&4&4
	\end{array}
\]

\begin{definition}
	An object consists of a smooth projective curve \(E\) of genus one, divisors \(D_1\) and \(D_2\) on \(E\), a line bundle \(L\) on \(E\) and an isomorphism \(\phi\colon L^{\otimes3}\simeq\OO_E(D_1+2D_2)\). Here \(D_1\) and \(D_2\) are sums of two points, and these four points are distinct.
	Let \(s\) be the section of \(L^{\otimes3}\) that \(\phi\) identifies with the canonical section of \(\OO_E(D_1+2D_2)\). The normalization of the curve \(w^3=s\) in the total space of \(L\) is the cover \(f\colon C\to E\), and the generator \(\sigma\) is given by \(\sigma^*w=\omega w\).
	An isomorphism of objects is an isomorphism of the base curves taking each divisor and the cube root to its counterpart, together with an equivariant isomorphism of the covers over this isomorphism of the base curves.
\end{definition}
If \(\phi'=c\phi\) with \(c\in\CC^\times\), then the section \(s\) becomes \(c^{-1}s\), and for any cube root of \(c^{-1}\), the multiplication of \(w\) by this cube root equivariantly identifies the covers given by the two equations.
An object carries neither an origin nor an ordering of the points of either \(D_1\) or \(D_2\). For the canonical section \(s_{D_2}\) of \(\OO_E(D_2)\), the section \(w'=w^2/f^*s_{D_2}\) of the pullback of \(L^2(-D_2)\) satisfies \((\sigma^{-1})^*w'=\omega w'\), and \(\Div(s^2/s_{D_2}^3)=2D_1+D_2\) gives \((L^2(-D_2))^{\otimes3}\simeq\OO_E(2D_1+D_2)\). Thus, if we replace \(\sigma\) by \(\sigma^{-1}\), then \(D_1\) and \(D_2\) are interchanged and the cube root becomes \(L^2(-D_2)\).

We temporarily choose \(q_1\) as the origin, identify \(E=\Pic^0(E)\) by the Abel map with base point \(0\), and set \(a=L(-D_2)\) and \(b_j=p_1-q_j\).
Since \(L^3\simeq\OO_E(D_1+2D_2)\), we have \(3a=p_1+p_2-q_2\) in the group law of \(E\). Hence we have
\begin{equation}\label{eq:recover}
	q_1=0,\quad p_1=b_1,\quad q_2=b_1-b_2,\quad p_2=3a-b_2,\quad
	L=\OO_E(D_2)\otimes\OO_E([a]-[0]).
\end{equation}
Let \(\mathcal E\to Y(3)\) be the universal elliptic curve over the connected modular curve \(Y(3)\) of full symplectic level three. For covers with a full symplectic level structure of level three on \(E\) and an ordering of each pair of branch points with the same exponent, the coordinates \((a,b_1,b_2)\) lie in \(\mathcal E^3_{/Y(3)}\). Then \eqref{eq:recover} and its inverse identify the space of these covers with the open subset \(S\) of \(\mathcal E^3_{/Y(3)}\) on which the four points \(q_1\), \(p_1\), \(q_2\) and \(p_2\) given by \eqref{eq:recover} are pairwise distinct. Since the projection of \(\mathcal E^3_{/Y(3)}\) to the irreducible curve \(Y(3)\) is smooth and open with irreducible fibers, the nonempty open subset \(S\) is smooth of dimension \(1+3\) and irreducible by \cite[Prop.~3.24, p.~76]{GW}. The changes of the basis of \(E[3]\) and of the orderings give
\[
	S\longrightarrow S/(\mathrm{SL}_2(\FF_3)\times\mathrm{Sym}_2\times\mathrm{Sym}_2)=\HH .
\]
The interchange of \(p_1\) and \(p_2\) and that of \(q_1\) and \(q_2\) send \((b_1,b_2)\) to \((3a-b_2,3a-b_1)\) and \((b_2,b_1)\), respectively, and fix \(a\). For the second interchange, the new origin is the old \(q_2\), and we have \((p_1-q_2)-(q_j-q_2)=p_1-q_j\) in the original group law.
We use this finite quotient as the coarse moduli space \(\HH\) throughout, and we denote the group \(\mathrm{SL}_2(\FF_3)\times\mathrm{Sym}_2\times\mathrm{Sym}_2\) by \(H_S\). By the proof of Lemma~\ref{lem:affine}, the space \(S=\Spec R\) is affine, and so is \(\HH=S/H_S=\Spec R^{H_S}\), where \(R^{H_S}\) is a finitely generated \(\CC\)-algebra by \cite[Prop.~1.1(i), pp.~1--2]{Mustata}. Since \(S\) is smooth, \(R\) is normal. Hence the invariant ring \(R^{H_S}\) is also normal. Thus \(\HH\) is a normal separated irreducible variety of finite type. Two points of \(S\) with isomorphic covers differ by a change of the basis of \(E[3]\) and by relabeling the branch points, and the isomorphism of the covers rescales \(w\) in \(w^3=s\). Since \(H_S\) is finite, the points of \(\HH\) are the orbits of \(H_S\) on \(S(\CC)\). Thus the map sending a point of \(S\) to its cover induces a bijection from \(\HH(\CC)\) onto the set of isomorphism classes of covers with a chosen generator.

\begin{definition}
	We set \(P=(\ker\Nm_f)^0\) and \(\rho=\sigma^*|_P\). For the inclusion \(i\colon P\hookrightarrow\Jac(C)\), we set \(\lambda=i^\vee\lambda_{\Jac(C)}i\). A point of \(\AAp\) is an isomorphism class of triples \((P,\lambda,\rho)\). An isomorphism between two such triples is an isomorphism of abelian varieties \(u\colon P\to P'\) satisfying \(u^\vee\lambda'u=\lambda\) and \(u\rho=\rho'u\). We require that \(\rho^2+\rho+1=0\) and \(\rho^\vee\lambda\rho=\lambda\), that \(\lambda\) have type \((1,1,1,3)\), and that the eigenvalues \(\omega\) and \(\bar\omega\) of \(\rho\) on \(T_0P\) each have multiplicity two.
\end{definition}

\begin{lemma}\label{lem:prym-polarization}
	Let \(f\colon C\to E\) be the cyclic triple cover given by \((E,D_1,D_2,L,\phi)\), with the chosen generator \(\sigma\). The kernel of \(\Nm_f\) is connected and equals \(P\), and the polarization on \(P\) has type \((1,1,1,3)\) with kernel \(f^*E[3]\). We set \(M=L\) and \(N=L^2(-D_2)\). A trivialization of \(\omega_E\) identifies the \(\bar\omega\)- and \(\omega\)-eigenspaces of \(\sigma^*\) on \(H^0(C,\omega_C)\) with \(H^0(E,M)\) and \(H^0(E,N)\), respectively, and both spaces have dimension two.
\end{lemma}
\begin{proof}
	By the Riemann--Hurwitz formula, we have \(g(C)=5\). To see that \(\ker\Nm_f\) is connected, we first show that \(f^*\) is injective on \(\Pic^0(E)\). If \(f^*\epsilon=0\) for \(0\ne\epsilon\in\Pic^0(E)\), then \(3\epsilon=\Nm_f f^*\epsilon=0\). Since \(C\) is connected and proper, a trivialization of \(f^*\epsilon\) can be rescaled so that its cube is the pullback of a trivialization of \(\epsilon^3\). Then \(f\) factors through the connected \'etale cover \(E'=\Spec_E(\OO_E\oplus\epsilon^{-1}\oplus\epsilon^{-2})\to E\) of degree three, and \(C\to E'\) has degree one. This contradicts the ramification of \(f\) at \(p_1\). Hence \(f^*\) is injective on \(\Pic^0(E)\). Under the canonical principal polarizations, we have \((f^*)^\vee=\Nm_f\) by taking the duals of both sides of the equality in \cite[\S11.4, (2), p.~337]{BL}. If we dualize the inclusion \(f^*E\subset J=\Jac(C)\), we obtain the exact sequence
	\[
		0\longrightarrow (J/f^*E)^\vee\longrightarrow J
		\xrightarrow{\Nm_f}E\longrightarrow0 .
	\]
	In particular, the kernel \((J/f^*E)^\vee\) of \(\Nm_f\) is connected, and we have \(P=\ker\Nm_f\) and \(\dim P=5-1=4\). The complementary abelian subvariety \(P^\perp\) of \(P\) with respect to the principal polarization is \(f^*E\). The restriction of the principal polarization to \(P\) has kernel \(P\cap P^\perp\) by \cite[Cor.~12.1.4, p.~368]{BL}, and hence we have
	\[
		K=P\cap f^*E=f^*(E[3])\simeq(\ZZ/3)^2 .
	\]
	The elementary divisors \(d_j\) of the polarization on \(P\) satisfy \(d_1\mid d_2\mid d_3\mid d_4\) and \((\prod_jd_j)^2=|K|=9\). Hence we have \((d_1,d_2,d_3,d_4)=(1,1,1,3)\). To determine the eigenspaces of \(\sigma^*\) on \(H^0(C,\omega_C)\), we compute \(f_*\OO_C\). Let \(v\) be a branch point, and let \(m\in\{1,2\}\) be the coefficient of \([v]\) in \(D_1+2D_2\). For a local section \(g\) of \(L^{-j}\) near \(v\), the valuation of \(gw^j\) at the point of \(C\) over \(v\) is \(3\ord_v(g)+jm\). Hence \(gw^j\) is regular at the point over \(v\) if and only if \(\ord_v(g)\ge-\lfloor jm/3\rfloor\). For \(j=0,1,2\), the values of \(\lfloor jm/3\rfloor\) are \((0,0,0)\) at \(m=1\) and \((0,0,1)\) at \(m=2\), and we obtain the first equality in
	\[
		f_*\OO_C=\OO_E\oplus L^{-1}\oplus L^{-2}(D_2),\qquad
		f_*\omega_C=(f_*\OO_C)^\vee\otimes\omega_E,
	\]
	and duality for the finite morphism \(f\) gives the second. After \(\omega_E\) is trivialized, duality replaces the character of \(\sigma^*\) on each summand of \(f_*\OO_C\) by its inverse, and we obtain the decomposition into eigenspaces of \(\sigma^*\)
	\[
		H^0(C,\omega_C)=H^0(E,\omega_E)\oplus H^0(M)_{\bar\omega}\oplus H^0(N)_\omega.
	\]
	Since \(\deg M=6/3=2\) and \(\deg N=2\deg L-2=2\), we have \(h^0(M^{-1})=h^0(N^{-1})=0\), and the Riemann--Roch theorem gives \(h^0(M)=\deg M=2\) and \(h^0(N)=\deg N=2\).
\end{proof}

\begin{definition}
	The integral lattice \(\Lambda\) is \(\ZZ[\omega]^4\) with the Hermitian form \(H\) and the alternating form \(e\) given by
	\[
		H=(1)\oplus(-1)\oplus
		\begin{pmatrix}0&1-\omega\\1-\bar\omega&0\end{pmatrix},\qquad
		e(x,y)=2\Im(\Transpose{\bar x}Hy)/\sqrt3 .
	\]
\end{definition}
To compare \(H\) with intersection numbers, we express the Hermitian form \(h(x,y)=\Transpose{\bar x}Hy\) on \(\Lambda\) in terms of \(e\). For \(x\) and \(y\) in \(\Lambda\), we have \(h(x,y)\in\ZZ[\omega]=\ZZ\oplus\ZZ\omega\), since the entries of \(H\) lie in \(\ZZ[\omega]\). Comparison of the coefficients of \(\omega\) in \(h(x,y)\) and in \(h(x,\omega y)=\omega h(x,y)\) with the definition of \(e\) gives
\[
	h(x,y)=e(x,\omega y)+(1+\omega)e(x,y).
\]
We give \(H_1(P,\ZZ)\) the structure of a \(\ZZ[\omega]\)-module by letting \(\omega\) act as \(r=\sigma_*^{-1}\). On classes of divisors of degree zero on \(C\), the pullback \(\sigma^*\) sends the class of each divisor to the class of its image under \(\sigma^{-1}\). Thus we have \(\rho_*=r\) on \(H_1(P,\ZZ)\subset H_1(C,\ZZ)\). In Section~\ref{sec:marking}, we parametrize the periods of \((P,\lambda,\rho)\) by the plane in \(\CC^4\) on which \(H\) is negative definite and which is annihilated by the \(\omega\)-eigenspace of \(\rho^*\) on \(H^{1,0}(P)\). The period domain is
\[
	I_{2,2}=\{V\in\Gr(2,\CC^4):h|_V<0\},\qquad \dim_\CC I_{2,2}=2(4-2)=4 .
\] We set \(\Gamma=\mathrm U(H,\ZZ[\omega])\). In a basis of \(\CC^4\) in which \(H\) is \(\diag(1,1,-1,-1)\), we have
\[
	I_{2,2}\simeq\mathrm U(2,2)/(\mathrm U(2)\times\mathrm U(2)).
\]
This domain is connected and smooth. The group \(\Gamma\) is discrete in \(\mathrm U(H,\CC)\), and the stabilizer of a negative plane is conjugate to the compact subgroup \(\mathrm U(2)\times\mathrm U(2)\). Hence \(\Gamma\) acts properly discontinuously on \(I_{2,2}\) with finite stabilizers by \cite[Props.~2.4--2.5, pp.~26--27]{MilneMF}, and \(\AAp=\Gamma\backslash I_{2,2}\) is irreducible and normal. The algebraic structure on \(\AAp\) is that of the component parametrizing the triples \((P,\lambda,\rho)\), or equivalently that of the interior of the Baily--Borel compactification \(\AAp^*\) \cite[Thm.~10.11, p.~523]{BB}.
Let \(\pi_S\colon \mathcal E_S=\mathcal E\times_{Y(3)}S\to S\) be the pullback of the universal elliptic curve, and let \(o\) be its zero section. Since \(\pi_S\) is smooth and projective and its geometric fibers are connected curves of genus one, we have \(\pi_{S*}\OO=\OO_S\) by \cite[III, Cor.~12.9, pp.~288--289]{Hartshorne}, and this holds after every base change by \cite[III, Props.~12.5 and 12.10, pp.~286, 289]{Hartshorne}. For \(L=\OO(D_2+[a]-[o])\), we set \(L'=L\otimes\pi_S^*(o^*L)^{-1}\), and then \(o^*L'\) is trivial. The line bundle \(\mathcal Q=L'^3(-D_1-2D_2)\) has class \(3a-(D_1-D_2)=0\) in \(\Pic_{\mathcal E_S/S}(S)\), and the split exact sequence of Picard groups \cite[I, \S3.1, p.~163]{DR} gives \(\mathcal Q\simeq\pi_S^*o^*\mathcal Q\). Since \(D_2=[o]+[q_2]\) and the sections \(p_1\), \(p_2\) and \(q_2\) do not meet \(o\), we have \(o^*\mathcal Q\simeq o^*\OO(-2[o])\). The divisor \([o]\) is the pullback of the zero section of \(\mathcal E\), and hence \(o^*\OO([o])\) is the pullback of a line bundle on \(Y(3)\). The family of the Hesse cubics \(X_0^3+X_1^3+X_2^3=3kX_0X_1X_2\) identifies \(Y(3)\) with the complement of the three points \(k^3=1\) in \(\mathbb A^1\) \cite[\S2, immediately after (6), p.~241]{AD}. Hence \(\Pic(Y(3))=0\) by \cite[II, Example~6.3.1, Prop.~6.5(a) and Cor.~6.16, pp.~132, 133, 145]{Hartshorne}. Thus \(\mathcal Q\) is trivial, and we fix an isomorphism \(\phi\colon L'^{\otimes3}\simeq\OO(D_1+2D_2)\) on \(\mathcal E_S\).
On each fiber of \(\pi_S\), the line bundle \(L'\) is isomorphic to \(L\), and the restrictions of \(D_1\), \(D_2\), \(L'\) and \(\phi\) form an object. Since the sections \(o\), \(p_1\), \(q_2\) and \(p_2\) are pairwise disjoint, the normalization of \(w^3=s\) in \(L'\) gives a smooth family of these covers over \(S\). The family of their Prym varieties, with a full level structure of level \(n\ge3\), defines a period map from a finite \'etale cover of \(S\) to the quotient of \(I_{2,2}\) by a torsion-free arithmetic subgroup of \(\Gamma\). This finite \'etale cover is smooth and quasi-projective. This period map is algebraic by \cite[Thm.~3.14, p.~39]{MilneSV}, and we obtain a morphism \(S\to\AAp\) by forgetting the level. Another choice of \(\phi\) gives isomorphic covers over each point of \(S\), and hence the same morphism. Since isomorphisms of covers preserve the norm, the polarization and the action of the deck group, this map descends to \(\PPm\colon \HH\to\AAp\).

\subsection{The codifferential of the Prym map}\label{sec:periods}

\begin{proposition}\label{prop:prym-codifferential}
	On a smooth deformation space of a cover with a marking of \(H_1(P,\ZZ)\), the codifferential of the Prym map is identified with the multiplication map \(H^0(E,M)\otimes H^0(E,N)\to H^0(E,MN)\). The rank of the codifferential is four if \(a\ne0\) and three if \(a=0\). The map \(\PPm\colon \HH\to\AAp\) is dominant and generically finite.
\end{proposition}
\begin{proof}
	On the smooth deformation space in the proposition, the tangent space at the cover is \(H^1(C,T_C)^\sigma\). At a branch point, in local coordinates \(x\) on \(E\) and \(t\) on \(C\) with \(x=t^3\), the invariant vector fields are the multiples of \(t\partial_t\) by holomorphic functions of \(x\). Since \(f\) is finite and the average over the deck group of \(f\) projects onto the invariants, we have
	\[
		df(t\partial_t)=3x\partial_x,\qquad
		H^1(C,T_C)^\sigma=H^1(E,(f_*T_C)^\sigma)=H^1(E,T_E(-D_1-D_2)).
	\]
	The eigenspaces of \(\rho^*\) on \(H^{1,0}(P)\) for the eigenvalues \(\omega\) and \(\bar\omega\) are denoted by \(H^{1,0}(P)_\omega\) and \(H^{1,0}(P)_{\bar\omega}\), respectively. A first-order variation of the marked Hodge filtration is the graph of a map \(H^{1,0}(P)\to H^1(P,\CC)/H^{1,0}(P)=H^{1,0}(P)^\vee\), where the last identification uses the polarization. This map is symmetric and invariant under \(\rho\), since the variation keeps \(H^{1,0}(P)\) isotropic and stable under \(\rho^*\). Then, at the point \(W\) of \(I_{2,2}\) given by the marked Hodge filtration, we obtain
	\[
		T_W^* I_{2,2}\simeq(\Sym^2 H^{1,0}(P))^\rho
		= H^{1,0}(P)_\omega\otimes H^{1,0}(P)_{\bar\omega},\qquad H^{1,0}(P)=H^{1,0}(P)_\omega\oplus H^{1,0}(P)_{\bar\omega}.
	\] By restriction to \(P\), we identify the holomorphic differentials on \(P\) with the holomorphic differentials of trace zero on \(C\). The space of differentials of trace zero is denoted by \(H^0(C,\omega_C)^-\), and we have \(\ker\Nm_f=P\) by Lemma~\ref{lem:prym-polarization}. The proof of \cite[Thm.~3.3 and (19), p.~165]{FT} applies to a finite cover of an elliptic curve with arbitrary ramification. This proof shows that the codifferential of the period map of \((\ker\Nm_f)^0\) pairs a tangent vector with \(\alpha\beta\in\Sym^2(H^0(C,\omega_C)^-)\) by the Serre pairing of the Kodaira--Spencer class of this vector with the product \(\alpha\beta\in H^0(C,\omega_C^{\otimes2})\). On the deformation space in the proposition, the Kodaira--Spencer class of \(v\in H^1(C,T_C)^\sigma\) is \(v\) itself. Hence, on the invariant symmetric tensors, the codifferential of the Prym map is identified with the composite
	\[
		(\Sym^2 H^{1,0}(P))^\rho
		\lhook\joinrel\longrightarrow
		(\Sym^2 H^0(C,\omega_C))^\sigma
		\xrightarrow{\ \mathrm{mult}\ } H^0(C,\omega_C^{\otimes2})^\sigma .
	\]
	Since the characters of \(\sigma^*\) on \(\Sym^2H^0(M)\), \(\Sym^2H^0(N)\) and \(H^0(M)\otimes H^0(N)\) are \(\omega\), \(\bar\omega\) and \(1\), respectively, the invariant part of \(\Sym^2(H^0(M)\oplus H^0(N))\) is \(H^0(M)\otimes H^0(N)\). In the eigenspaces of Lemma~\ref{lem:prym-polarization}, the composite in the preceding display is
	\[
		H^0(M)\otimes H^0(N)\longrightarrow H^0(MN)=H^0(\OO_E(D_1+D_2)),\qquad u\otimes v\longmapsto uv .
	\]
	More explicitly, we take \(dz\ne0\) in \(H^0(E,\omega_E)\). Let \(s_{D_1}\) and \(s_{D_2}\) be the canonical sections of \(\OO_E(D_1)\) and \(\OO_E(D_2)\), respectively. Then we have \(w^3=f^*(s_{D_1}s_{D_2}^2)\) under \(\phi\). For \(u\in H^0(M)\) and \(v\in H^0(N)\), we have
	\[
		\left(\frac{f^*u}{w}\,f^*dz\right)
		\left(\frac{f^*(vs_{D_2})}{w^2}\,f^*dz\right)
		= f^*\!\left(\frac{uv}{s_{D_1}s_{D_2}}(dz)^2\right).
	\]
	Both factors are regular, since \(w\) vanishes to order one over \(D_1\) and to order two over \(D_2\), \(f^*dz\) vanishes to order two at each ramification point and \(f^*s_{D_2}\) vanishes to order three over \(D_2\). At a branch point, in the same local coordinates \(x\) and \(t\), the quadratic differential \(t^k(dt)^2\) is invariant if and only if \(k\equiv1\bmod3\). Since \(dx=3t^2dt\), the invariant quadratic differentials near this point are the multiples of \(t(dt)^2=(dx)^2/(9x)\) by holomorphic functions of \(x\). Thus we have
	\[
		f^*\colon H^0(E,\omega_E^{\otimes2}(D_1+D_2))\xrightarrow{\sim}H^0(C,\omega_C^{\otimes2})^\sigma,
	\]
	and \(H^0(E,\omega_E^{\otimes2}(D_1+D_2))\) is dual to the tangent space \(H^1(E,T_E(-D_1-D_2))\) of the deformation space of \(E\) with the four branch points by Serre duality. The map forgetting \(L\) is locally the pullback of the \'etale map \([3]\colon\Pic^0(E)\to\Pic^0(E)\), and hence it induces an isomorphism on cotangent spaces. As in the proof of \cite[v2, Thm.~5.2, pp.~17--18]{VS} for four branch points, we tensor the exact sequence for the evaluation map \(H^0(M)\otimes\OO_E\to M\) with \(N\). The evaluation map is surjective, since every point of \(E\) imposes one condition on the space \(H^0(M)\) of dimension two. In a basis \(s_M,s'_M\) of \(H^0(M)\), the kernel of the evaluation map is \(M^{-1}\), embedded by multiplication by \((-s'_M,s_M)\). This gives
	\[
		0\longrightarrow a\longrightarrow H^0(M)\otimes N
		\longrightarrow MN\longrightarrow0,\qquad
		a=NM^{-1},\quad MN=L^3(-D_2).
	\]
	By taking global sections, we identify the kernel of \(H^0(M)\otimes H^0(N)\to H^0(MN)\) with \(H^0(E,a)\). This space vanishes unless \(a\) is trivial, since a nonzero section of a line bundle of degree zero has an effective divisor of degree zero and hence trivializes the bundle. Since \(\dim H^0(M)\otimes H^0(N)=4\), we obtain
	\[
		h^0(E,a)=\mathbf1_{a=0},\qquad \rank(d\PPm)^\vee=4-\mathbf1_{a=0}.
	\]
	Since \(\rank d\PPm=4=\dim\HH=\dim\AAp\) on the locus \(a\ne0\), the map \(\PPm\) is generically finite onto its image, in agreement with \cite[v2, proof of Cor.~5.3, p.~18]{VS}. Since \(\HH\) and \(\AAp\) both have dimension four, \(\PPm\) is dominant.
\end{proof}
The covers with \(a=0\), that is, with \(L\simeq\OO_E(D_2)\), have the following symmetry.
\begin{lemma}\label{lem:hyperelliptic-involution}
	If \(a=0\), then \(C\) is hyperelliptic. Its hyperelliptic involution \(\iota\) descends to an involution \(\iota_E\) of \(E\) preserving \(D_1\) and \(D_2\), commutes with \(\sigma\), and satisfies \(\iota^*|_P=[-1]_P\).
\end{lemma}
\begin{proof}
	Since \(L\simeq\OO_E(D_2)\) and \(L^3\simeq\OO_E(D_1+2D_2)\), we have \(D_1\sim D_2\). Let \(w\) be the section of \(f^*L\) in the definition of objects, that is, the pullback of the fiber coordinate of \(L\) along the normalization map, with \(w^3=f^*s\). Since \(L\simeq\OO_E(D_2)\), there is a section \(s_{D_2}\in H^0(E,L)\) with divisor \(D_2\). We set \(h_E=s/s_{D_2}^3\) and \(v=w/f^*s_{D_2}\). Then we have
	\[
		\CC(C)=\CC(E)(v),\qquad v^3=h_E,\qquad \Div(h_E)=D_1-D_2.
	\]
	The covering involution of the map \(h_E\colon E\to\PP^1\) of degree two is denoted by \(\iota_E\). Then we have \(\iota_E^*h_E=h_E\). Thus on \(\CC(E)(v)\) the assignments
	\[
		\iota^*\xi=\iota_E^*\xi\quad(\xi\in\CC(E)),\qquad \iota^*v=v
	\]
	preserve \(v^3=h_E\) and define an involution \(\iota\) of \(C\). The involution \(\iota\) commutes with \(\sigma\), since the pullbacks by the two composites of \(\iota\) and \(\sigma\) both send \(v\) to \(\omega v\) and agree on \(\CC(E)\). Moreover, \(\iota_E\) preserves the fibers \(D_1\) and \(D_2\) of \(h_E\) over \(0\) and \(\infty\), respectively. The fixed field of \(\iota^*\) in \(\CC(C)\) is \(\CC(v)\), since \(\iota\ne1\) and
	\[
		[\CC(C):\CC(v)]=\frac{[\CC(C):\CC(E)]\,[\CC(E):\CC(h_E)]}{[\CC(v):\CC(h_E)]}=\frac{3\cdot2}{3}=2.
	\] Thus \(\iota\) is the hyperelliptic involution of \(C\), and each fiber of \(v\colon C\to\PP^1\) is the sum of a point and its image under \(\iota\). Since these fibers are linearly equivalent, we have \(\iota^*=[-1]\) on \(\Jac(C)\), and in particular \(\iota^*|_P=[-1]_P\).
\end{proof}

\subsection{Integral cycles and periods of holomorphic differentials}\label{sec:marking}

The cycles constructed in this subsection fix the marking used for the theta functions in Section~\ref{sec:torelli}.
We take \(E=\CC/(\ZZ\tau_E+\ZZ)\) with \(\tau_E\in\sqrt{-1}\mathbb R_{>0}\), and represent the branch points by real numbers \(0<p_1<q_1<p_2<q_2<1\). We cut \(E\) along \([p_1,q_1]\) and \([p_2,q_2]\), and we glue three copies of the cut curve. We number the three sheets by \(j\in\ZZ/3\) so that \(\sigma\) maps sheet \(j\) to sheet \(j+1\). Along both cuts, the upper bank of sheet \(j\) is glued to the lower bank of sheet \(j-1\). Since a positively oriented loop about \(p_k\) crosses the cut \([p_k,q_k]\) upward and a positively oriented loop about \(q_k\) crosses it downward, the local monodromies about \(p_k\) and \(q_k\) are \(\sigma\) and \(\sigma^{-1}\), respectively. Let \(\tilde I_1,\ldots,\tilde I_5\) be the lifts to sheet \(0\) of the following oriented segments approached from above:
\[
	[p_1,q_1],\quad[q_1,p_2],\quad[p_2,q_2],\quad[q_2,p_1+1],\quad[q_2,p_1+1+\tau_E].
\]
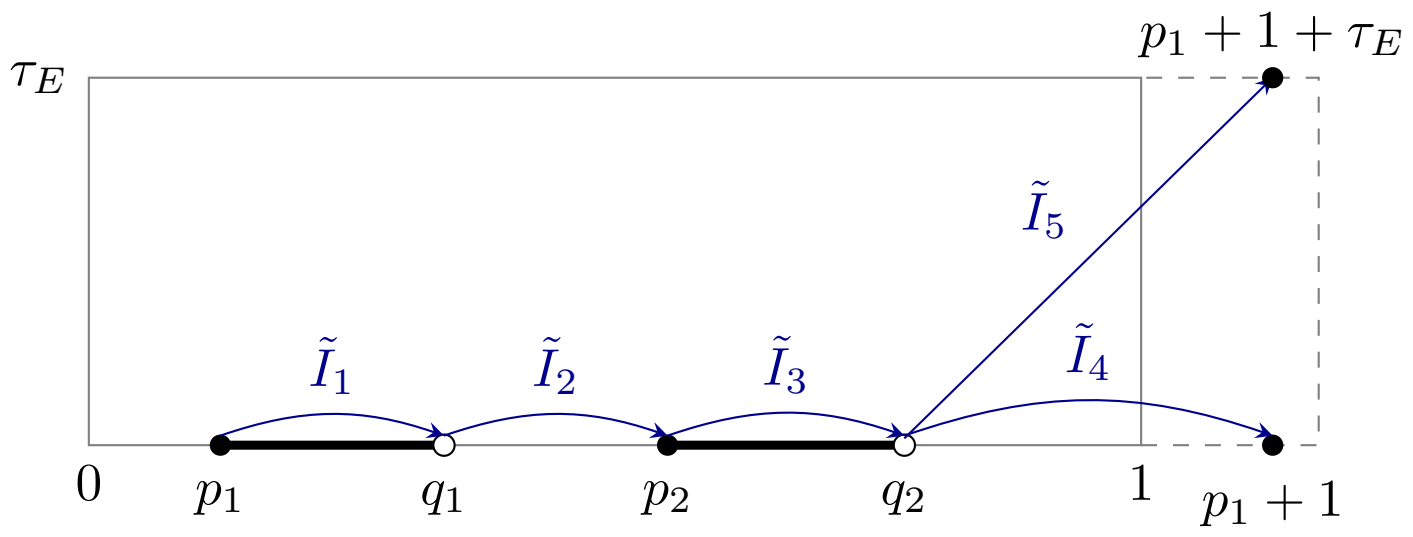
\begin{figure}[htbp]
	\centering
	\begin{tikzpicture}[x=0.87cm,y=0.9cm,>=stealth,font=\small]
		\draw[gray] (0,0) rectangle (8,2.7);
		\draw[gray,dashed] (8,0)--(9.35,0)--(9.35,2.7)--(8,2.7);
		\draw[line width=1.7pt] (1,0)--(2.7,0) (4.4,0)--(6.2,0);
		\foreach \x/\lab in {1/p_1,4.4/p_2,9/{p_1+1}}
		{\fill (\x,0) circle(2pt) node[below=3pt]{\(\lab\)};}
		\foreach \x/\lab in {2.7/q_1,6.2/q_2}
			{\draw[fill=white] (\x,0) circle(2pt) node[below=3pt]{\(\lab\)};}
		\foreach \a/\b/\lab in {1/2.7/1,2.7/4.4/2,4.4/6.2/3,6.2/9/4}
			{\draw[->,blue!55!black] (\a,.07) to[bend left=19] node[above]{\(\tilde I_{\lab}\)} (\b,.07);}
		\draw[->,blue!55!black] (6.2,.05)--(9,2.7) node[midway,above left]{\(\tilde I_5\)};
		\fill (9,2.7) circle(2pt) node[above]{\(p_1+1+\tau_E\)};
		\node[below] at (0,0){\(0\)};\node[below] at (8,0){\(1\)};
		\node[left] at (0,2.7){\(\tau_E\)};
	\end{tikzpicture}
	\caption{The four branch points are represented by real numbers between \(0\) and \(1\). Heavy intervals are cuts. Filled and open points are branch points of exponents one and two, respectively. Horizontal arrows are displaced upward to indicate the side from which the segments are approached. The dashed strip repeats the left side of the period parallelogram.}
	\label{fig:intervals}
\end{figure}

Figure~\ref{fig:intervals} shows these segments approached from above on the same sheet.
We set \(c'_j=(1-\sigma_*)\tilde I_j\) and \(c_j=(1-\sigma_*^{-1})\tilde I_j\).
Since \(f\) is totally ramified over the endpoints of these segments, the chains \(c'_j\) and \(c_j\) are closed curves on \(C\).
We define cycles \(e_1,\ldots,e_4\) on \(C\) by
\[
	\begin{aligned}
		e_1&=c_1-c_2,&e_2&=c_1+rc_2,&
		e_3&=-\sigma_*(c'_2+c'_4),&
		e_4&=-r(c'_5-c'_4).
	\end{aligned}
\]
To show that the images of \(e_3\) and \(e_4\) under powers of \(r\) have zero intersection with those of \(e_1\) and \(e_2\), we separate the cuts from the rest of \(E\).
We fix \(s_*\in(q_2,p_1+1)\) and a small \(\epsilon>0\), and we let \(\mathbb D\) be the image in \(E\) of the closed \(\epsilon\)-neighborhood of the segment \([p_1,q_2]\) in \(\CC\).
For small \(\epsilon\), the image \(\mathbb D\) is an embedded closed disk containing both cuts, and it misses the horizontal loop \(\Im x=t_*\) for a fixed \(t_*\in(\epsilon,\Im\tau_E/2)\) and the vertical loop \(\Re x=s_*\).
Since the sheets are glued only along the cuts, these two loops have trivial monodromy.
We denote the lifts of the horizontal and vertical loops to sheet \(j\), oriented in the directions \(1\) and \(\tau_E\), by \(\gamma^{\rm hor}_j\) and \(\gamma^{\rm vert}_j\), respectively, so that \(\sigma_*\gamma^{\rm hor}_j=\gamma^{\rm hor}_{j+1}\) and \(\sigma_*\gamma^{\rm vert}_j=\gamma^{\rm vert}_{j+1}\).
We lift three kinds of regions of \(E\) to sheet \(0\).
The lower bank of sheet \(0\) is glued to the upper bank of sheet \(1\). Hence the lift of \(\mathbb D\) cut along both intervals, together with the component of \(f^{-1}(E-\mathrm{int}\,\mathbb D)\) that meets it along the lift of \(\partial\mathbb D\), has boundary \(c'_1+c'_3\).
The lift of the strip \(0\le\Im x\le t_*\), approached from above along the real axis, has boundary \(\tilde I_1+\tilde I_2+\tilde I_3+\tilde I_4-\gamma^{\rm hor}_0\).
The interiors of the triangle with vertices \(q_2\), \(p_1+1\) and \(p_1+1+\tau_E\) and of the rectangle \([s_*,p_1+1]+[0,\tau_E]\) miss the cuts, and the lifts of the top and bottom edges of the rectangle cancel.
Hence the lift of the rectangle minus that of the triangle has boundary \(\tilde I_5-\tilde I_4-\gamma^{\rm vert}_0\).
We apply \(1-\sigma_*\) to the last two boundaries and use \([c'_1+c'_3]=0\) in \(H_1(C,\ZZ)\).
Then we obtain
\[
	e_3=-\sigma_*(1-\sigma_*)\gamma^{\rm hor}_0=\gamma^{\rm hor}_2-\gamma^{\rm hor}_1,\qquad
	e_4=-r(1-\sigma_*)\gamma^{\rm vert}_0=\gamma^{\rm vert}_0-\gamma^{\rm vert}_2 .
\]
These loops lie in \(f^{-1}(E-\mathbb D)\).
Since \(\tilde I_1\) and \(\tilde I_2\) lie over \(\mathbb D\), the images of \(e_1\) and \(e_2\) under powers of \(r\) are represented by cycles in \(f^{-1}\mathbb D\), and hence they have zero intersection with those of \(e_3\) and \(e_4\).

We represent \(c_1\) by a counterclockwise ellipse around \([p_1,q_1]\) on sheet \(2\), and \(c_2\) by a clockwise ellipse around \([q_1,p_2]\) whose upper half lies on sheet \(0\).
The second ellipse crosses the cut \([p_2,q_2]\) downward to sheet \(2\), and it crosses the cut \([p_1,q_1]\) upward back to sheet \(0\).
Since the lower bank of sheet \(2\) is glued to the upper bank of sheet \(0\), these ellipses tend to \(\tilde I_1-r\tilde I_1=c_1\) and \(\tilde I_2-r\tilde I_2=c_2\) as they shrink to the segments.
Since \(r\) lowers the sheet numbers by one, the images of these ellipses under powers of \(r\) represent \(rc_1\), \(rc_2\) and \(r^2c_2\).
Hence each of \(e_1\), \(e_2\), \(re_1\) and \(re_2\) is the sum of the classes of a counterclockwise ellipse around \([p_1,q_1]\) on one sheet and an ellipse around \([q_1,p_2]\), as in the following table:
\begin{center}
	\begin{tabular}{@{}ccccc@{}}
		\hline
		Cycle                & Ellipse around \([p_1,q_1]\) & \multicolumn{3}{c}{Ellipse around \([q_1,p_2]\)}                                 \\
		                     & sheet                        & upper half                                       & lower half & orientation      \\
		\hline
		\(e_1=c_1-c_2\)      & \(2\)                        & \(0\)                                            & \(2\)      & counterclockwise \\
		\(e_2=c_1+rc_2\)     & \(2\)                        & \(2\)                                            & \(1\)      & clockwise        \\
		\(re_1=rc_1-rc_2\)   & \(1\)                        & \(2\)                                            & \(1\)      & counterclockwise \\
		\(re_2=rc_1+r^2c_2\) & \(1\)                        & \(1\)                                            & \(0\)      & clockwise        \\
		\hline
	\end{tabular}
\end{center}
We choose the ellipses around each segment to be concentric with distinct sizes.
We also choose them so that two ellipses around different segments meet transversally at one point with \(\Im x>0\) and at one point with \(\Im x<0\), both near \(q_1\).
Such a point is an intersection point of the two curves on \(C\) only when the two curves lie on the same sheet there.
At a transverse intersection point, the intersection number is \(+1\) when the tangent vectors of the two curves, in this order, form a positively oriented basis.
Since \(\Im\tau_E>0\), we have \(\gamma^{\rm hor}_j\cdot \gamma^{\rm vert}_k=\delta_{jk}\). By the expressions for \(e_3\) and \(e_4\) above, we obtain \(e_3\cdot e_4=-1\), \(e_3\cdot re_4=2\) and \(e_4\cdot re_3=1\).
For an ellipse around \([p_1,q_1]\) and a counterclockwise ellipse around \([q_1,p_2]\) on the same sheet, the intersection number in this order is \(+1\) at the point with \(\Im x>0\) and \(-1\) at the point with \(\Im x<0\). Both signs change for a clockwise ellipse around \([q_1,p_2]\). With the sheets in the preceding table, this rule gives all intersection numbers among \(e_1\), \(e_2\), \(re_1\) and \(re_2\). For instance, the ellipse around \([p_1,q_1]\) for \(e_1\) and the ellipse around \([q_1,p_2]\) for \(re_1\) meet on sheet \(2\) only at the point with \(\Im x>0\). The ellipse around \([p_1,q_1]\) for \(re_1\) lies on sheet \(1\), where the ellipse around \([q_1,p_2]\) for \(e_1\) has neither half. Hence we have \(e_1\cdot re_1=1\).
After parallel shifts of the loops, the pairs \((e_3,re_3)\) and \((e_4,re_4)\) have disjoint representatives.
By adding these intersection numbers, we obtain the following matrices:
\[
	(e_j\cdot e_k)=0_2\oplus\begin{pmatrix}0&-1\\1&0\end{pmatrix},\qquad
	(e_j\cdot re_k)=\diag(1,-1)\oplus\begin{pmatrix}0&2\\1&0\end{pmatrix}.
\]
With \(e\) given by the intersection pairing and \(\omega\) acting by \(r\), the identity \(h(x,y)=e(x,\omega y)+(1+\omega)e(x,y)\) of Section~\ref{sec:spaces} shows that the matrix of pairings of \(h\) on the ordered cycles \(e_1,\ldots,e_4\) is \((e_j\cdot re_k)+(1+\omega)(e_j\cdot e_k)=H\).
Since \(r\) preserves the intersection pairing, the intersection matrix on the ordered cycles \((e_1,\ldots,e_4,re_1,\ldots,re_4)\) is \(\left(\begin{smallmatrix}(e_j\cdot e_k)&(e_j\cdot re_k)\\-\Transpose{(e_j\cdot re_k)}&(e_j\cdot e_k)\end{smallmatrix}\right)\). For the cycles
\[
	(A_j)=(re_1,-re_2,-e_4,-(2+r)e_4),\qquad
	(B_j)=(e_1,e_2,e_3,(r-1)e_3),
\]
this matrix gives \(A_j\cdot A_k=B_j\cdot B_k=0\) and \((A_j\cdot B_k)=-\Delta\), where \(\Delta=\diag(1,1,1,3)\). Since \(f_*r=f_*\) on chains, we have \(f_*c_j=f_*(1-r)\tilde I_j=0\) and \(f_*c'_j=f_*(1-r^{-1})\tilde I_j=0\). The cycles \(A_j\) and \(B_j\) are integral combinations of the cycles \(r^kc_l\) and \(r^kc'_l\) with \(k\in\ZZ\). Hence the cycles \(A_j\) and \(B_j\) lie in the kernel of \(f_*\colon H_1(C,\ZZ)\to H_1(E,\ZZ)\). Since \(\ker\Nm_f=P\) is connected, this kernel is \(H_1(P,\ZZ)\), and its discriminant is nine by the polarization type \((1,1,1,3)\) in Lemma~\ref{lem:prym-polarization}. Hence the span of these cycles has index one in \(H_1(P,\ZZ)\), since the square of the index is \(\det(\mathcal J_\Delta)/\disc(H_1(P,\ZZ))=9/9=1\). Thus the cycles \(A_j\) and \(B_j\) form a basis of \(H_1(P,\ZZ)\) of type \((1,1,1,3)\). The change from \((e_j,re_j)_{j=1}^4\) to these cycles is integral, and all \(e_j\) and \(re_j\) lie in \(H_1(P,\ZZ)\). Hence \(e_1,\ldots,e_4\) form a \(\ZZ[\omega]\)-basis of \(H_1(P,\ZZ)\) in which \(h\) has the matrix \(H\). We take a point of the space \(S\) of Section~\ref{sec:spaces} over one of the covers constructed in this subsection, with some level structure and orderings. We fix an isomorphism of this cover with the fiber of the family over \(S\) at this point. The first homology groups of the Prym varieties of this family form a local system on \(S\), and we transport these cycles along paths in \(S\) in this local system. The resulting marking is single-valued on the universal cover of \(S\).

For \(\mathbf x=\Transpose{(x_1,x_2,x_3,x_4)}\) in the coordinates with respect to \(e_1,\ldots,e_4\), we define the matrix \(C_H\) by the first formula of the following display. Then \(C_H\) satisfies the second formula:
\[
	\begin{gathered}
		C_H\mathbf x=\Transpose{\bigl(x_1,(x_3+(1-\omega)x_4)/\sqrt2,\ x_2,(x_3-(1-\omega)x_4)/\sqrt2\bigr)},\\
		C_H^*\diag(I_2,-I_2)C_H=H .
	\end{gathered}
\]
We write the eight cycles \(A_1,\ldots,A_4,B_1,\ldots,B_4\) as columns of coordinates with respect to \(e_1,\ldots,e_4\), with \(r\) acting as the scalar \(\omega\), and we set \(Y=\binom{Y_+}{Y_-}=C_H[A_1\,\cdots\,A_4\,B_1\,\cdots\,B_4]\). The period matrix \(\tau_\theta\) in the following lemma is the argument of the theta functions in Section~\ref{sec:torelli}.
\begin{lemma}\label{lem:period-matrix}
	Let \(Z\in M_2(\CC)\) satisfy \(I-Z^*Z>0\). For the polarized abelian variety corresponding to \(Z\), we write a cycle in the coordinates given by \(C_H\) as a column \(\binom{y_+}{y_-}\) with \(y_\pm\in\CC^2\). The two components of \(y_+-\Transpose Zy_-\), followed by the two components of \(Z\bar y_+-\bar y_-\), are the periods of four holomorphic differentials. The first pair is a basis of the \(\omega\)-eigenspace of \(\rho^*\) on \(H^{1,0}(P)\). The last pair is a basis of the \(\bar\omega\)-eigenspace. With respect to the ordered cycles \(A_1,\ldots,A_4,B_1,\ldots,B_4\), the four differentials have the period matrix
	\[
		\Pi=\binom{\Pi_A}{\Pi_B}=
		\Transpose{\begin{pmatrix}Y_+-\Transpose{Z}Y_-\\ Z\overline{Y_+}-\overline{Y_-}\end{pmatrix}}.
	\]
	The matrix \(\Pi_B\) is invertible, and \(\Pi\Pi_B^{-1}=\binom{\tau}{I_4}\) with \(\tau=\Pi_A\Pi_B^{-1}\). The matrix \(\tau_\theta=\tau\Delta\) is symmetric and has positive definite imaginary part, and its entries are holomorphic in \(Z\).
\end{lemma}
\begin{proof}
	The plane annihilated by the first two differentials is the image of \(\binom{\Transpose Z}{I_2}\). With respect to \(\diag(I_2,-I_2)\), the orthogonal complement of this plane consists of the vectors \((y,\bar Zy)\) with \(y\in\CC^2\), and the complex conjugates of the last two differentials annihilate this complement. By the parametrization of the periods in Section~\ref{sec:spaces} and the polarization, the holomorphic differentials of characters \(\omega\) and \(\bar\omega\) span the annihilator of this plane and the complex conjugate of the annihilator of this complement, respectively. Within each pair the differentials are independent, since their coefficients on \(y_+\) and \(\bar y_-\), respectively, form the matrices \(I_2\) and \(-I_2\). We set \(H_d=\diag(I_2,-I_2)\) and \(R=\binom{Y}{\bar Y}\). Since \(e(x,y)=(h(x,y)-\overline{h(x,y)})/(\sqrt{-3})\), we have
	\[
		\mathcal J_\Delta=(\sqrt{-3})^{-1}\Transpose R
		\begin{pmatrix}0&-H_d\\ H_d&0\end{pmatrix}R .
	\]
	By the definition of \(\Pi_A\) and \(\Pi_B\), we have
	\[
		\Transpose\Pi=\diag\bigl((I,-\Transpose Z),(Z,-I)\bigr)R .
	\]
	The factorization of the nondegenerate matrix \(\mathcal J_\Delta\) implies that \(R\) is invertible. Since \(H_d^2=I_4\) and \((I,-\Transpose Z)H_d\Transpose{(Z,-I)}=0\), a direct computation with \(R^{-1}\) gives
	\[
		\Transpose\Pi\mathcal J_\Delta^{-1}\Pi=0,\qquad
		\sqrt{-1}\Pi^*\mathcal J_\Delta^{-1}\Pi
		=\sqrt3\,\diag(I-Z^*Z,I-\bar Z\Transpose Z)>0 ,
	\]
	since \(Z\) and \(\Transpose Z\) have the same singular values and the operator norm \(\|Z\|\) of \(Z\) is less than one. Since the diagonal blocks of \(\mathcal J_\Delta^{-1}\) vanish and \(\Pi\) maps \(\ker\Pi_B\) into the vectors with zero lower block, the Hermitian form with matrix \(\sqrt{-1}\Pi^*\mathcal J_\Delta^{-1}\Pi\) vanishes on \(\ker\Pi_B\). Hence positivity forces \(\ker\Pi_B=0\). We multiply the two relations of the preceding display on the right by \(\Pi_B^{-1}\) and on the left by \(\Transpose{(\Pi_B^{-1})}\) and \((\Pi_B^{-1})^*\), respectively. Then we obtain \(\Transpose{(\Delta^{-1}\tau)}=\Delta^{-1}\tau\) and \(2\Im(\Delta^{-1}\tau)>0\). By multiplying the normalized periods on the right by \(\Delta\), we obtain the period matrix \(\binom{\tau_\theta}{\Delta}\). The matrix \(\tau_\theta=\tau\Delta=\Delta(\Delta^{-1}\tau)\Delta\) is symmetric and has positive definite imaginary part. Since the entries of \(\Pi_A\) and \(\Pi_B\) are affine functions of \(Z\) for fixed cycles, and since \(\Pi_B\) is invertible, the entries of \(\tau_\theta=\Pi_A\Pi_B^{-1}\Delta\) are holomorphic in \(Z\).
\end{proof}

\section{Recovering the Cover from Values of Theta Functions}\label{sec:torelli}

In this section, we recover the base curve and the cover from \((P,\lambda,\rho)\).

\subsection{Evaluating sections at fixed points}

We set \(J=\Jac(C)\), \(K=\ker\lambda\) and \(T=R_1+R_2+S_1+S_2\), where \(R_k\) and \(S_l\) are the ramification points over \(p_k\) and \(q_l\), respectively. By the Riemann--Hurwitz formula, we have \(K_C\sim f^*K_E+\sum_{x\in T}(3-1)[x]\sim2T\). We set \(\Xi=\OO_J(\Theta_T)|_P\), where \(\Theta_T=\{z\in J:h^0(C,\OO_C(T)\otimes z)>0\}\).
\begin{definition}
	For \(\kappa\in K\), a lift of \(\kappa\) of order three to the theta group of \(\Xi\) is called symmetric if the involution of the theta group induced by inversion on \(P\) sends it to its inverse.
\end{definition}
\begin{lemma}\label{lem:theta-basis}
	The line bundle \(\Xi\) is the unique symmetric line bundle inducing \(\lambda\) and fixed up to isomorphism by \(\rho^*\).
	For a symplectic basis of \(K=\ker\lambda\), let \(\Psi\) and \(\Upsilon\) be the symmetric lifts of its two vectors to the theta group of \(\Xi\), labeled so that \(\Psi\Upsilon=\omega\Upsilon\Psi\).
	Then \(H^0(P,\Xi)\) has a basis \(s_0,s_1,s_{-1}\), unique up to a common scalar, in which
	\[
		\Psi s_j=\omega^j s_j,\qquad \Upsilon s_j=s_{j+1},\qquad j\in\ZZ/3.
	\]
\end{lemma}
\begin{proof}
	We denote \(\OO_C(T)\) again by \(T\). For \(z\in J\), the bundle \(T\otimes z\) has Euler characteristic zero and its Serre dual is \(T\otimes z^{-1}\), since \(K_C\sim2T\). Also, \(\sigma\) fixes each of the four points of \(T\). Thus
	\[
		h^0(T\otimes z)=h^0(T\otimes z^{-1}),\qquad \sigma^*T=T.
	\]
	Let \(W_4\) be the image of the fourth symmetric power of \(C\) in \(\Pic^4(C)\). The divisor \(\Theta_T\) is the translate of \(W_4\) by \(\OO_C(-T)\). By the Riemann singularity theorem \cite[v2, Thm.~A, pp.~1--2]{CMK}, the multiplicity of \(W_4\) at a point \(M\) is \(h^0(C,M)\). Since \(W_4\) and the fourth symmetric power both have dimension four, a general point \(M\) of \(W_4\) has \(h^0(C,M)=1\). Thus \(\Theta_T\) is reduced, and the equalities above give \([-1]^*\Theta_T=\Theta_T\) and \(\sigma^*\Theta_T=\Theta_T\).
	Therefore, we have \([-1]_P^*\Xi\simeq\Xi\) and \(\rho^*\Xi\simeq\Xi\).
	Moreover, the symmetric line bundles inducing \(\lambda\) form a torsor under \(\widehat P[2]\). The endomorphism \(1-\rho^*\) of \(\widehat P[2]\) is invertible, since \((1-\rho^*)(2+\rho^*)=[3]\) and \([3]\) acts as the identity on \(\widehat P[2]\). Since \(\rho^*\) fixes \(\Xi\), the line bundle \(\Xi\) is the only fixed point of \(\rho^*\) on this torsor. Each vector of the chosen symplectic basis of \(K\) has lifts of order three to the theta group of \(\Xi\), and two such lifts differ by an element of \(\mu_3\). For such a lift \(g\), the involution \(\iota_\Xi\) of the theta group induced by inversion on \(P\) satisfies \(\iota_\Xi(g)=cg^{-1}\) with \(c\in\mu_3\). Then
	\[
		\iota_\Xi(\zeta g)(\zeta g)=c\zeta^2=1
		\quad\Longleftrightarrow\quad \zeta=c,\qquad \zeta\in\mu_3 ,
	\]
	which gives the unique symmetric lift \(cg\). Since \(\Psi^3=\Upsilon^3=1\) and \(\Psi\Upsilon=\omega\Upsilon\Psi\), the operator \(\Upsilon\) permutes the three eigenspaces of \(\Psi\) cyclically. Since \(h^0(\Xi)=\prod d_j=3\) by \cite[Cor.~3.2.8, p.~55]{BL}, each eigenspace is a line, and a nonzero \(s_0\in\ker(\Psi-1)\) gives the basis \(s_j=\Upsilon^js_0\), unique up to a common scalar.
\end{proof}

We fix a symplectic basis of \(K\) and the basis \(s_0,s_1,s_{-1}\) of Lemma~\ref{lem:theta-basis}, and we call the matrices of \(\Psi\) and \(\Upsilon\) in the basis \(s_0,s_1,s_{-1}\) the clock matrix and the shift matrix, respectively. For a point \(d\) of \(P\) outside the common zero locus \(\Bs(\Xi)\) of \(s_0,s_1,s_{-1}\), we set \(\ell(d)=[s_0(d):s_1(d):s_{-1}(d)]\). By the following lemma, \(\ell(d)\) gives the coefficients of a line in the plane of the embedding of \(E\) by \(|3[0]|\). This line is also denoted by \(\ell(d)\).
\begin{lemma}\label{lem:theta-pullback}
	Let \(\mu\colon E\times P\to J\) be the isogeny \((z,d)\mapsto f^*z+d\). The pullback \(\mu^*\OO_J(\Theta_T)\) is \(\OO_E(3[0])\boxtimes\Xi\). Under an identification of \(H^0(E,\OO_E(3[0]))\) with \(H^0(P,\Xi)^\vee\) that is equivariant for the theta groups, let \(X_0,X_1,X_2\) be the basis dual to \(s_0,s_1,s_{-1}\), respectively. Then the pullback of a section with divisor \(\Theta_T\) is a nonzero scalar multiple of \(\sum_\nu X_\nu\otimes s_\nu\). For \(d\notin \Bs(\Xi)\), the coefficients \(\ell(d)\) therefore define a line in the plane of the embedding of \(E\) by \(|3[0]|\).
\end{lemma}
\begin{proof}
	By the Riemann--Roch theorem, \(\OO_E(3[0])\) is very ample and \(h^0(E,\OO_E(3[0]))=3\), and a nonzero element of \(H^0(E,\OO_E(3[0]))\) defines a line in the plane of the embedding of \(E\) by \(|3[0]|\).
	We set \(\mathcal L=\mu^*\OO_J(\Theta_T)\) and \(B_E=\OO_E(3[0])\). By the proof of Lemma~\ref{lem:prym-polarization}, we have \((f^*)^\vee=\Nm_f\) under the canonical principal polarizations. Since \(\Nm_f f^*=[3]\) and \(\Nm_f|_P=0\), we have
	\[
		\phi_{\mathcal L}=\mu^\vee\phi_{\OO_J(\Theta_T)}\mu
		=\begin{pmatrix}3\phi_{\OO_E([0])}&0\\0&\lambda\end{pmatrix}.
	\]
	Hence \(\mathcal L|_{E\times\{0\}}\) has degree three. It is \(B_E\), since on \(E\times\{0\}\) the pullback of the section defining \(\Theta_T\) has divisor \([0]+[a]+[-a]\) by \eqref{eq:axis}, whose computation does not use the present lemma. By the definition of \(\Xi\), we have \(\mathcal L|_{\{0\}\times P}=\Xi\).
	The line bundle \(\mathcal L\otimes\pr_E^*B_E^{-1}\otimes\pr_P^*\Xi^{-1}\) is trivial on \(\{0\}\times P\), and on each \(E\times\{d\}\) its class in \(\Pic^0(E)\) is \(\Nm_f(d)=0\). Hence \(\mathcal L\simeq B_E\boxtimes\Xi\) by the seesaw principle \cite[I, Cor.~5.18, p.~26]{MilneAV}.
	The kernel of \(\mu\) is the graph \(\{(z,-f^*z):z\in E[3]\}\) of an anti-isometry between the kernel \(E[3]\) of \(3\phi_{\OO_E([0])}\) and the kernel \(K\) of \(\lambda\).
	For \(g=(z,-f^*z)\in\ker\mu\), the canonical lift \(T_g\) of the translation by \(g\) to \(\mathcal L\) sends \((x,d,v)\) to \((x+z,d-f^*z,v)\) for \(v\in\OO_J(\Theta_T)_{\mu(x,d)}\). By \cite[\S1, p.~290, and Prop.~1, p.~291]{MumfordI}, these lifts commute, and \(T_gT_{g'}=T_{g+g'}\).
	If \(t_1\) and \(t_2\) lie in the theta groups of \(B_E\) and \(\Xi\), respectively, then the elements \(t_1\boxtimes t_2\) of the theta group of \(\mathcal L\) are multiplied componentwise. Hence the commutator pairings \(e^{B_E}\) and \(e^\Xi\) of the two theta groups satisfy
	\[
		e^{B_E}(x,y)e^\Xi(-f^*x,-f^*y)=1\qquad(x,y\in E[3]).
	\]
	Given a lift \(t\) of \(x\in E[3]\) to the theta group of \(B_E\), there is a unique lift \(\psi(t)\) of \(-f^*x\) to the theta group of \(\Xi\) such that
	\[
		t\boxtimes\psi(t)=T_{(x,-f^*x)},\qquad \psi(ct)=c^{-1}\psi(t).
	\]
	Since \(T_gT_{g'}=T_{g+g'}\), the map \(\psi\) is an isomorphism from the theta group of \(B_E\) onto that of \(\Xi\) over the isomorphism \(x\mapsto-f^*x\) from \(E[3]\) to \(K\). The same construction with the two factors interchanged gives its inverse.
	We regard sections as homomorphisms from the structure sheaf, as in \cite[\S1, proof of Prop.~2, p.~292]{MumfordI}. Then descent of sections along \(\mu\) gives
	\[
		H^0(J,\OO_J(\Theta_T))\xrightarrow[\sim]{\mu^*}
		\bigl(H^0(E,B_E)\otimes H^0(P,\Xi)\bigr)^{\ker\mu} .
	\]
	By the uniqueness of the irreducible representation of type \((3)\) with the natural central character \cite[\S1, Prop.~3, pp.~295--296]{MumfordI}, the representation of the theta group of \(B_E\) on \(H^0(E,B_E)\) is isomorphic through \(\psi\) to the dual of \(V=H^0(P,\Xi)\).
	Under \(V^\vee\otimes V\simeq\End(V)\), the invariant tensors are the endomorphisms commuting with \(\Psi\) and \(\Upsilon\), which form \(\CC I_3\), since the first condition makes the matrix diagonal and the second equates its diagonal entries.
	Hence, for any section \(\theta_T\) with divisor \(\Theta_T\), the pullback \(\mu^*\theta_T\) is a nonzero scalar multiple of
	\[
		X_0\otimes s_0+X_1\otimes s_1+X_2\otimes s_{-1}.
	\]
	For \(d\in P- \Bs(\Xi)\), we fix a trivialization of \(\Xi_d\). Then the evaluation of the second tensor factor at \(d\) gives the nonzero element \(\sum_\nu s_\nu(d)X_\nu\) of \(H^0(E,B_E)\), which defines the line \(\ell(d)\).
\end{proof}

The intersection divisor of \(\ell(d)\) with \(E\) is the pullback of \(\Theta_T\) by the restriction of \(\mu\) to \(E\times\{d\}\), namely \(\{z\in E:f^*z+d\in\Theta_T\}\) counted with multiplicity.
For \(x\in E[3]\), a lift of \(x\) of order three to the theta group of \(B_E\) is called symmetric in the same way as for \(\Xi\). The calculation in the proof of Lemma~\ref{lem:theta-basis} gives a unique such lift over each nonzero element of \(E[3]\).
The isomorphism \(\psi\) in the proof of Lemma~\ref{lem:theta-pullback} sends the symmetric lift \(t\) of each nonzero \(x\in E[3]\) to the symmetric lift of \(-f^*x\). To see this, let \(\iota\) be a lift of \([-1]\) to \(\mathcal L=B_E\boxtimes\Xi\). Conjugation by \(\iota\) does not depend on this choice, since two lifts differ by a nonzero scalar. For \(t_1\) and \(t_2\) in the theta groups of \(B_E\) and \(\Xi\), respectively, this conjugation acts on \(t_1\boxtimes t_2\) componentwise by the involutions of the two theta groups induced by inversion.
Since \(\mu\) commutes with \([-1]\), conjugation by \(\iota\) also sends \(T_g\) to \(T_{-g}=T_g^{-1}\) for \(g=(x,-f^*x)\). Let \(\iota_\Xi\) be the involution of the theta group of \(\Xi\) induced by inversion. Then we obtain
\[
	t^{-1}\boxtimes\iota_\Xi(\psi(t))=\iota T_g\iota^{-1}=T_g^{-1}=t^{-1}\boxtimes\psi(t)^{-1}.
\]
The uniqueness of the second factor gives \(\iota_\Xi(\psi(t))=\psi(t)^{-1}\), and \(\psi(t)\) has order three, since \(\psi\) is a homomorphism.
By Lemma~\ref{lem:theta-basis}, for all covers with the given triple \((P,\lambda,\rho)\), the chosen basis of \(K\) determines the same sections \(s_j\) up to a common scalar. By Lemma~\ref{lem:theta-pullback}, the pullback by \(\mu\) of a section with divisor \(\Theta_T\) then determines the dual basis \(X_\nu\) on the base of each such cover up to a common scalar.

\begin{lemma}\label{lem:intersection}
	For \(u_{kl}\in E\) with \(3u_{kl}=p_k-q_l\), we set \(d_{kl}=[R_k-S_l]-f^*u_{kl}\).
	The points \(0\) and \(d_{kl}\) lie outside \(\Bs(\Xi)\), and \eqref{eq:axis} and \eqref{eq:chord} give the intersection divisors of the lines \(\ell(0)\) and \(\ell(d_{kl})\) with \(E\).
\end{lemma}
\begin{proof}
	For integers \(n_k\) and \(U_k=(R_1,R_2,S_1,S_2)_k\), with branch points \(v_k=f(U_k)\) and exponents \(m_k=(1,1,2,2)_k\), the \(\omega^j\)-eigenbundle of \(f_*\OO_C(T+\sum n_k U_k)\) is
	\begin{equation}\label{eq:floor}
		L^{-j}\left(\sum_k\left\lfloor(1+n_k+jm_k)/3\right\rfloor [v_k]\right),\qquad j=0,1,2 .
	\end{equation}
	In this description of the eigenbundles, for a local section \(s_{L,j}\) of \(L^{-j}\) near \(v_k\), the product \(s_{L,j}w^j\) is a local section of \(\OO_C(T+\sum_kn_kU_k)\) precisely when \(3\ord_{v_k}s_{L,j}+jm_k+1+n_k\ge0\).
	When \(n_k=0\) for every \(k\), the three divisors \(\sum_k\lfloor(1+jm_k)/3\rfloor[v_k]\), in the order \(j=0,1,2\), are \(0\), \(D_2\) and \(D_1+D_2\). Since \(L^{-2}(D_1+D_2)=L(-D_2)\), the classes of the three eigenbundles in \(\Pic^0(E)\) are \((0,-a,a)\). When we add \(R_k-S_l\) to \(T\), the divisors change by \(0\), \([p_k]-[q_l]\) and \(0\), respectively. Hence the classes become \((0,p_k-q_l-a,a)\).
	Since \(\Nm_f f^*=[3]\), and since \(\sigma\) fixes the ramification points and \(\sigma^*\) fixes \(f^*\Pic^0(E)\), we have \(\Nm_f(d_{kl})=p_k-q_l-3u_{kl}=0\) and \(\rho(d_{kl})=d_{kl}\).
	For \(z\in E[3]\), if we replace \(u_{kl}\) by \(u_{kl}+z\), then \(f^*z\in K\) is subtracted from \(d_{kl}\).
	By the projection formula, if we twist \(\OO_C(T+R_k-S_l)\) by \(f^*(z-u_{kl})\), then the three eigenbundles of the pushforward of \(\OO_C(T+R_k-S_l)\) by \(f\) are twisted by \(z-u_{kl}\). At \(f^*z+d_{kl}\), the three eigenbundles become \(z-u_{kl}\), \(z+2u_{kl}-a\) and \(z-u_{kl}+a\) in additive notation, since \(p_k-q_l=3u_{kl}\). Since each eigenbundle has degree zero, it has a nonzero section precisely when it is trivial. Thus the three eigenbundles have nonzero sections precisely when \(z=u_{kl}\), \(z=a-2u_{kl}\) and \(z=u_{kl}-a\), respectively. At \(f^*z\), the analogous conditions are \(z=0\), \(z=a\) and \(z=-a\).

	For the multiplicities, we use the determinant of cohomology. For a flat projective family of curves with projection \(p\) and a coherent sheaf \(\mathscr G\) on it that is flat over the base, \(\mathcal D(\mathscr G)=(\det Rp_*\mathscr G)^{-1}\) is a line bundle on the base.
	Its formation commutes with base change, and it is multiplicative in short exact sequences of such sheaves. Locally on the base, it is \(\det\mathcal K^1\otimes(\det\mathcal K^0)^{-1}\) for a complex \(\mathcal K^0\xrightarrow{\partial}\mathcal K^1\) of free sheaves of finite rank computing \(Rp_*\mathscr G\) \cite[arXiv v1, \S5.1, pp.~28--30]{Esteves}.
	If the fibers of \(\mathscr G\) are line bundles of degree \(g-1\) on smooth curves of genus \(g\), then \(\det\partial\) locally defines the scheme-theoretic inverse image of the theta divisor under the classifying map \cite[v2, Def.~3.1 and the construction following it, pp.~9--10]{CMK}.
	We fix \(d=0\) or \(d=d_{kl}\), and we set \(\mathcal F_d=\OO_C(T)\otimes d\) and \(\mathcal F_{d,j}=(f_*\mathcal F_d)_{\omega^j}\). Let \(\mathscr P_E\) be the Poincar\'e bundle on \(E\times\widehat E\), and let \(p_C\) and \(p_E\) be the projections from \(C\times\widehat E\) and \(E\times\widehat E\) to \(\widehat E\).
	The family \(\mathscr G=\pr_C^*\mathcal F_d\otimes(f\times1)^*\mathscr P_E\) on \(C\times\widehat E\) has the classifying map \(z\mapsto d+f^*z\) to \(J\).
	Since \(f\times1\) is finite, the projection formula identifies \((f\times1)_*\mathscr G\) with the direct sum of the three line bundles \(\pr_E^*\mathcal F_{d,j}\otimes\mathscr P_E\) on \(E\times\widehat E\). Since \(p_C=p_E\circ(f\times1)\), we obtain
	\[
		Rp_{C*}\mathscr G\simeq\bigoplus_jRp_{E*}(\pr_E^*\mathcal F_{d,j}\otimes\mathscr P_E).
	\]
	We take \(\mathcal K^0\to\mathcal K^1\) as the direct sum of complexes for the three summands. Then \(\det\partial\) is the product of their determinant sections \(\det\partial^{(j)}\).
	Each \(\mathcal F_{d,j}\) has degree \(0=g(E)-1\), and \(h^0(E,\mathcal F_{d,j}\otimes z)=1\) at the only point \(z=\mathcal F_{d,j}^{-1}\) where it is nonzero.
	The classifying map \(z\mapsto\mathcal F_{d,j}\otimes z\) of each summand is a translation. Hence, by the Riemann singularity theorem \cite[v2, Thm.~A, pp.~1--2]{CMK}, the divisor of \(\det\partial^{(j)}\) is the reduced point \([\mathcal F_{d,j}^{-1}]\).
	Since \(\widehat E\) is integral and \(\det\partial\) is not identically zero, the inverse image of \(\Theta_T\) under \(z\mapsto f^*z+d\) is the Cartier divisor \(\sum_j[\mathcal F_{d,j}^{-1}]\), where the multiplicities add when some of the points coincide.
	With the points computed above, these inverse images are the divisors
	\begin{align}
		\ell(0)\cdot E&=[0]+[a]+[-a],\label{eq:axis}\\
		\ell(d_{kl})\cdot E&=[u_{kl}]+[u_{kl}-a]+[a-2u_{kl}],\label{eq:chord}
	\end{align}
	where the notation on the left is justified at the end of this proof. The computation of these inverse images does not use Lemma~\ref{lem:theta-pullback}.
	Since these inverse images are finite, the pullback by \(\mu\) of a section with divisor \(\Theta_T\) does not vanish identically on \(E\times\{d\}\) for \(d=0\) and \(d=d_{kl}\). By Lemma~\ref{lem:theta-pullback}, its restriction to \(E\times\{d\}\) is a nonzero multiple of \(\sum_\nu s_\nu(d)X_\nu\). Hence \(0\) and \(d_{kl}\) lie outside \(\Bs(\Xi)\), and the inverse images above are the intersection divisors of \(\ell(0)\) and \(\ell(d_{kl})\) with \(E\).
\end{proof}

We denote the kernel of \(1-\rho\colon P\to P\) by \(P[1-\rho]\). We set \(G=P[1-\rho]/K\), and we let \(\mathfrak a\) and \(\mathfrak b\) be the classes of \(d_{11}\) and \(d_{12}\) in \(G\), respectively.
We fix the isomorphism \(\rho^*\Xi\to\Xi\) that acts as the identity on the fiber \((\rho^*\Xi)_0=\Xi_0\). For \(d\in P[1-\rho]\), let \(\chi(d)\) be the scalar by which this isomorphism acts from \((\rho^*\Xi)_d=\Xi_{\rho d}=\Xi_d\) to \(\Xi_d\). Pullback by \(\sigma\) on cohomology induces a map \(\varphi_d\colon \Xi_d\to\Xi_{\rho d}\), which is constructed in the proof of Lemma~\ref{lem:fixed-classes}. The fixed isomorphism \(\rho^*\Xi\to\Xi\) restricts on the fiber over \(d\) to \(\varphi_d^{-1}\), as verified at \(d=0\) in the same proof. To compute \(\varphi_d\), we use the action of \(\sigma^*\) on the summands of \(f_*\mathcal F_d\) in \eqref{eq:floor}, where \(\mathcal F_d=\OO_C(T)\otimes d\). For a local section \(s_{L,j}w^j\) with \(s_{L,j}\) pulled back from \(E\), we have \(\sigma^*(s_{L,j}w^j)=\omega^js_{L,j}w^j\).
\begin{lemma}\label{lem:fixed-classes}
	The classes \(\mathfrak a\) and \(\mathfrak b\) form a basis of \(G\) over \(\FF_3\).
	For \(d\in P[1-\rho]\), the class of \(d\) in \(G\) determines the scalar \(\chi(d)\) and whether the three evaluations \(s_0(d),s_1(d),s_{-1}(d)\) all vanish, as in the following table.
	\[
		\begin{array}{c|cccc}
			d&0&\pm \mathfrak a,\ \pm \mathfrak b&\pm(\mathfrak a+\mathfrak b)&\pm(\mathfrak a-\mathfrak b)\\\hline
			\text{all evaluations vanish}&\text{no}&\text{no}&\text{yes}&\text{yes}\\
			\chi(d)&1&1&\omega^2&\omega
		\end{array}
	\]
\end{lemma}
\begin{proof}
	For \(n\in\FF_3^4\) with \(\sum_kn_k=0\), we choose integer lifts \(N_k\) with \(\sum_kN_k=0\), and \(u\in\Pic^0(E)\) with \(3u=\sum_kN_k[v_k]\).
	In additive notation, the class of \(\OO_C(\sum_k N_k U_k)-f^*u\) in \(G\) depends only on \(n\), since \(3U_k=f^*[v_k]\), and since the representative changes by \(-f^*z\in K\) if we replace \(u\) by \(u+z\) with \(z\in E[3]\).
	As for \(d_{kl}\) in the proof of Lemma~\ref{lem:intersection}, the correction by \(f^*u\) puts the representative in \(P[1-\rho]\).
	This gives a homomorphism from \(\{n\in\FF_3^4:\sum_kn_k=0\}\) to \(G\), and we claim that
	\[
		G=\{n\in\FF_3^4:\sum n_k=0\}/\langle(1,1,2,2)\rangle .
	\]
	A vector \(n\) maps to zero exactly when \(\sum N_kU_k\) differs from the pullback of a divisor on \(E\) by \(\Div(h)\) for a function \(h\) on \(C\) with \(\Div(\sigma^*h/h)=0\).
	Then \(\sigma^*h/h=\omega^j\) for some \(j\), which gives \(h=s_{L,j}w^j\) with \(s_{L,j}\) pulled back from \(E\) and \(N_k\equiv jm_k\bmod3\).
	Conversely, the divisor of the tautological section \(w\) of \(f^*L\) has the coefficient \(m_k\) at \(U_k\).
	Hence the homomorphism induces an injection of the quotient on the right into \(G\), and this quotient has order \(3^{4-1-1}=9\).
	Since \(K=f^*E[3]\subset P[1-\rho]\) and \(P[1-\rho]=(1-\rho)^{-1}\Lambda/\Lambda\simeq\Lambda/(1-\rho)\Lambda\), where \((1-\rho)\Lambda\) has index \(3^4\) in \(\Lambda=\ZZ[\omega]^4\), we have \(|G|=3^4/|K|=9\).
	Hence this injection is also surjective.
	
	For \(d\in P[1-\rho]\), we have \(\sigma^*\mathcal F_d\simeq\mathcal F_d\), since \(\sigma^*T=T\) and \(\rho d=d\).
	Since \(\sigma^3=1\) and \(C\) is proper and connected, the action of \(\sigma\) defined by such an isomorphism has a nonzero constant as its cube, and a scalar multiple of the isomorphism defines an action of order three.
	Such an action splits \(f_*\mathcal F_d\) into the eigenbundles \(\mathcal F_j=(f_*\mathcal F_d)_{\omega^j}\) for \(j=0,1,2\).
	Two actions of order three differ by a cube root of unity, and replacing one action by the other permutes \(\mathcal F_0,\mathcal F_1,\mathcal F_2\) cyclically.
	If we replace \(d\) by \(d+f^*z\) with \(z\in E[3]\), then, by the projection formula, each \(\mathcal F_j\) is twisted by \(z\), and \(\deg\mathcal F_j\) does not change.
	Hence the class of \(d\) in \(G\) determines the degrees \((\deg\mathcal F_0,\deg\mathcal F_1,\deg\mathcal F_2)\) up to a cyclic permutation.
	Such a permutation does not change whether some \(\deg\mathcal F_j\) is positive. It also preserves the residue of \(\sum_jj\deg\mathcal F_j\) modulo three, since \(\sum_j\deg\mathcal F_j\) is the Euler characteristic of \(\mathcal F_d\), which is zero.
	For a representative \(d=\OO_C(\sum_kN_kU_k)-f^*u\) as above, with the action of \(\sigma\) used before the lemma, the \(\mathcal F_j\) are the eigenbundles of \(f_*\OO_C(T+\sum_kN_kU_k)\) twisted by \(-u\), and their degrees are given by \eqref{eq:floor} with \(N_k\) in place of \(n_k\).
	If \(N_k\) changes from \(0\) to \(1\) or \(-1\), then the triple \((\lfloor(1+N_k+jm_k)/3\rfloor)_{j=0,1,2}\) changes by \((0,1,0)\) or \((0,0,-1)\), respectively, if \(m_k=1\) and by \((0,0,1)\) or \((0,-1,0)\), respectively, if \(m_k=2\).
	
	By the definition of \(d_{kl}\) in Lemma~\ref{lem:intersection}, the lifts \((1,0,-1,0)\) and \((1,0,0,-1)\) with \(u=u_{11}\) and \(u=u_{12}\) give \(d_{11}\) and \(d_{12}\), and hence \(\mathfrak a\) and \(\mathfrak b\) are the images of these two lifts in \(G\).
	In \(\FF_3^4\), the sum and the difference of these two lifts are \((1,-1,0,0)+(1,1,2,2)\) and \((0,0,-1,1)\).
	With lifts \(N_k\in\{0,1,-1\}\), the preceding rule gives the following representatives and degrees, where \(3u=\pm([p_1]-[p_2])\) in the fourth row and \(3u=\pm([q_2]-[q_1])\) in the last row:
	\[
		\begin{array}{c|c|c|c}
			\text{class in }G&\text{integer lift }N&\text{representative}&(\deg\mathcal F_0,\deg\mathcal F_1,\deg\mathcal F_2)\\\hline
			0&0&0&(0,0,0)\\
			\pm\mathfrak a&\pm(1,0,-1,0)&\pm d_{11}&(0,0,0)\\
			\pm\mathfrak b&\pm(1,0,0,-1)&\pm d_{12}&(0,0,0)\\
			\pm(\mathfrak a+\mathfrak b)&\pm(1,-1,0,0)&\OO_C(\pm(R_1-R_2))-f^*u&(0,1,-1)\\
			\pm(\mathfrak a-\mathfrak b)&\pm(0,0,-1,1)&\OO_C(\pm(S_2-S_1))-f^*u&(0,-1,1)
		\end{array}
	\]
	In the rows of \(\pm\mathfrak a\) and \(\pm\mathfrak b\), the changes at a point \(U_k\) with \(m_k=1\) and at a point \(U_k\) with \(m_k=2\) cancel for both signs. In the last two rows, the change of sign exchanges the roles of two points \(U_k\) with the same \(m_k\), and hence it does not change the degrees.
	If \(\alpha\mathfrak a+\beta\mathfrak b=0\) with \(\alpha\) and \(\beta\) in \(\FF_3\), then \(\alpha(1,0,-1,0)+\beta(1,0,0,-1)=c(1,1,2,2)\) for some \(c\in\FF_3\), and the second coordinate gives \(c=0\) and then \(\alpha=\beta=0\).
	Hence \(\mathfrak a\) and \(\mathfrak b\) form a basis of \(G\), and the nine classes in the table exhaust \(G\).
	Similarly, \(d_{21}\) and \(d_{22}\) represent the images of \((0,1,-1,0)\) and \((0,1,0,-1)\), respectively, and since \((0,1,-1,0)+(1,0,0,-1)=(0,1,0,-1)+(1,0,-1,0)=(1,1,2,2)\), we have
	\[
		([d_{kl}])_{k,l}=\left(\begin{smallmatrix} \mathfrak a&\mathfrak b\\-\mathfrak b&-\mathfrak a\end{smallmatrix}\right).
	\]
	
	For \(z\in E\), the projection formula shows that \(f^*z+d\in\Theta_T\) if and only if \(\mathcal F_j\otimes z\) has a nonzero section for some \(j\).
	If some \(\mathcal F_j\) has positive degree, this holds for every \(z\in E\), and the invariant tensor \(\sum_\nu X_\nu\otimes s_\nu\) of Lemma~\ref{lem:theta-pullback} vanishes identically on \(E\times\{d\}\).
	Hence we have \(\sum_\nu s_\nu(d)X_\nu=0\), and the linear independence of \(X_0,X_1,X_2\) gives \(s_0(d)=s_1(d)=s_{-1}(d)=0\).
	If all three degrees vanish, each \(\mathcal F_j\otimes z\) has a nonzero section for exactly one \(z\), and \(d\notin\Bs(\Xi)\) as in the proof of Lemma~\ref{lem:intersection}.
	With the degrees in the table above, this gives the first row of the table in the lemma.
	
	Let \(\pr_C\) and \(\pr_P\) be the projections from \(C\times P\) to \(C\) and \(P\), respectively, and let \(\mathscr P\) be the Poincar\'e bundle on \(C\times J\) trivialized along \(\{R_1\}\times J\).
	For the inclusion \(i\colon P\hookrightarrow J\), we set \(\mathscr P_P=(1\times i)^*\mathscr P\) and
	\[
		\mathcal F=\pr_C^*\OO_C(T)\otimes\mathscr P_P.
	\]
	Since \(f\) is finite, we have \(H^k(C,\mathcal F_d)_{\omega^j}=H^k(E,\mathcal F_j)\).
	As in the proof of Lemma~\ref{lem:intersection}, the divisor of the determinant section of \(\mathcal D(\mathcal F)\) is \(\Theta_T|_P\), and hence \(\Xi\simeq\mathcal D(\mathcal F)\).
	Since \(\sigma\) fixes \(R_1\), the line bundles \((\sigma\times1)^*\mathscr P_P\) and \((1\times\rho)^*\mathscr P_P\) are trivial on \(\{R_1\}\times P\) and on \(C\times\{0\}\).
	Since \(\rho d=\sigma^*d\), both are families of line bundles of degree zero on \(C\) parametrized by \(P\) with the classifying map \(d\mapsto\rho d\) to \(J\).
	Hence they are isomorphic by the universal property of \(\mathscr P\) \cite[III, Thm.~1.7, p.~88]{MilneAV}.
	Together with the isomorphism \(\sigma^*\OO_C(T)\to\OO_C(T)\) given by \(\sigma^*T=T\), this gives an isomorphism \(\varphi_{\mathcal F}\colon(\sigma\times1)^*\mathcal F\to(1\times\rho)^*\mathcal F\).
	We apply \(\mathcal D\) to \(\varphi_{\mathcal F}\circ(\sigma\times1)^*\) and obtain \(\varphi\colon\Xi\to\rho^*\Xi\).
	Since \(\deg\mathcal F_d=\deg T=g(C)-1\), the Riemann--Roch theorem gives \(h^0(C,\mathcal F_d)=h^1(C,\mathcal F_d)\).
	Hence, if we multiply the restriction of \(\varphi_{\mathcal F}\) to \(C\times\{d\}\) by a nonzero constant, then the induced map on \(\mathcal D(\mathcal F)_d\) is multiplied by this constant raised to the power \(h^1(C,\mathcal F_d)-h^0(C,\mathcal F_d)=0\).
	For \(\rho d=d\), we choose this constant so that the restriction of \(\varphi_{\mathcal F}\) defines an action of \(\sigma\) of order three on \(\mathcal F_d\), and we take the eigenbundles \(\mathcal F_j\) for this action.
	For the complex \(\mathcal K^0\to\mathcal K^1\) in the proof of Lemma~\ref{lem:intersection}, the determinant section takes values in \(\det\mathcal K^1\otimes(\det\mathcal K^0)^{-1}\), whose fiber is \(\det H^1\otimes(\det H^0)^{-1}\).
	For \(\rho d=d\), the identification \(H^k(C,\mathcal F_d)_{\omega^j}=H^k(E,\mathcal F_j)\) and the Riemann--Roch theorem on \(E\) give
	\[
		\varphi_d=\prod_{j=0}^2(\omega^j)^{h^1(\mathcal F_j)-h^0(\mathcal F_j)}
		=\omega^{-\sum_j j\deg\mathcal F_j},\qquad
		\chi(d)=\varphi_d^{-1}=\omega^{\sum_j j\deg\mathcal F_j}.
	\]
	Since \(\deg\mathcal F_j=0\) for \(j=0,1,2\) at \(d=0\), the formula for \(\varphi_d\) gives \(\varphi_d|_{d=0}=1\).
	Two isomorphisms \(\rho^*\Xi\to\Xi\) differ by a nowhere vanishing function on \(P\), hence by a constant.
	Thus \(\varphi^{-1}\colon\rho^*\Xi\to\Xi\) is the normalized isomorphism defining \(\chi\).
	Modulo three, the sum \(\sum_j j\deg\mathcal F_j\) takes the values \(0\), \(-1\) and \(1\) for the degrees \((0,0,0)\), \((0,1,-1)\) and \((0,-1,1)\), respectively, and for their cyclic permutations. This gives the last row of the table in the lemma.
	In particular, \(\chi(d)\) depends only on the class of \(d\) in \(G\), and the resulting function on \(G\) is also denoted by \(\chi\).
\end{proof}

To recover the labels of the branch points, we choose an ordered pair \((d^{(1)},d^{(2)})\) in \(G\) with one element from each of the two pairs \(\{\mathfrak a,-\mathfrak a\}\) and \(\{\mathfrak b,-\mathfrak b\}\) of nonzero classes at which not all evaluations vanish. We also require \(\chi(d^{(1)}-d^{(2)})=\omega\). By the last row of the table in Lemma~\ref{lem:fixed-classes}, we have
\[
	\chi(\pm(\mathfrak a+\mathfrak b))=\omega^2,\qquad \chi(\pm(\mathfrak a-\mathfrak b))=\omega,
\]
and hence this condition holds exactly for equal choices of signs. Thus the possible ordered pairs are \((\mathfrak a,\mathfrak b)\), \((\mathfrak b,\mathfrak a)\), \((-\mathfrak b,-\mathfrak a)\) and \((-\mathfrak a,-\mathfrak b)\). For the transpositions \((p_1\,p_2)\) and \((q_1\,q_2)\) of the points of \(D_1\) and of \(D_2\), respectively, we obtain
\[
	\begin{array}{c|cccc}
		g&1&(q_1\,q_2)&(p_1\,p_2)&(p_1\,p_2)(q_1\,q_2)\\\hline
		g(\mathfrak a,\mathfrak b)&(\mathfrak a,\mathfrak b)&(\mathfrak b,\mathfrak a)&(-\mathfrak b,-\mathfrak a)&(-\mathfrak a,-\mathfrak b).
	\end{array}
\]
Thus \(\mathrm{Sym}_2\times\mathrm{Sym}_2\) acts simply transitively on these four ordered pairs. The four permutations \(g\) are all the relabelings of the branch points that preserve the exponents, and the pairs \(g(\mathfrak a,\mathfrak b)\) follow from the matrix \(([d_{kl}])_{k,l}\) in the proof of Lemma~\ref{lem:fixed-classes}.

\subsection{The Hesse cubic}
\begin{lemma}\label{lem:hesse-embedding}
	In the coordinates \(X=\Transpose{(X_0,X_1,X_2)}\) dual to the basis of Lemma~\ref{lem:theta-basis}, the image of \(E\) under \(|3[0]|\) has the equation \(X_0^3+X_1^3+X_2^3=3kX_0X_1X_2\) for some \(k\in\CC\) with \(k^3\ne1\). The point \(0\in E\) maps to \(O=(0:1:-1)\), and the line \(X_1=X_2\) cuts out on the cubic the three nonzero points of order two.
\end{lemma}
\begin{proof}
	Let \(x_\Psi\) and \(x_\Upsilon\) be the elements of \(E[3]\) corresponding under \(x\mapsto-f^*x\) to the basis of \(K\) used to define \(\Psi\) and \(\Upsilon\).
	By Lemma~\ref{lem:theta-pullback}, the invariant tensor gives
	\[
		[X(z+x_\Psi)]=[\Transpose{(\Psi^{-1})}X(z)],\qquad
	[X(z+x_\Upsilon)]=[\Transpose{(\Upsilon^{-1})}X(z)],
	\]
	where \(X(z)\) is a column of homogeneous coordinates of the image of \(z\in E\), and the clock and shift matrices act on the column \(\Transpose{(s_0(d),s_1(d),s_{-1}(d))}\) for \(d\in P\).
	By the proof of Lemma~\ref{lem:theta-pullback}, the complete linear system \(|3[0]|\) embeds \(E\) as a smooth plane cubic curve, and the homogeneous ideal of this curve is generated by an irreducible cubic form \(F_{\rm cub}\).
	By the preceding display, each \(g\in\{\Transpose{(\Psi^{-1})},\Transpose{(\Upsilon^{-1})}\}\) maps the curve onto itself and acts on it as translation by a nonzero point of \(E[3]\).

	We claim that \(F_{\rm cub}\circ g=F_{\rm cub}\) for each such \(g\).
	Since \(F_{\rm cub}\circ g\) vanishes on the curve and has degree three, we have \(F_{\rm cub}\circ g=c_gF_{\rm cub}\) for a nonzero constant \(c_g\).
	Since \(g^3=1\), the eigenvalue of an eigenvector \(v\) of \(g\) is a cube root of unity, and the homogeneity of degree three gives \(F_{\rm cub}(gv)=F_{\rm cub}(v)\).
	The point \([v]\) is fixed by \(g\), and hence it lies off the curve, on which \(g\) acts without fixed points.
	Thus \(F_{\rm cub}(v)\ne0\), and the equality \(c_gF_{\rm cub}(v)=F_{\rm cub}(v)\) gives \(c_g=1\).

	The cubic forms invariant under both matrices form the space spanned by \(X_0^3+X_1^3+X_2^3\) and \(X_0X_1X_2\).
	By Lemma~\ref{lem:theta-basis}, we have \(\Transpose{(\Psi^{-1})}=\diag(1,\omega^{-1},\omega)\), and this matrix multiplies \(X_1\) by \(\omega^{-1}\) and \(X_2\) by \(\omega\).
	Hence its invariant cubic forms are spanned by the monomials whose degrees in \(X_1\) and in \(X_2\) are congruent modulo three, namely \(X_0^3\), \(X_1^3\), \(X_2^3\) and \(X_0X_1X_2\).
	On this span, the shift matrix \(\Transpose{(\Upsilon^{-1})}\) cyclically permutes the three pure cubes and fixes \(X_0X_1X_2\).
	Since \(X_0X_1X_2\) is reducible, the coefficient of \(X_0^3+X_1^3+X_2^3\) in \(F_{\rm cub}\) is nonzero. After we rescale \(F_{\rm cub}\), we have \(F_{\rm cub}=X_0^3+X_1^3+X_2^3-3kX_0X_1X_2\) for some \(k\in\CC\).
	For \(k^3=1\), all partial derivatives of \(F_{\rm cub}\) vanish at the point \((1:k:k)\) of the curve.
	Since the curve is smooth, we have
	\[
		E_k:\quad X_0^3+X_1^3+X_2^3=3kX_0X_1X_2,\qquad k^3\ne1 .
	\]

	By the symmetry of the lifts, the inversion of \(P\) sends \(s_j\) to a common scalar times \(s_{-j}\).
	The lift \(\iota\) of \([-1]\) introduced after Lemma~\ref{lem:theta-pullback} conjugates each operator \(T_g\) of that lemma to \(T_{-g}\). Hence \(\iota\) preserves the line spanned by the invariant tensor.
	Hence the inversion of \(E\) is induced by the projectivity exchanging \(X_1\) and \(X_2\), whose fixed locus in the plane is the line \(X_1=X_2\) together with the point \((0:1:-1)\).
	Since the fixed points of the inversion of \(E\) are the points of \(E[2]\), we have
	\[
		E[2]=E_k\cap\bigl(\{X_1=X_2\}\cup\{(0:1:-1)\}\bigr).
	\]
	The line \(X_1=X_2\) meets \(E_k\) in at most three points, and \(E[2]\) has four points.
	Hence \((0:1:-1)\) lies in \(E[2]\), and the other three points of \(E[2]\) form the intersection of the line with \(E_k\), each with multiplicity one.
	Since hyperplane divisors are equivalent to \(3[0]\), these three collinear points sum to zero.
	Among triples of distinct points in \(E[2]\), only the three nonzero elements have sum zero.
	Hence the line \(X_1=X_2\) cuts out the three nonzero points of order two, and the point \(0\) maps to \(O=(0:1:-1)\).
\end{proof}

\subsection{Recovering the cover from three lines}\label{sec:inverse}
In this subsection, we write the three sections as theta series in the period matrix \(\tau_\theta\). Then the coefficients of the lines in Lemma~\ref{lem:intersection} become values of theta functions. We use the marking of Section~\ref{sec:marking} and the basis of differentials with period matrix \(\Pi_\theta=\binom{\tau_\theta}{\Delta}\). For rows \(m=(m_1,\ldots,m_4)\) and \(n=(n_1,\ldots,n_4)\) of integers, the integrals of the differentials over the cycle \(\sum_{j=1}^4(m_jA_j+n_jB_j)\) form the row \(m\tau_\theta+n\Delta\).
\begin{definition}
	For row vectors \(\alpha\), \(\beta\) and \(\zeta\), the theta function with characteristic \([\alpha,\beta]\) is defined by
	\[
		\vartheta_{[\alpha,\beta]}(\zeta,\tau_\theta)=
		\sum_{n\in\ZZ^4+\alpha}
		\exp\!\left(\pi\sqrt{-1} n\tau_\theta\Transpose n+2\pi\sqrt{-1} n\Transpose{(\zeta+\beta)}\right).
	\]
	We set \(\boldsymbol s(z)=(s_0(z),s_1(z),s_{-1}(z))\), where
	\[
		s_j(z)=\vartheta_{[(1/2,1/2,0,j/3),(1/2,1/2,0,0)]}(\Transpose z,\tau_\theta).
	\]
\end{definition}
We set \(\alpha_j=(1/2,1/2,0,j/3)\) and \(\beta=(1/2,1/2,0,0)\). For \(\mathbf l=\tau_\theta m+\Delta n\), with columns \(m\) and \(n\) in \(\ZZ^4\), we reindex the series and obtain
\[
	s_j(z+\mathbf l)=a_{\mathbf l}(z)s_j(z),\qquad
	a_{\mathbf l}(z)=
	e^{-\pi\sqrt{-1}\Transpose m\tau_\theta m-2\pi\sqrt{-1}\Transpose m z+2\pi\sqrt{-1}(\alpha_j\Delta n-\beta m)} .
\]
Since the term \(jn_4\) in \(\alpha_j\Delta n\) is integral, this multiplier is common to the three series, which are therefore sections of one line bundle. We normalize the isomorphism from this line bundle to its pullback by inversion to be the identity on the fiber over \(0\). On the fiber over the class of \(-\mathbf l/2\) in \(P[2]\), this isomorphism acts by
\[
	a_{\mathbf l}(-\mathbf l/2)=(-1)^{\Transpose m\Delta n+(1,1,0,0)(m+n)} .
\]
Modulo two, \(\Transpose m\Delta n+(1,1,0,0)(m+n)\) is a quadratic form in \((m,n)\). By \cite[Lemma~4.6.2, p.~90, and \S4.7, (2), p.~95]{BL}, this quadratic form determines the symmetric line bundle for a fixed polarization. This form is invariant under \(r\) on the sublattices of rank \(2\) spanned by \(A_1,B_1\) and by \(A_2,B_2\), and on the sublattice of rank \(4\) spanned by \(A_3,A_4,B_3,B_4\). On each of the two sublattices of rank \(2\), the endomorphism \(r\) acts on \((m,n)\) modulo two by \((m,n)\mapsto(m+n,m)\), which preserves \(mn+m+n\). On the sublattice spanned by \(A_3,A_4,B_3,B_4\), the endomorphism \(r\) preserves the sublattices spanned by \(A_3,A_4\) and by \(B_3,B_4\), and it preserves the intersection pairing between them. Hence \(r\) also preserves the term \(\Transpose m\Delta n\) of this form on this sublattice. Since the form is invariant under \(r\) and \(\rho^\vee\lambda\rho=\lambda\), the symmetric line bundle with this quadratic form is fixed by \(\rho^*\). By the uniqueness in Lemma~\ref{lem:theta-basis}, this line bundle is \(\Xi\). Hence the series are sections of \(\Xi\).
By the definition of the series, translation by \(B_4/3\) multiplies \(s_j\) by \(\omega^j\). If we complete the square in each term, then the summation index \(n\) is shifted by \((0,0,0,1/3)\). Since the last entry of the lower characteristic \(\beta\) is zero, this shift contributes no root of unity. Thus, with the last diagonal entry \((\tau_\theta)_{44}\) of \(\tau_\theta\) and the last entry \(z_4\) of \(z\), we have
\[
	s_j\bigl(z+\tau_\theta\Transpose{(0,0,0,1/3)}\bigr)=
	e^{-\pi\sqrt{-1}(\tau_\theta)_{44}/9-2\pi\sqrt{-1}z_4/3}\,s_{j+1}(z).
\]
By substituting \(-n\) for \(n\) and shifting both characteristics by \(-2\beta\), we obtain \(s_j(-z)=s_{-j}(z)\). After the substitution, the characteristic is \((\alpha_{-j}-2\beta,-\beta)\). The shift of the upper characteristic preserves the coset over which the sum runs, and the shift of the lower characteristic contributes the factor \(e^{-4\pi\sqrt{-1}\alpha_{-j}\Transpose\beta}=1\). Hence the two operators induced by the translations by \(B_4/3\) and \(\tau_\theta\Transpose{(0,0,0,1/3)}\), with the common factor removed, are the symmetric lifts acting by the clock and shift matrices. These operators have order three, since \(\omega^{3j}=1\) and \(s_{j+3}=s_j\). Since the only nontrivial elementary divisor is \(d_4=3\), the classes of \(B_4/3\) and \(A_4/3\) modulo \(\Lambda\) form a basis of \(K\). By the formula for \(s_j\bigl(z+\tau_\theta\Transpose{(0,0,0,1/3)}\bigr)\) and the multiplication of \(s_j\) by \(\omega^j\) under translation by \(B_4/3\), the lifts of the translations by \(B_4/3\) and \(A_4/3\) satisfy \(\Psi\Upsilon=\omega\Upsilon\Psi\). For this ordered basis, Lemma~\ref{lem:theta-basis} identifies the three series with the three sections, up to a common scalar.
\begin{lemma}\label{lem:three-rows-paths}
	With the marking of Section~\ref{sec:marking} and the ordered basis \(B_4/3,A_4/3\bmod\Lambda\) of \(K\), we use for \(j=1,2\) the path from \(S_j\) to \(R_1\) described as follows. At the base point with real branch points, the path is \(-\tilde I_1\) for \(j=1\) and \(-(\tilde I_1+\tilde I_2+\tilde I_3)\) for \(j=2\). Elsewhere, the path is transported with the marking. The image of this path under \(f\) runs from \(q_j\) to \(p_1\), and we lift it to a path in \(\CC\). The difference between the final and initial points of this lift does not depend on the lift. Let \(u_{1j}\in E\) be the class of one third of this difference. Then the projective coefficients of the lines \(V_0=\ell(0)\) and \(V_j=\ell(d_{1j})\) for \(j=1,2\) are
	\begin{equation}\label{eq:three-rows}
		\begin{aligned}
			V_0&=\boldsymbol s(0),\\
			V_1&=\boldsymbol s\bigl(\Transpose{\Pi_\theta}\Transpose{(1,2,0,0,2,2,0,0)}/3\bigr),\\
			V_2&=\boldsymbol s\bigl(\Transpose{\Pi_\theta}\Transpose{(2,2,0,0,1,2,0,0)}/3\bigr).
		\end{aligned}
	\end{equation}
\end{lemma}
\begin{proof}
	We first explain why \(u_{1j}\) is defined by a path. By this definition, the integral of \(f^*dz\) along the path is three times a lift of \(u_{1j}\) to \(\CC\), not only a class modulo periods. The differential of \(\mu\) identifies \(\Lie J\) with \(\Lie E\oplus\Lie P\). The path from \(S_j\) to \(R_1\) determines a lift of \([R_1-S_j]\) to \(\Lie J\) by integration. Since \(\Nm_f f^*=[3]\) and \(\Nm_f|_P=0\), its component in \(\Lie E\) is the integral of \(f^*dz/3\) and represents \(u_{1j}\).
	Each differential \(\eta\) in a nontrivial eigenspace of \(\sigma^*\) on \(H^0(C,\omega_C)\) vanishes on the tangent space of \(f^*E\), since this space is fixed by \(\sigma\) and \((1+\sigma^*+(\sigma^*)^2)\eta=0\). Hence the row of integrals of these differentials along the path represents \(d_{1j}\) itself, and not only its class modulo \(K\).
	For a path \(\tilde I\) between ramification points, \((1-r)\tilde I\) is a cycle because \(r\) fixes its endpoints. Since \((2+r)(1-r)=3-(1+r+r^2)\) and the pullback by \(1+r+r^2\) of each of these differentials vanishes, integration gives
	\[
		\int_{\tilde I}\eta=\tfrac13\int_{(2+r)(1-r)\tilde I}\eta,\qquad
		\int_{S_1}^{R_1}\eta=-\tfrac13\int_{(2+r)c_1}\eta,
	\]
	where the second integral is taken along the path \(-\tilde I_1\). The path \(S_1\to R_2\) is \(\tilde I_2\), and the path \(S_2\to R_1\) is the reverse of \(\tilde I_1+\tilde I_2+\tilde I_3\). Since \(c_1+c_3=-r(c'_1+c'_3)=0\), the integrals along these two paths are represented by \((2+r)c_2/3\) and \(-(2+r)c_2/3\), respectively. By using \(c_2=r(e_1-e_2)\), \(c_1=e_1+c_2\) and \(r^2=-1-r\), we see that three times the cycles representing the integrals for \(V_1\) and \(V_2\) are
	\[
		-(1+2r)e_1+(r-1)e_2,\qquad (1-r)(e_1-e_2).
	\]
	Their coordinates with respect to \(A_1\), \(A_2\), \(B_1\) and \(B_2\) are the rows of
	\[
		\begin{pmatrix}-2&-1&-1&-1\\-1&-1&1&-1\end{pmatrix}
		\equiv\begin{pmatrix}1&2&2&2\\2&2&1&2\end{pmatrix}\pmod3 .
	\]
	If we change these coordinates by multiples of three, the argument changes by a period \(\mathbf l\), which multiplies the three series by the common factor \(a_{\mathbf l}\). Hence the projective point does not change.
	This gives \eqref{eq:three-rows}.
\end{proof}
Since \(s_j(-z)=s_{-j}(z)\), the last two coefficients of \(\ell(0)\) are equal. We denote the cubic of Lemma~\ref{lem:hesse-embedding} by \(E_k\).

\begin{definition}
	We set \(V_0=\ell(0)\) and \(V_j=\ell(d_{1j})\) for \(j=1,2\). When the last two coordinates of \(V_0\) are nonzero, we define \(\alpha\) by \(V_0=(\alpha:1:1)\). For \(j=0,1,2\), the line with these coefficients is also denoted by \(V_j\). For either \(V_1\) or \(V_2\) with coordinates \((x:y:z)\) and \(xyz\ne0\), we set \(\mathfrak h_1=(x^3+y^3+z^3)/(xyz)\) and \(\mathfrak h_2=(x^3y^3+y^3z^3+z^3x^3)/(xyz)^2\).
\end{definition}

\begin{proposition}\label{prop:inverse}
	On a dense open subset of \(\HH\), the three points \(V_0,V_1,V_2\) of the dual projective plane recover the following data. From \(V_0\) and either of the lines \(V_1\) and \(V_2\), we obtain
	\begin{equation}\label{eq:hesse-inverse}
		k=\frac{\mathfrak h_1^2-3\alpha^2\mathfrak h_1+(\alpha^3-4)\mathfrak h_2+9\alpha}
		{3(\alpha^3-\alpha^2\mathfrak h_2+\alpha \mathfrak h_1-1)} .
	\end{equation}
	We take one of the two points of the divisor \(V_0\cdot E_k-[O]\) as \(a\). On \(V_j\cdot E_k\), we take the ordered pair \((u_j,u_j-a)\) of points whose difference is \(a\). We obtain \(E_k\) together with the points and the cube root given by \eqref{eq:recover} with \(b_j=3u_j\).
\end{proposition}
\begin{proof}
	\textit{Elimination.} We work on the open subset where the last two coordinates of \(V_0\) are nonzero, on which \(\alpha\) is defined. By \eqref{eq:axis} and \eqref{eq:chord}, the divisor \(V_j\cdot E_k\) contains two points whose difference \(a\) lies on \(V_0\). We eliminate these points to obtain an equation for \(k\). We take the coordinates of either \(V_1\) or \(V_2\) in the chart \((b_V:c_V:1)\), and we set \(P(t)=(1,t,-b_V-c_Vt)\).
	With the cubic form \(F_{\rm cub}=X_0^3+X_1^3+X_2^3-3kX_0X_1X_2\) normalized in the proof of Lemma~\ref{lem:hesse-embedding}, we have \(F_{\rm cub}(P(t))=f(t)=At^3+Bt^2+Ct+D\), where \(A=1-c_V^3\), \(B=3(kc_V-b_Vc_V^2)\), \(C=3(kb_V-b_V^2c_V)\) and \(D=1-b_V^3\).
	Let \(\iota_{E_k}\) be the interchange of the last two coordinates, which is the inversion of \(E_k\) by the proof of Lemma~\ref{lem:hesse-embedding}. For two distinct roots \(t_1\) and \(t_2\) of \(f\), we set \(Q_1=P(t_1)\) and \(Q_2=\iota_{E_k}P(t_2)\).
	Since three collinear points sum to zero, the difference of \(P(t_1)\) and \(P(t_2)\) is the negative of the third point on the line through \(Q_1\) and \(Q_2\). The expansion \(F_{\rm cub}(sQ_1+tQ_2)=st(s\,\nabla F_{\rm cub}(Q_1)\cdot Q_2+t\,\nabla F_{\rm cub}(Q_2)\cdot Q_1)\) along the secant shows that this third point is \((\nabla F_{\rm cub}(Q_2)\cdot Q_1)Q_1-(\nabla F_{\rm cub}(Q_1)\cdot Q_2)Q_2\) for general values of the parameters.
	Since \(V_0(P(t))=\alpha-b_V+(1-c_V)t=V_0(\iota_{E_k}P(t))\), the condition that the difference lies on \(V_0\) is the vanishing of \(V_0(Q_1)\nabla F_{\rm cub}(Q_2)\cdot Q_1-V_0(Q_2)\nabla F_{\rm cub}(Q_1)\cdot Q_2\). Before we impose \(f(t_1)=f(t_2)=0\), this expression is \(3(t_1-t_2)\) times \(m_0+m_1(t_1+t_2)+m_2t_1t_2\), where
	\[
		\begin{aligned}
			m_0&=\alpha b_V^2-\alpha b_Vk-b_V^3+b_V^2c_Vk-c_V+1,\\
			m_1&=\alpha b_V-\alpha c_Vk-b_V^2c_V+b_Vc_V^2k,\\
			m_2&=-\alpha c_V^2+\alpha c_V-b_Vc_V^2+b_V+c_V^3k-k.
		\end{aligned}
	\]
	For the remaining root \(t\) of \(f\), the relations \(A(t_1+t_2)=-B-At\) and \(At_1t_2=C+Bt+At^2\) turn \(A(m_0+m_1(t_1+t_2)+m_2t_1t_2)\) into \(g(t)=Am_0+(-B-At)m_1+(C+Bt+At^2)m_2\). When \(P(t_1)\) and \(P(t_2)\) are the points \(u_j\) and \(u_j-a\), their difference \(a\) lies on \(V_0\), and hence \(g\) vanishes at the remaining root.
	To eliminate this root, we assume \(A=1-c_V^3\ne0\), which is part of the condition \(b_Vc_V(1-c_V^3)\ne0\) in the step on the domain and uniqueness. With the companion matrix \(\Phi\) of multiplication by \(t\) on \(\CC[t]/(f)\), we have \(\Resultant_t(f,g)=A^2\det g(\Phi)\). We expand this determinant and factor the resulting polynomial as
	\[
		\begin{split}
			 & (c_V-1)^6(c_V^2+c_V+1)^3 (b_Vc_V)^2(k^3-1)                              \\
			 & \quad{}\cdot\{3k(\alpha^3-\alpha^2\mathfrak h_2+\alpha \mathfrak h_1-1)
			-\mathfrak h_1^2+3\alpha^2\mathfrak h_1-(\alpha^3-4)\mathfrak h_2-9\alpha\}.
		\end{split}
	\]
	\textit{Domain and uniqueness.} The factors outside the braces are nonzero when \(b_Vc_V(1-c_V^3)\ne0\) and \(E_k\) is smooth. The expression in braces is linear in \(k\), and its coefficient \(3(\alpha^3-\alpha^2\mathfrak h_2+\alpha \mathfrak h_1-1)\) is the denominator of \eqref{eq:hesse-inverse}. To see that this coefficient is not identically zero, we take \(k=2\) and \(a=(1:2:3)\), for which \(\alpha=-5\) and the chord through \(-a\) and \(-2a\) has coordinates \((x:y:z)=(167:17:-109)\). Then we have
	\[
		(\alpha x^2-yz,\alpha y^2-zx,\alpha z^2-xy)=(-137592,16758,-62244).
	\]
	The product of these three entries is \((xyz)^2(\alpha^3-\alpha^2\mathfrak h_2+\alpha\mathfrak h_1-1)\).
	The space of triples \((k,a,u)\) is open in the fiber square of the smooth family of the Hesse cubics \(E_k\) over \(k^3\ne1\). Since the projection of this fiber square is smooth with irreducible fibers over an irreducible base, the fiber square and the nonempty open subset of triples \((k,a,u)\) are irreducible by \cite[Prop.~3.24, p.~76]{GW}. Hence the coefficient of \(k\) is nonzero on a dense open subset of the space of triples \((k,a,u)\). Since \(u_1\) and \(u_2\) vary independently for fixed general \(k\) and \(a\), each projection \((k,a,u_1,u_2)\mapsto(k,a,u_j)\) is dominant. Hence the lines \(V_1\) and \(V_2\) can satisfy these open conditions simultaneously.
	If \(2a\ne0\) and \(3u\notin\{0,a,2a,3a\}\), then the divisor \([u]+[u-a]+[a-2u]\) has three distinct points and only one ordered pair with difference \(a\), since the differences of its points come in the opposite pairs \(\pm a\), \(\pm(3u-a)\) and \(\pm(3u-2a)\). Thus \eqref{eq:axis}, \eqref{eq:chord} and \eqref{eq:recover} give the data of the proposition for either choice of \(a\) on the line \(V_0\).

	\textit{Changes of choices.} The divisor \(V_0\cdot E_k-[O]\) is \([a]+[-a]\), and if we replace \(a\) by \(-a\), then \(u_j\) changes to \(u_j-a\). The values of \(b_j\), \(p_1\) and \(p_2\) obtained from \(-a\) in place of \(a\) are denoted by \(b'_j\), \(p'_1\) and \(p'_2\). By \(b_j=3u_j\) and \eqref{eq:recover}, we have
	\[
		b'_j=3(u_j-a)=b_j-3a,\qquad p'_1=b_1-3a,\qquad p'_2=-b_2 .
	\]
	Under the map \(x\mapsto q_2-x\), the ordered pairs \((p_1,p_2)\) and \((q_1,q_2)=(0,q_2)\) transform as
	\[
		(p_1,p_2)\longmapsto(-b_2,b_1-3a)=(p'_2,p'_1),\qquad
		(0,q_2)\longmapsto(q_2,0).
	\]
	Since this map preserves \(D_2\) and acts on \(\Pic^0(E)\) by inversion, as \([q_2-x]-[q_2]\sim[-x]-[0]\) for \(x\in E\), it transports \(\OO_E(D_2)\otimes a\) to \(\OO_E(D_2)\otimes(-a)\), which is the cube root \(L\) of \eqref{eq:recover} for \(-a\). A nonzero scalar multiple of \(\phi\) corresponds to a rescaling of \(w\). If we replace \(u_j\) by \(u_j+z\) with \(z\in E[3]\), then \(b_j=3u_j\) does not change. The divisor \(V_j\cdot E_k\) is translated by \(z\), since \(a-2(u_j+z)=(a-2u_j)+z\).
	A change of symplectic basis of \(K\) changes the columns \(X\) and \(s\) of the bases \(X_0,X_1,X_2\) and \(s_0,s_1,s_{-1}\) to \(\Transpose{(M^{-1})}X\) and \(Ms\), respectively, for an invertible matrix \(M\). Since \(\Transpose{X}M^{-1}Ms=\Transpose Xs\), the resulting projective change of coordinates carries \(E_k\) and the divisors \(V_j\cdot E_k\) to the cubic and the divisors obtained from the new basis. Thus both bases give isomorphic data \((E,D_1,D_2,L,\phi)\) wherever the construction of the proposition applies to both bases.
\end{proof}

For \(\alpha\ne0\), if we clear the denominator in \eqref{eq:hesse-inverse}, then we obtain, as \(k\) varies, the pencil of plane sextics in \cite[arXiv version, \S5, (5.1), p.~14]{DLPU}, whose parameter in (5.1) is \(1/(\alpha^3-4+3k\alpha^2)\) in \(\PP^1\).

\begin{theorem}\label{th:inverse-body}
	On a dense open subset of \(\HH\), the three points \(V_0,V_1,V_2\) of the dual projective plane given by \eqref{eq:three-rows} determine the base curve \(E\) as the Hesse cubic \(E_k\) of parameter \(k\) given by \eqref{eq:hesse-inverse}. The lines defined by \(V_0,V_1,V_2\) meet \(E_k\) in points that give \(a\), \(b_1\) and \(b_2\), and these give the four branch points and the cube root \(L\) by \eqref{eq:recover}. Equation~\eqref{eq:cover-equation} gives the cover with its generator. The construction uses a symplectic basis of \(E[3]\), an ordering of the two points in each of \(D_1\) and \(D_2\), and points \(u_j\in E\) with \(3u_j=b_j\) for \(j=1,2\). Up to isomorphism, the cover with its generator does not depend on these choices.
\end{theorem}
\begin{proof}
	We have \(L=\OO_E([O]+[q_2+a])\). Let \(g_{P,Q}\) be the ratio on \(E\) of linear forms defining the lines through \(P\) and \(Q\) and through \(P+Q\) and \(O\), respectively, where the tangent is used at a repeated point and \(g_{P,O}=1\). For a quadruple \(\boldsymbol p=(P_1,\ldots,P_4)\) of points of \(E\), we define a function \(G_{\boldsymbol p}\) by the first formula of the following display, and the second gives the divisor of \(g_{P,Q}\):
	\[
		G_{\boldsymbol p}=\prod_{j=2}^4g_{P_1+\cdots+P_{j-1},P_j},\qquad
		\Div(g_{P,Q})=[P]+[Q]-[P+Q]-[O] .
	\]
	The normalization of the curve defined by
	\begin{equation}\label{eq:cover-equation}
		w^3=G_{(p_1,p_2,q_2,q_2)}/G_{(q_2+a,q_2+a,q_2+a,O)}
	\end{equation}
	is the cover, and \(\sigma^*w=\omega w\). To see this, we compute the divisor of \(G_{\boldsymbol p}\) as a telescoping sum:
	\[
		\Div G_{\boldsymbol p}=\sum_{j=1}^4[P_j]-\left[\sum_{j=1}^4P_j\right]-3[O].
	\]
	Since \(p_1+p_2+2q_2=3(q_2+a)\), the terms involving the sums cancel, and we obtain
	\[
		\Div\!\left(G_{(p_1,p_2,q_2,q_2)}/G_{(q_2+a,q_2+a,q_2+a,O)}\right)
		=D_1+2D_2-3([O]+[q_2+a]).
	\]

	Theorem~\ref{th:inverse} follows from Proposition~\ref{prop:inverse} and \eqref{eq:cover-equation}, together with the four relabelings following Lemma~\ref{lem:fixed-classes}. The construction of Proposition~\ref{prop:inverse} applies on the locus where \(V_0\) admits the normalization \((\alpha:1:1)\) and where, for \(j=1,2\), the coordinates of \(V_j\) have the form \((b_V:c_V:1)\) with \(b_Vc_V(1-c_V^3)\ne0\). The construction also requires that the denominator of \eqref{eq:hesse-inverse} be nonzero. Moreover, each of the divisors \(V_1\cdot E_k\) and \(V_2\cdot E_k\) must consist of three distinct points and contain a unique ordered pair with difference \(a\) for the chosen \(a\). These conditions are open, and the proof of Proposition~\ref{prop:inverse} shows that they hold on a dense open subset. By the changes of choices in that proof and the four relabelings, the resulting isomorphism class does not depend on the choices listed in Theorem~\ref{th:inverse}.
\end{proof}

\section{The Prym--Torelli Theorem}\label{sec:open}

In this section, we prove Theorem~\ref{th:open}.

\begin{lemma}\label{lem:generic-degree}
	The Prym map is birational.
\end{lemma}
\begin{proof}
	By Proposition~\ref{prop:prym-codifferential}, \(\PPm\) is dominant and generically finite.
	The input of Proposition~\ref{prop:inverse} depends on the following choices on a cover: a symplectic basis of \(E[3]\), an ordering of the two points in each of \(D_1\) and \(D_2\), and points \(u_j\in E\) with \(3u_j=b_j\) for \(j=1,2\).

	\textit{A dense open subset of the image.}
	We adjoin \(u_1\) and \(u_2\) to the coordinates \((a,b_1,b_2)\) on the space \(S\) of Section~\ref{sec:spaces} and obtain a finite cover \(\widetilde S\to S\), which parametrizes the covers with these choices. Let \(\Phi_S\colon\widetilde S\to\HH\) be its composite with the quotient map \(S\to\HH\). The fiber of \(\Phi_S\) over a cover is the set of these choices on this cover modulo the automorphisms of the cover with its chosen generator.
	For \(k\) in \(B_H=\{k\in\mathbb A^1:k^3\ne1\}\), the flexes of the Hesse cubic \(E_k\) give a basis of \(E_k[3]\). With these bases, the family of the Hesse cubics \(E_k\) over \(B_H\) is the universal elliptic curve with a full level structure of level three \cite[\S2, (2), p.~239, and immediately after (6), p.~241]{AD}. Since \(B_H\) is connected, the Weil pairing of the two vectors of the basis of \(E_k[3]\) is a primitive cube root of unity independent of \(k\), and hence this level structure is symplectic.
	The resulting isomorphism of universal families over \(Y(3)\simeq B_H\) identifies \(\widetilde S\) with the open subset of \(\{(k,a,u_1,u_2):k\in B_H,\ a,u_1,u_2\in E_k\}\) on which the four points \(0\), \(3u_1\), \(3u_1-3u_2\) and \(3a-3u_2\) are pairwise distinct, and \eqref{eq:recover} recovers the branch points and \(L\) there.
	By the proof of Proposition~\ref{prop:inverse}, its construction applies to both lines \(V_1\) and \(V_2\) on a dense open subset \(S^\circ\) of this irreducible variety.
	Hence the closure \(Z\) of \((\PPm\Phi_S)(\widetilde S- S^\circ)\) has dimension at most three. By \cite[Thm.~10.19, p.~248]{GW}, the image of \(\PPm\) contains a dense open subset \(U\) of \(\AAp\) disjoint from \(Z\).

	\textit{Choices for all covers in a fiber.}
	We fix a point of \(U\) and a triple \((P,\lambda,\rho)\) representing it, and we identify the triple of each cover in the fiber with \((P,\lambda,\rho)\). Then all these covers have the same kernel \(K\subset P[1-\rho]\) of \(\lambda\).
	On \(P\), we fix a symplectic basis of \(K\), one of the four ordered pairs \((d^{(1)},d^{(2)})\) listed after Lemma~\ref{lem:fixed-classes}, and lifts \(\tilde d^{(1)}\) and \(\tilde d^{(2)}\) of \(d^{(1)}\) and \(d^{(2)}\) to \(P[1-\rho]\).
	These pairs depend only on the triple, since it determines the classes in \(G\) at which not all evaluations vanish and the function \(\chi\) on \(G\).
	By the proof of Lemma~\ref{lem:theta-pullback}, the kernel of \(\mu\) is the graph of the anti-isometry \(z\mapsto-f^*z\) from \(E[3]\) to \(K\). Hence, on every cover \(C'\) in the fiber, the fixed basis of \(K\) is \((f^*x,-f^*y)\) for a symplectic basis \((x,y)\) of \(E[3]\), which we take as the level structure of \(C'\).
	We order the branch points of \(C'\) so that the class of \(d_{1j}\) in \(G\) is \(d^{(j)}\) for \(j=1,2\). Then \(\tilde d^{(j)}-d_{1j}=f^*z_j\) for some \(z_j\in E[3]\), and we replace \(u_{1j}\) by \(u_{1j}-z_j\) to obtain \(d_{1j}=\tilde d^{(j)}\).
	These choices give a point of \(S^\circ\), since the chosen point of \(\AAp\) lies outside \(Z\).

	\textit{Uniqueness.}
	For all covers in the fiber, Lemma~\ref{lem:theta-basis} attaches to the fixed basis of \(K\) the same basis \(s_0,s_1,s_{-1}\) up to a common scalar. Hence
	\[
		(V_0(C'),V_1(C'),V_2(C'))=(\ell(0),\ell(\tilde d^{(1)}),\ell(\tilde d^{(2)}))
	\]
	for every cover \(C'\) in the fiber.
	Proposition~\ref{prop:inverse} recovers each of these covers from the same lines \(V_0,V_1,V_2\) up to the choice of \(a\) or \(-a\) on \(V_0\). By the step on changes of choices in the proof of Proposition~\ref{prop:inverse}, these two choices give isomorphic covers with chosen generators. Hence the fiber is a single point of \(\HH\).
	Since \(\HH\) is affine and \(\AAp\) is separated, \(\PPm\) is finite over a dense open subset of \(\AAp\) by \cite[Lemma~10.18, p.~248]{GW}, and this subset is normal, since \(\AAp\) is normal. Since the extension \(\CC(\AAp)\subset\CC(\HH)\) is separable, a general point \(y\) of \(\AAp\) has exactly \([\CC(\HH):\CC(\AAp)]\) inverse images \cite[Thm.~8.40(b), p.~187]{MilneAG}, and hence
	\[
		[\CC(\HH):\CC(\AAp)]=\#\PPm^{-1}(y)=1.
	\]
\end{proof}

\begin{lemma}\label{lem:discrete}
	Every point of \(\HH\) with \(a\ne0\) is isolated in its fiber of \(\PPm\).
\end{lemma}
\begin{proof}
	We take a simply connected neighborhood \(B\) of a lift of the given cover in the space \(S\) of Section~\ref{sec:spaces}. A marking of the lattice \(H_1(P,\ZZ)\) on \(B\) gives a period map \(\per\colon B\to I_{2,2}\), and \(\dim B=\dim I_{2,2}=4\).
	Since Proposition~\ref{prop:prym-codifferential} gives \(\dim\ker(d\per)^\vee=h^0(E,a)=0\) at the given point, the differential \(d\per\) is invertible, and the inverse function theorem applies to \(\per\).
	Let \(W\in I_{2,2}\) be the period of the Prym variety of the given cover with this marking. By \cite[Prop.~2.5(a)--(b), p.~27]{MilneMF}, the stabilizer \(\Gamma_W\) of \(W\) in \(\Gamma\) is finite, and \(W\) has a neighborhood \(D\subset I_{2,2}\) such that the translates of \(D\) by the elements of \(\Gamma-\Gamma_W\) are disjoint from \(D\).
	We shrink \(B\) so that \(\per\colon B\to D\) is an isomorphism onto an open subset. For the quotient map \(\pi_\Gamma\colon I_{2,2}\to\AAp\), the fiber in \(B\) is
	\[
		(\pi_\Gamma|_D\circ\per)^{-1}(\pi_\Gamma(W))=\per^{-1}(D\cap\Gamma W)=\per^{-1}(\{W\}),
	\]
	and its image in \(\HH\) is the given point. Since the quotient map \(S\to\HH\) by \(H_S\) is open, the image of \(B\) is a neighborhood of the given point. The fiber of \(\PPm\) meets this neighborhood only in the given point.
\end{proof}

\begin{lemma}\label{lem:flex-fiber}
	For each triple \((P,\lambda,\rho)\), the fiber of \(\PPm\) over the class of \((P,\lambda,\rho)\) contains only finitely many points of \(\HH\) with \(a=0\).
\end{lemma}
\begin{proof}
	We choose a symplectic basis of \(K\), one of the four ordered pairs \((d^{(1)},d^{(2)})\) listed after Lemma~\ref{lem:fixed-classes}, and lifts \(\tilde d^{(1)}\) and \(\tilde d^{(2)}\) of \(d^{(1)}\) and \(d^{(2)}\) to \(P[1-\rho]\).
	There are at most \(|\mathrm{SL}_2(\FF_3)|\cdot4\cdot|K|^2=24\cdot4\cdot9^2\) choices, and Lemma~\ref{lem:theta-basis} fixes the basis \(s_0,s_1,s_{-1}\) up to a common scalar for each choice.
	Let \(C\) be a cover with \(a=0\) in the fiber of \(\PPm\) over the class of \((P,\lambda,\rho)\).
	The four ordered pairs listed after Lemma~\ref{lem:fixed-classes} correspond precisely to the relabelings that preserve the exponents. Hence the relabeling and the replacement of \(u_{1j}\) in the proof of Lemma~\ref{lem:generic-degree} give \(d_{1j}=[R_1-S_j]-f^*u_{1j}=\tilde d^{(j)}\).
	Thus every such cover arises from at least one choice, and for such a choice Lemma~\ref{lem:intersection} gives
	\[
		\ell(0)\cdot E_k=3[O],\qquad
		\ell(d_{1j})\cdot E_k=2[u_{1j}]+[-2u_{1j}],\qquad b_j=3u_{1j}.
	\]
	Since \(\ell(0)\cdot E_k=3[O]\), the line \(\ell(0)\) is the flex tangent at \(O=(0:1:-1)\). The gradient of the defining polynomial of the Hesse cubic is \(3(X_0^2-kX_1X_2,X_1^2-kX_0X_2,X_2^2-kX_0X_1)\), which equals \(3(k,1,1)\) at \(O\). Hence the line \(\ell(0)=(k:1:1)\) determines \(k\). For \(a\ne0\), the formula \eqref{eq:hesse-inverse} needs a second line besides \(V_0\).
	In each divisor \(\ell(d_{1j})\cdot E_k\), the double point is unique because \(3u_{1j}=p_1-q_j\ne0\).
	The two double points therefore give \(b_1\) and \(b_2\), and \eqref{eq:recover} gives
	\[
		q_1=0,\ p_1=b_1,\ q_2=b_1-b_2,\ p_2=-b_2,\ L=\OO_E(D_2).
	\]
	Hence each choice gives at most one cover.
\end{proof}

\begin{proposition}\label{prop:quasi-finite}
	The Prym map is quasi-finite.
\end{proposition}
\begin{proof}
	Let \(Z\) be an irreducible component of a closed fiber.
	\begin{enumerate}
		\item If \(Z\cap\{a\ne0\}\ne\varnothing\), then \(\dim Z=0\) by Lemma~\ref{lem:discrete}.
		\item If \(Z\subset\{a=0\}\), then \(\dim Z=0\) by Lemma~\ref{lem:flex-fiber}.
	\end{enumerate}
	Since the map is of finite type over \(\CC\), its quasi-finite locus is open \cite[Cor.~12.79, p.~354]{GW}. Since this open locus contains every closed point, it is \(\HH\).
\end{proof}

\begin{theorem}\label{th:open}
	The Prym map \(\HH\to\AAp\) of coarse spaces is an open immersion.
\end{theorem}
\begin{proof}
	The varieties \(\HH\) and \(\AAp\) are irreducible, and \(\AAp\) is normal. The Prym map is birational by Lemma~\ref{lem:generic-degree} and quasi-finite by Proposition~\ref{prop:quasi-finite}. Hence, by Zariski's main theorem in the form of \cite[Prop.~8.57, p.~192]{MilneAG}, \(\PPm\) is an isomorphism onto an open subvariety of \(\AAp\).
\end{proof}

\begin{remark}
	By Theorem~\ref{th:open}, a cover is determined up to isomorphism by the isomorphism class of its triple \((P,\lambda,\rho)\), even where the formula \eqref{eq:hesse-inverse} for one of the lines \(V_1\) and \(V_2\) is indeterminate. However, the automorphism group of a cover and that of its triple \((P,\lambda,\rho)\) can differ. For example, the automorphisms over the identity of \(E\) act on \(P\) through \(\Aut_E(C)=\langle\sigma\rangle\to\langle\rho\rangle\). On the other hand, since \(\rho\) has order three, we have \([-1]_P\in\Aut(P,\lambda,\rho)-\langle\rho\rangle\).
\end{remark}

\section{The Complement of the Image of the Prym Map}\label{sec:locus}

In this section, we show that the complement of the image of the Prym map in \(\AAp\) is the divisor \(D_9\) of Definition~\ref{def:divisor-nine}.

\begin{definition}\label{def:divisor-nine}
	Let \(X\to\PP^1\) be a cyclic triple cover with a chosen deck generator and three branch points of each exponent. Let \(R\) and \(S\) be two ramification points of \(X\) over branch points with different exponents. We dualize the quotient isogeny of \(\Jac(X)\) by the cyclic group generated by \([R-S]\), and we identify the dual of \(\Jac(X)\) with \(\Jac(X)\) by its principal polarization. We equip the dual of \(\Jac(X)/\langle[R-S]\rangle\) with the pullback of the principal polarization and with the automorphism making the dual isogeny equivariant for the action of the chosen generator on \(\Jac(X)\). Let \(D_9\) be the reduced closure of the resulting points in \(\AAp\).
\end{definition}
The subscript counts the choices of the points \(R\) and \(S\) on a general such cover \(X\).

\subsection{The dimension of the complement}

By Theorem~\ref{th:open}, the image \(\PPm(\HH)\) is open both in \(\AAp\) and in the Baily--Borel compactification \(\AAp^*\).
\begin{lemma}\label{lem:affine}
	The variety \(\HH\) is affine. Every irreducible component of \(\AAp^*-\PPm(\HH)\) has codimension one.
\end{lemma}
\begin{proof}
	The fine modular curve \(Y(3)\) is affine. With \(q_1=0\), we add the points \(p_1\), \(q_2\) and \(p_2\) one at a time:
	\[
		S^{(0)}=Y(3),\qquad S^{(j+1)}=(\mathcal E\times_{Y(3)} S^{(j)})-\bigcup_{k=0}^j s^{(k)}(S^{(j)})\quad(0\le j<3),
	\]
	where \(s^{(0)}=0\) and the other \(s^{(k)}\) are the previously chosen sections. At each step, the sum \(D\) of these sections has positive degree on every fiber, and hence \(\OO(D)\) is relatively ample over \(S^{(j)}\) by \cite[IV, Cor.~3.3, p.~308]{Hartshorne}, \cite[Th\'eor\`eme~(4.7.1), p.~145]{EGAIII} and \cite[Prop.~13.63, p.~396]{GW}. Locally on \(S^{(j)}\), we embed \(\mathcal E\times_{Y(3)}S^{(j)}\) into a projective space by a power of \(\OO(D)\). Then the complement of \(D\) is the nonvanishing locus of a homogeneous coordinate, and hence it is affine over \(S^{(j)}\) by \cite[II, Prop.~2.5(b), pp.~76--77]{Hartshorne}. Thus \(S^{(3)}\) is affine. The finite \'etale base change that adjoins \(a\) with \(3a=D_1-D_2\) gives the affine variety \(S=\Spec R\), and we have \(\HH=\Spec R^{H_S}\).

	By Theorem~\ref{th:open}, the open subset \(\PPm(\HH)\) of \(\AAp^*\) is isomorphic to \(\HH\), and hence it is affine. For an affine open subset \(V\) of \(\AAp^*\), the intersection \(V\cap\PPm(\HH)\) is affine, since it is the inverse image of the closed diagonal of \(\AAp^*\) in the affine variety \(V\times\PPm(\HH)\). Thus the inclusion of \(\PPm(\HH)\) into \(\AAp^*\) is an affine morphism. Since \(\PPm(\HH)\) is a nonempty open subset of the irreducible variety \(\AAp^*\), every irreducible component of the complement has codimension one by \cite[Cor.~21.12.7, p.~307]{EGAIV4}.
\end{proof}

\subsection{Periods of admissible covers}

To determine \(\AAp^*-\PPm(\HH)\), we compactify \(\HH\) by admissible covers and extend the Prym map.
We start with the stack of balanced admissible \(\ZZ/3\)-covers with ordered branch points \cite[arXiv v1, Def.~4.3.1, p.~14]{ACV}, which is equivalent to the stack of balanced twisted \(\ZZ/3\)-covers \cite[arXiv v1, Thm.~4.3.2, p.~14]{ACV}. This equivalence applies since \(|\ZZ/3|=3\in\CC^*\) and \(2g-2+n=4>0\) for \((g,n)=(1,4)\). The balanced twisted covers form an open and closed substack of the Deligne--Mumford stack of twisted covers \cite[arXiv v1, \S2.2, pp.~8--9]{ACV}, and it is smooth of dimension \(3g-3+n=4\) \cite[arXiv v1, Thm.~3.0.2, p.~9]{ACV}. Its forgetful morphism to the stack of stable four-pointed curves of genus one is proper, flat and quasi-finite \cite[arXiv v1, Cor.~3.0.5, p.~11]{ACV}. The covers in this stack with smooth base and ordered exponents \((1,1,2,2)\) form a locus. This locus is irreducible, since the family of covers over the irreducible variety \(S\) in Section~\ref{sec:spaces} induces a continuous surjection onto its underlying topological space. We take the component of the stack that contains this locus. The group \(Q=\mathrm{Sym}_2\times\mathrm{Sym}_2\) acts on the stack by permuting the points of \(D_1\) and of \(D_2\). It preserves this locus, and hence it preserves this component. Let \(\overline{\HH}\) be the coarse space of the quotient of this component by \(Q\). By \cite[arXiv v1, Thm.~2.1.7(2),(3), p.~8]{ACV}, the coarse space of the stack with ordered branch points is projective, and its map to the coarse space \(\overline M_{1,4}\) of stable four-pointed curves of genus one is finite. The same holds for this component, which is open and closed. Over an affine open subset of \(\overline M_{1,4}/Q\), let \(B\) and \(A\) be the coordinate rings of the inverse images in this component and in \(\overline M_{1,4}\), respectively. Since \(B\) is finite over \(A\) and \(A\) is finite over the Noetherian ring \(A^Q\), the submodule \(B^Q\subset B\) is finite over \(A^Q\). Hence \(\overline{\HH}\) is finite over \(\overline M_{1,4}/Q\).

Let \(\overline{\HH}^{\rm sm}\) be the coarse space of admissible covers whose base is a smooth four-pointed curve of genus one. If \(\phi\) is multiplied by a unit, then the covers given by \(\phi\) and by this multiple become isomorphic after a cube root of this unit is adjoined. A point of \(\overline{\HH}^{\rm sm}\) carries neither an ordering of the points of \(D_1\) or \(D_2\) nor a level structure. Hence the family of covers over \(S\) in Section~\ref{sec:spaces} gives a morphism \(S/H_S\to\overline{\HH}^{\rm sm}\). Conversely, for a smooth family \(f\colon C\to E\) of these covers, we choose orderings and a level structure \'etale locally and set
\[
	L=\big((f_*\OO_C)_\omega\big)^\vee,\qquad
	a=L(-D_2),\qquad b_j=p_1-q_j .
\]
Since the projector \(\frac13\sum_{k=0}^2\omega^{-k}(\sigma^*)^k\) commutes with base change, this recovers \(L\) in families. Any two choices of the orderings and of the level structure give points of \(S\) in the same \(H_S\)-orbit, and hence descent gives a morphism \(\overline{\HH}^{\rm sm}\to S/H_S\). Both composites fix each geometric point. The multiplication map \(L^{-3}=((f_*\OO_C)_\omega)^{\otimes3}\to\OO_E\) has image \(\OO_E(-D_1-2D_2)\), and hence \(L\) and this map recover the equation \(w^3=s\) up to rescaling. The normal curve \(C\) is the normalization of \(E\) in the function field of this equation. Since both spaces are reduced, separated and of finite type over \(\CC\), we have \(\overline{\HH}^{\rm sm}=\HH\), and the map that these families induce on \(\overline{\HH}^{\rm sm}\) is the Prym map of Section~\ref{sec:spaces}.
On a smooth chart of the stack, a cover has local branches \(x=u^e\) and \(y=v^e\) at a node, with inverse characters on \(u\) and \(v\), where \(e=1\) or \(3\) \cite[arXiv v1, Def.~4.1.1, p.~11, and proof of Lemma~4.2.1, p.~12]{ACV}. For the twisted pointed curve \(\mathcal C\) underlying a point of the chart, let \(\mathcal T\) be the sheaf of vector fields on \(\mathcal C\) vanishing at the markings. Since the coarse space of \(\mathcal C\) has dimension one and the inertia is tame, we have \(H^2(\mathcal C,\mathcal T)=0\). Hence, by the local-to-global sequence, we have a surjection from the tangent space \(T_{\rm Def}\) of deformations of \(\mathcal C\) onto the direct sum of the deformation spaces of the nodes. The deformation space of the \(j\)-th node is the line \(\CC\,\partial_{t_{(j)}}\), where the node deforms as \(u_{(j)}v_{(j)}=t_{(j)}\). For \(\zeta\in\mu_3\), the automorphism \((u,v)\mapsto(\zeta u,\zeta^{-1}v)\) fixes \(uv\). The twisted cover has the same deformations as \(\mathcal C\), since it is an \'etale \(\ZZ/3\)-torsor over \(\mathcal C\) \cite[arXiv v1, proof of Thm.~3.0.2 and \S\S3.0.3--3.0.4, pp.~9--11]{ACV}. Hence, at a point with \(k\) nodes, where the inertia group at the \(j\)-th node has order \(e_{(j)}\in\{1,3\}\), we have
\[
	T_{\rm Def}\twoheadrightarrow\bigoplus_{j=1}^{k}\CC\,\partial_{t_{(j)}},
	\qquad u_{(j)}v_{(j)}=t_{(j)},\quad x_{(j)}y_{(j)}=t_{(j)}^{e_{(j)}}.
\] The coarse space \(\overline{\HH}\) is locally the quotient of such a chart by a finite stabilizer. At a point with \(k\) nodes, the locus in this chart where none of the \(k\) nodes is smoothed is \(t_{(1)}=\cdots=t_{(k)}=0\), of dimension \(4-k\).

\begin{proposition}\label{prop:extended-prym-map}
	The morphism \(\overline{\HH}\to\overline M_{1,4}/Q\) sending a cover to the \(Q\)-orbit of its stable four-pointed base curve is finite. The Prym map extends to a proper surjective morphism \(\overline{\PPm}\colon \overline{\HH}\to\AAp^*\) with \(\overline{\PPm}^{-1}(\PPm(\HH))=\HH\).
\end{proposition}
\begin{proof}
	The first assertion has been shown above. Let \(\Gamma'\) be the kernel of the action of \(\Gamma\) on \(\Lambda/3\Lambda\), which is a normal subgroup of finite index in \(\Gamma\). A nonidentity element of finite order of \(\Gamma'\) has a power of prime order of the form \(I+3^{\hat s}B\) with \(\hat s\ge1\) and \(B\not\equiv0\bmod3\). The binomial expansion shows that \((I+3^{\hat s}B)^{\hat p}\not\equiv I\bmod 3^{\hat s+2}\) for every prime number \(\hat p\). Hence \(\Gamma'\) is torsion-free. On a polydisk centered at a point with \(k\) nodes in a smooth chart of the stack, the inverse image of \(\overline{\HH}-\HH\) is the union of the hyperplanes \(t_{(j)}=0\). Let \(\hat m_j\) be the order in \(\Gamma/\Gamma'\) of the local monodromy around \(t_{(j)}=0\). After the base change \(t_{(j)}=\tilde t_{(j)}^{\hat m_j}\), the period map lifts to a holomorphic map from \((\Delta^*)^{k}\times\Delta^{4-k}\) to \(\Gamma'\backslash I_{2,2}\). By Borel's extension theorem in the local form of \cite[Lemma~3.15, p.~39]{MilneSV}, this lift extends to a holomorphic map from \(\Delta^4\) to the Baily--Borel compactification of \(\Gamma'\backslash I_{2,2}\).

	For each element of \(\prod_j\mu_{\hat m_j}\), the composite of this extension with the projection to \(\AAp^*\) agrees with its translate on the dense complement of the boundary. Since \(\AAp^*\) is separated, the composite is invariant and descends to the polydisk with coordinates \(t_{(j)}\). By the same argument, the descended map is invariant under the finite stabilizer of the chart. Hence these maps descend to the charts of \(\overline{\HH}\) and glue to \(\overline{\PPm}\colon \overline{\HH}\to\AAp^*\).

	The extension is algebraic by \cite[Prop.~15, pp.~29--30]{SerreGAGA}, since \(\AAp^*\) is projective by Baily--Borel and \(\overline{\HH}\) is finite over the quotient \(\overline M_{1,4}/Q\) of the projective coarse space \(\overline M_{1,4}\). The morphism \(\overline{\PPm}\) is proper because \(\overline{\HH}\) is proper over \(\CC\) and \(\AAp^*\) is separated over \(\CC\). Since the image of \(\overline{\PPm}\) is closed and contains the dense open subset \(\PPm(\HH)\) of \(\AAp^*\), the morphism \(\overline{\PPm}\) is also surjective. The inverse of the isomorphism \(\PPm\colon\HH\to\PPm(\HH)\) of Theorem~\ref{th:open} gives a section \(\psi\colon\PPm(\HH)\to\overline{\PPm}^{-1}(\PPm(\HH))\). Its image \(\psi(\PPm(\HH))=\HH\) is closed in \(\overline{\PPm}^{-1}(\PPm(\HH))\), since a section of a separated morphism is a closed immersion \cite[Example~9.12, p.~230]{GW}. In each smooth chart of the stack, the locus of covers with smooth base curves is the dense complement of the coordinate hyperplanes for the nodes. Its image \(\HH\) is therefore dense in \(\overline{\HH}\). Thus \(\psi(\PPm(\HH))=\HH\) is dense in the open set \(\overline{\PPm}^{-1}(\PPm(\HH))\) as well. Hence \(\overline{\PPm}^{-1}(\PPm(\HH))=\HH\), and surjectivity gives
	\[
		\AAp^*-\PPm(\HH)=\overline{\PPm}(\overline{\HH}-\HH).
	\]
\end{proof}

To decide whether a boundary point maps into \(\AAp\), we use the torus rank of the limit of the Prym varieties along a curve germ through this point.
We fix a point \(x_\partial\) of a boundary stratum with \(k\) nodes. We choose a smooth algebraic chart at \(x_\partial\) with coordinates \((t_{(1)},\ldots,t_{(k)},\mathbf w)\), where the \(j\)-th node deforms as \(u_{(j)}v_{(j)}=t_{(j)}\) and \(\mathbf w\) denotes the remaining coordinates. Let \(\Delta'\) be the germ at \(x_\partial\) of the smooth curve in this chart given by \(t_{(1)}=\cdots=t_{(k)}=t\) and \(\mathbf w=\mathbf w(x_\partial)\). We set \(R=\OO_{\Delta',x_\partial}\) and \(K_R=\Frac R\), and for an abelian variety \(A/K_R\), we denote its N\'eron model by \(\mathcal N_R(A)\) and the identity component of \(\mathcal N_R(A)\) by \(\mathcal N_R(A)^0\). Over \(K_R\), the maps
\[
	\mu\colon E\times P\to J,\quad (z,v)\mapsto f^*z+v,\qquad
	\mu'\colon J\to E\times P,\quad \hat z\mapsto(\Nm \hat z,3\hat z-f^*\Nm \hat z)
\]
satisfy \(\mu'\mu=[3]\) and \(\mu\mu'=[3]\). By the N\'eron mapping property, \(\mu\) and \(\mu'\) extend to the N\'eron models over \(R\), and the two equalities hold for these extensions.

\begin{lemma}\label{lem:torus-rank}
	For the family over \(R=\OO_{\Delta',x_\partial}\), the special fiber of \(\mathcal N_R(P)^0\) is semiabelian. Its torus rank is
	\[
		r_{\rm tor}=b_1(\Gamma_C)-b_1(\Gamma_E),
	\]
	where \(\Gamma_C\) and \(\Gamma_E\) are the dual graphs of the special fibers of the covering curves and of the base curves, respectively, and \(b_1\) denotes the first Betti number of a graph. The special fibers of \(\mathcal N_R(J)^0\) and \(\mathcal N_R(\Jac(E))^0\) are the generalized Jacobians of these special fibers. Let \(C_v\) and \(E_w\) be their normalized components, and let \(f_v\colon C_v\to E_{w(v)}\) be the induced covers. On the abelian quotients \(\prod_v\Jac(C_v)\) and \(\prod_w\Jac(E_w)\), the special fiber \(\Nm_0\) of the extension of the norm is given by
	\[
		(L_v)_v\longmapsto\Bigl(\bigotimes_{w(v)=w}\Nm_{f_v}(L_v)\Bigr)_w .
	\]
	If \(r_{\rm tor}>0\), then the image of the closed point of \(\Spec R\) under the extended Prym map lies in \(\AAp^*-\AAp\).
\end{lemma}
\begin{proof}
	At a node where the inertia group has order \(e_{(j)}\), over the curve germ \(\Delta'\) with parameter \(t\), the covering curves have local equation \(u_{(j)}v_{(j)}=t\), and the base curves have local equation \(x_{(j)}y_{(j)}=t^{e_{(j)}}\). Over \(R\), we resolve each local equation \(xy=t^m\) and obtain a regular semistable model, which subdivides the corresponding edge by a chain of \(m-1\) rational components and preserves the first Betti number. All components of the resulting reduced special fiber over \(\CC\) have multiplicity one. Hence for each Jacobian, the identity component of the special fiber of its N\'eron model is the generalized Jacobian of the special fiber of the corresponding regular semistable model \cite[\S9.5, Thm.~4(b), p.~267]{BLR}. The contraction of these chains of rational components induces, by pullback, an isomorphism from the generalized Jacobian of the original special fiber onto this generalized Jacobian. A line bundle of degree zero on every component of a chain of rational curves is trivial on each component. The gluing of such a line bundle along the chain is determined by the product of the scalars that identify its fibers at the nodes of the chain. In particular, \(\mathcal N_R(J)^0\) is semiabelian.

	We represent each \(L_v\) by a divisor of degree zero on \(C_v\) supported away from the points over the nodes. After an \'etale extension of \(R\), the points in the support of this divisor lift to sections over \(R\) that pass through the smooth locus of the total space of the covering curves. On the generic fiber, these sections form a divisor, and the norm of its line bundle is the line bundle of its pushforward to the base curve. By specialization, this gives the formula for \(\Nm_0\) in the lemma.
	For a connected nodal curve \(F\) with dual graph \(\Gamma_F\) and normalized components \(F_v\), the normalization sequence presents the generalized Jacobian of \(F\) as an extension of \(\prod_v\Pic^0(F_v)\) by a torus of rank \(b_1(\Gamma_F)\) \cite[\S9.2, Example~8, pp.~246--247]{BLR}:
	\[
		1\to H^1(\Gamma_F,\CC^*)\to\Pic^0(F)\to\prod_v\Pic^0(F_v)\to0,\qquad
		H^1(\Gamma_F,\CC^*)\simeq(\CC^*)^{b_1(\Gamma_F)} .
	\]
	A connected unipotent subgroup of the special fiber of \(\mathcal N_R(P)^0\) maps trivially to the semiabelian special fiber of \(\mathcal N_R(J)^0\). Hence it is killed by \(\mu'\mu=[3]\), and it is zero, since \([3]\) is an isomorphism on a complex unipotent group.
	Thus \(\mathcal N_R(P)^0\) is semiabelian, and on the connected special fibers, the extension of \(\mu\) is an isomorphism in the isogeny category with inverse one third of the extension of \(\mu'\).
	It respects the abelian quotients and the maximal tori \(T_J\), \(T_P\) and \(T_{\Jac(E)}\). Since \(\Nm(3-f^*\Nm)=0\) and \(3-f^*\Nm=[3]\) on the kernel of \(\Nm\), the factor \(P\) of \(E\times P\) corresponds to the kernel of \(\Nm\) on both the maximal tori and the abelian quotients.
	Hence \(T_P\) is isogenous to \(\ker\bigl(H^1(\Gamma_C,\CC^*)\xrightarrow{\Nm}H^1(\Gamma_E,\CC^*)\bigr)^0\), and the abelian quotient is isogenous to \((\ker(\prod_v \Jac(C_v)\xrightarrow{\Nm}\prod_w \Jac(E_w)))^0\).
	Since \(\Nm f^*=[3]\) on \(T_{\Jac(E)}\), the norm maps \(T_J\) onto \(T_{\Jac(E)}\), and we obtain
	\[
		r_{\rm tor}=b_1(\Gamma_C)-b_1(\Gamma_E),\qquad
		b_1(\Gamma_F)=\#\mathrm{edges}(\Gamma_F)-\#\mathrm{vertices}(\Gamma_F)+1 .
	\]
	We prove the last assertion. Suppose that the image of the closed point lies in \(\AAp\). After a finite base change that trivializes the monodromy in \(\Gamma/\Gamma'\), the integral homology of the family is the pullback of the local system of lattices on \(\Gamma'\backslash I_{2,2}\). The projection from \(I_{2,2}\) to \(\Gamma'\backslash I_{2,2}\) is a covering, since \(\Gamma'\) acts freely. Borel's extension theorem extends the period map from a small disk around the closed point into the open subset \(\Gamma'\backslash I_{2,2}\), and hence this pullback is trivial on the disk. Thus the integral homology of the family on the punctured disk has trivial monodromy, and so does the \(2\)-adic Tate module \(T_2(P)\). Let \(R'\) be the local ring, at the point over the closed point, of the normalization of the base after this base change. Since the residue field is \(\CC\), the criterion of good reduction \cite[\S7.4, Thm.~5, p.~183]{BLR} gives good reduction over \(R'\). Since \(P\) has semiabelian reduction over \(R\), \cite[\S7.4, Prop.~3 and Cor.~4, pp.~182--183]{BLR} shows that the pullback of \(\mathcal N_R(P)^0\) has the same identity component as the N\'eron model over \(R'\), and hence \(r_{\rm tor}=0\).
\end{proof}

\begin{lemma}\label{lem:neron-kernel}
	In the setting of Lemma~\ref{lem:torus-rank}, suppose that \(r_{\rm tor}=0\). Then \(\mathcal N_R(P)\) is an abelian scheme over \(R\). Let \(P_{\rm lim}\) be its special fiber, and let \(\lambda_{\rm lim}\) and \(\rho_{\rm lim}\) be the special fibers of the extensions of the polarization \(\lambda\) and the automorphism \(\rho\) of \(P\).
	\begin{enumerate}
		\item The extension \(\Nm\colon\mathcal N_R(J)^0\to\mathcal N_R(\Jac(E))^0\) of the norm is smooth, and its kernel \(\mathscr K\) is a closed subgroup scheme of \(\mathcal N_R(J)^0\) that is smooth and separated over \(R\).
		\item The extension \(i\colon\mathcal N_R(P)\to\mathcal N_R(J)^0\) of the inclusion is an isomorphism onto \(\mathscr K\). In particular, its special fiber gives an isomorphism \(\spmap\colon P_{\rm lim}\to\ker\Nm_0\), and \(\ker\Nm_0\) is connected.
		\item We have \(\spmap\circ\rho_{\rm lim}=\sigma_0^*\circ\spmap\), where \(\sigma_0^*\) is the special fiber of the extension of \(\sigma^*\) to \(\mathcal N_R(J)^0\). Let \(C_0\) be the special fiber of the covering curves, and let \(\sigma_0\) be the automorphism of \(C_0\) induced by \(\sigma\). Under the identification of the special fiber of \(\mathcal N_R(J)^0\) with the generalized Jacobian of \(C_0\) in Lemma~\ref{lem:torus-rank}, the automorphism \(\sigma_0^*\) is the pullback by \(\sigma_0\).
		\item The extended Prym map \(\overline{\PPm}\) sends the closed point of \(\Spec R\) to the point of \(\AAp\) given by \((P_{\rm lim},\lambda_{\rm lim},\rho_{\rm lim})\).
	\end{enumerate}
\end{lemma}
\begin{proof}
	By Lemma~\ref{lem:torus-rank}, the special fiber of \(\mathcal N_R(P)^0\) is an abelian variety, and hence \(\mathcal N_R(P)\) is an abelian scheme by \cite[\S7.4, Thm.~5, p.~183]{BLR}.
	Since \(\Nm\circ f^*=[3]\) and \(3\) is invertible in \(R\), the homomorphism \(\Nm\) is surjective on the Lie algebras of the fibers, and hence, by translations, on the tangent spaces at every geometric point.
	Since both N\'eron models are smooth over \(R\), the criterion of \cite[Thm.~17.11.1, pp.~82--83]{EGAIV4} shows that \(\Nm\) is smooth.
	Hence its kernel \(\mathscr K\), the inverse image of the identity section, is smooth over \(R\) \cite[Prop.~17.3.3(iii), p.~61]{EGAIV4}. It is a closed subscheme of \(\mathcal N_R(J)^0\), since the identity section of the separated scheme \(\mathcal N_R(\Jac(E))^0\) is closed.
	The proof of Lemma~\ref{lem:prym-polarization}, applied over an algebraic closure of \(K_R\), shows that the generic fiber of \(\mathscr K\) is \(P\). The special fiber of \(\mathscr K\) is \(\ker\Nm_0\).
	If two morphisms from a flat \(R\)-scheme to a separated \(R\)-scheme agree on the generic fiber, then they are equal, since the locus where they agree is closed and contains the schematically dense generic fiber.
	By the N\'eron mapping property, the identity morphism of \(P\) extends to a morphism \(\mathscr K\to\mathcal N_R(P)\), and the inclusion of \(P\) extends to \(i\colon\mathcal N_R(P)\to\mathcal N_R(J)^0\), since the fibers of \(\mathcal N_R(P)\) are connected.
	Since \(\Nm\circ i\) vanishes on the generic fiber, it is zero, and \(i\) factors through \(\mathscr K\). The composites of the resulting morphism \(\mathcal N_R(P)\to\mathscr K\) and this morphism \(\mathscr K\to\mathcal N_R(P)\), in both orders, restrict to the identity on the generic fibers, and hence they are the identity.
	This proves the first two assertions. The identity in the third assertion follows in the same way from \(i\circ\rho=\sigma^*\circ i\) on the generic fiber. We prove the description of \(\sigma_0^*\). Let \(\mathscr C_R\) be the total space of the covering curves over \(R\). By the proof of Lemma~\ref{lem:torus-rank}, \(\mathscr C_R\) has the local equation \(uv=t\) at each node of \(C_0\). Hence \(\mathscr C_R\) is regular, and it is a semistable model of its generic fiber. Since the branch points are ordered on the chart, the points over the first branch point form a section \(o_R\) of \(\mathscr C_R\) through the smooth locus of \(C_0\). The relative Picard functor of \(\mathscr C_R\) is the functor of line bundles rigidified along \(o_R\) \cite[\S8.1, pp.~204--206]{BLR}. Its subfunctor of line bundles whose degree is zero on each irreducible component of each geometric fiber is represented by \(\mathcal N_R(J)^0\) \cite[\S9.2, Cor.~13, p.~251, and \S9.5, Thm.~4(b), p.~267]{BLR}. On the special fiber, this gives the identification in Lemma~\ref{lem:torus-rank}. The deck generator \(\sigma\) acts on \(\mathscr C_R\) over \(R\), permutes the irreducible components of each fiber and fixes \(o_R\). Hence the pullback by \(\sigma\) acts on this subfunctor and gives an automorphism of \(\mathcal N_R(J)^0\) that agrees with \(\sigma^*\) on the generic fiber. By the uniqueness of extensions shown above, this automorphism is the extension of \(\sigma^*\). Hence its special fiber \(\sigma_0^*\) is the pullback by \(\sigma_0\).

	We prove the last assertion.
	Since the family of covers, \(\mathcal N_R(P)\), \(\lambda\) and \(\rho\) are of finite presentation over \(R\), they extend to an open neighborhood of \(x_\partial\) in \(\Delta'\), and we restrict them to a small disk \(\Delta\) about \(x_\partial\).
	The first integral homology groups of the fibers of the abelian scheme form a trivial local system on \(\Delta\), with group of global sections \(\Lambda_\Delta\). On it, the alternating form \(e\) of the extension of \(\lambda\) is constant and nondegenerate.
	Since the Hodge filtration varies holomorphically, the complex structures \(J_t\) on \(\Lambda_\Delta\otimes\mathbb R\) depend continuously on \(t\in\Delta\), including \(t=0\).
	For \(t\ne0\), the form \(g_t(x,y)=e(x,J_ty)\) is symmetric and positive definite. By continuity, \(J_0\) preserves \(e\), and \(g_0\) is symmetric and positive semidefinite. It is nondegenerate, since \(e\) is nondegenerate and \(J_0\) is invertible.
	Hence \(e\) is a Riemann form for \(J_0\), and \(\lambda_{\rm lim}\) is a polarization of type \((1,1,1,3)\), the elementary divisors of \(e\) on \(\Lambda_\Delta\).
	The eigenspaces of \(\rho_{\rm lim}\) on the tangent space have dimension two each, since the projectors onto the eigenspaces of \(\rho\) vary continuously.
	Hence \((P_{\rm lim},\lambda_{\rm lim},\rho_{\rm lim})\) gives a point of \(\AAp\), and the periods with respect to a marking of \(\Lambda_\Delta\) give a continuous map from \(\Delta\) to \(\AAp\). It agrees with \(\overline{\PPm}\) on \(\Delta-\{x_\partial\}\), and hence also at \(x_\partial\), since \(\AAp^*\) is Hausdorff.
\end{proof}

\begin{lemma}\label{lem:component-covers}
	Let \(F\) be a smooth projective curve of genus \(g_F\), and let \(\tilde F\to F\) be a cyclic triple cover by a smooth curve with an action of \(\ZZ/3\) whose generator acts by \(\sigma\). Let \(n^{(j)}\) be the number of branch points of exponent \(j\). We set \(d=(n^{(1)}+2n^{(2)})/3\) and \(d'=(2n^{(1)}+n^{(2)})/3\).
	\begin{enumerate}
		\item If \(\tilde F\) is connected, then \(g(\tilde F)=3g_F-2+n^{(1)}+n^{(2)}\) and
		      \[
			      (\dim H^0(\omega_{\tilde F})_{\bar\omega},\dim H^0(\omega_{\tilde F})_\omega)=(g_F-1+d,\ g_F-1+d').
		      \]
		\item If \(\tilde F\) is the disjoint union of three copies of \(F\), then both eigenspaces have dimension \(g_F\).
	\end{enumerate}
\end{lemma}
\begin{proof}
	The formula for the genus is the Riemann--Hurwitz formula.
	Let \(L\) be the dual of the \(\omega\)-eigensheaf of \(\sigma^*\) on the pushforward of \(\OO_{\tilde F}\), and let \(D_j\) be the sum of the branch points of exponent \(j\).
	The computation of the pushforward of the structure sheaf in the proof of Lemma~\ref{lem:prym-polarization} is local over the base.
	It gives \(L^3\simeq\OO_F(D_1+2D_2)\), and the eigensheaves of differentials for the characters \(\bar\omega\) and \(\omega\) are \(\omega_F\otimes L\) and \(\omega_F\otimes L^2(-D_2)\), respectively.
	Hence these line bundles have degrees \(2g_F-2+d\) and \(2g_F-2+d'\), respectively.
	If the cover is ramified, then \(d\) and \(d'\) are positive, and the Riemann--Roch theorem gives the dimensions in the first assertion.
	If the cover is connected and \'etale, then \(g_F\ge1\) by the Riemann--Hurwitz formula, and \(L\) and \(L^2\) are nontrivial line bundles of degree zero.
	The Riemann--Roch theorem then gives \(g_F-1\) for both dimensions, which proves the first assertion.
	If \(\tilde F\) is the disjoint union of three copies of \(F\), then \(\sigma^*\) permutes the three copies of \(H^0(\omega_F)\) cyclically, and each eigenspace is isomorphic to \(H^0(\omega_F)\).
\end{proof}

For a nonseparating node, let \(X\) be the normalization of the covering curve.
In Table~\ref{tab:one-node}, the fourth column lists the pairs of dimensions in Lemma~\ref{lem:component-covers} for the covers of the normalized components of the base. The sixth column lists, up to isogeny, the quotient of the special fiber of \(\mathcal N_R(P)^0\) by its maximal torus. In the last row, the limit of the Prym varieties admits an isogeny of degree three onto \(\Jac(X)\) by Lemma~\ref{lem:nodal-isogeny}.
The last column gives the dimension of the image of each stratum in \(\AAp^*\) or an upper bound for it, and a superscript \(*\) indicates that the image lies in the Baily--Borel boundary.
For the rows with a separating node and \(r_{\rm tor}=0\), we obtain this bound from the limit of the Prym varieties.

Suppose that the node of the base is separating and that \(r_{\rm tor}=0\). Then both dual graphs are trees, and Lemma~\ref{lem:torus-rank} identifies the special fiber \(J_0\) of \(\mathcal N_R(J)^0\) with \(\prod_v\Jac(C_v)\). In particular, \(\mathcal N_R(J)^0\) is an abelian scheme by \cite[\S7.4, Thm.~5, p.~183]{BLR}. Let \(\lambda_{J_0}\) be the special fiber of the extension of the principal polarization \(\lambda_J\) of \(J\). Let \(i_0\colon P_{\rm lim}\to J_0\) be the composite of \(\spmap\) with the inclusion of \(\ker\Nm_0\). Since \(\lambda=i^\vee\lambda_Ji\) on the generic fiber, the uniqueness of extensions and Lemma~\ref{lem:neron-kernel} give
\[
	\lambda_{\rm lim}=i_0^\vee\lambda_{J_0}i_0,\qquad
	i_0\rho_{\rm lim}=\sigma_0^*i_0,
\]
and \(i_0\) is an isomorphism onto \(\ker\Nm_0\).
For a separating node, let \(E\) be the elliptic component, and let \(X_{\rm tail}\) and \(X_{\rm ell}\) be the covers of the rational tail and of \(E\), respectively. Let \(P_{\rm ell}\) be the identity component of the kernel of the norm on \(X_{\rm ell}\). In the three rows of Table~\ref{tab:one-node} with a separating node and \(r_{\rm tor}=0\), the norm on the tail takes values in \(\Jac(\PP^1)=0\). Hence we have \(\ker\Nm_0=P_{\rm ell}\times\Jac(X_{\rm tail})\). By the third assertion of Lemma~\ref{lem:neron-kernel}, \(\rho_{\rm lim}\) corresponds to the pullback by the automorphism of the special fiber induced by \(\sigma\). This automorphism maps each of \(X_{\rm tail}\) and \(X_{\rm ell}\) to itself, and hence \(\rho_{\rm lim}\) preserves the two factors \(P_{\rm ell}\) and \(\Jac(X_{\rm tail})\). When the cover \(X_{\rm ell}\) of \(E\) splits, \(P_{\rm ell}\) is the kernel of the sum \(E^3\to E\), and the deck group permutes the three copies of \(E\) cyclically. Let \(\Sigma\) be the stratum of one of these rows. For each irreducible component of \(\Sigma\), let \(U\) be a smooth algebraic chart of finite type that carries a family with orderings of the components and of the branch points and maps dominantly onto that component. The covering curves over \(U\) are stable of compact type, and the principal polarization of their relative Jacobian over \(U\) is a polarization of an abelian scheme \cite[Prop.~3.1, p.~9]{Landesman}. We restrict it to the kernel of the relative norm. The alternating form of this restriction on the integral homology is locally constant on \(U\), and on each transverse disk this form agrees with the alternating form of \(\lambda_{\rm lim}\) by the display above and the uniqueness of extensions. Analytically locally on \(U\), markings of the integral homology of \(\Jac(X_{\rm tail})\) and of \(P_{\rm ell}\) give holomorphic period maps to Grassmannians of dimensions \(p'q'\) and \(pq\), where \((p',q')\) and \((p,q)\) are the pairs in the fourth column of the table. Each of these period maps sends a point to the subspace of the \(\omega\)-eigenspace of the complex homology that is annihilated by the holomorphic differentials of character \(\omega\). By Lemma~\ref{lem:neron-kernel}, the composite of \(\overline{\PPm}\) with the map from \(U\) is locally the composite of these period maps, the direct sum map to \(\Gr(2,\CC^4)\) restricted to \(I_{2,2}\), and the quotient map \(\pi_\Gamma\). The open subset \(I_{2,2}\) of negative planes contains the periods. Hence the tangent map of this composite has rank at most \(p'q'+pq\) at every point of \(U\), and this bound is \(0+2\), \(1+1\) and \(1+1\) in the three rows. By \cite[III, Prop.~10.6, p.~272]{Hartshorne}, applied to this composite, regarded as a morphism of algebraic varieties from \(U\) to \(\AAp^*\), the closure of the image of \(U\) has dimension at most two. Since the charts \(U\) map dominantly onto the irreducible components of \(\Sigma\), we obtain
\[
	\dim\overline{\PPm}(\Sigma)\le2 .
\]

\begin{table}[htbp]
	\centering
	\caption{Periods of covers whose base has one node. Here \(e\) is the order of the inertia group at the node. For the cover of each normalized component, the fourth column gives the dimensions of the \(\bar\omega\)- and \(\omega\)-eigenspaces of \(\sigma^*\) on its holomorphic differentials, for one of the two generators and with the rational tail first.}\label{tab:one-node}
	\small
	\begin{tabular}{@{}llccclc@{}}
		\hline
		\begin{tabular}[b]{@{}l@{}}Dual graph\\of the base\end{tabular} & Branch points on tail        & \(e\) & Eigenspaces     & \(r_{\rm tor}\) & Abelian quotient                        & Dim.       \\
		\hline
		Edge                                                            & 2, exponents 1 and 2           & 1     & \((0,0),(1,1)\) & 2               & \(P_{\rm ell}\)                         & \(\le1^*\) \\
		Edge                                                            & 2, equal exponents             & 3     & \((0,1),(2,1)\) & 0               & \(P_{\rm ell}\times\Jac(X_{\rm tail})\) & \(\le2\)   \\
		Edge                                                            & 3                            & 3     & \((1,1),(1,1)\) & 0               & \(P_{\rm ell}\times\Jac(X_{\rm tail})\) & \(\le2\)   \\
		Edge                                                            & 4, \(X_{\rm ell}\) connected & 1     & \((1,1),(0,0)\) & 2               & \(\Jac(X_{\rm tail})\)                  & \(\le1^*\) \\
		Edge                                                            & 4, \(X_{\rm ell}\) split     & 1     & \((1,1),(1,1)\) & 0               & \(E^2\times\Jac(X_{\rm tail})\)         & \(\le2\)   \\
		Loop                                                            & all 4 on normalization       & 1     & \((1,1)\)       & 2               & \(\Jac(X)\)                             & \(\le1^*\) \\
		Loop                                                            & all 4 on normalization       & 3     & \((2,2)\)       & 0               & \(\Jac(X)\)                             & \(3\)      \\
		\hline
	\end{tabular}
\end{table}

\begin{lemma}\label{lem:ramified-node}
	Suppose that the base curve is irreducible with one node and that the cover is ramified over the node. Then the normalization \(X\) of the covering curve is a connected cyclic triple cover of \(\PP^1\) of genus four with three branch points of each exponent. The two points of \(X\) over the node lie over branch points of exponents one and two, and we denote these two points by \(R\) and \(S\), respectively. Conversely, for such a cover \(X\) and such points \(R\) and \(S\), we identify \(R\) with \(S\) and their images with each other, and we obtain an admissible cover, which can be smoothed equivariantly. The covers \(X\) with such points \(R\) and \(S\) form an irreducible family of dimension three.
\end{lemma}
\begin{proof}
	Since the node is ramified, the local monodromy at the node is nontrivial and acts transitively on the three sheets, and hence the normalization \(X\) is connected. By the balanced condition, the two branches of the node have exponents one and two. Together with the four branch points of the base, these two branches give three ramification points of \(X\to\PP^1\) of each exponent. Hence \(2g(X)-2=-6+6\cdot2=6\), and \(X\) has genus four. Conversely, we obtain an admissible cover by identifying any such pair and its images. We order the branches so that the generator acts by \((u,v)\mapsto(\omega u,\bar\omega v)\). Then the local smoothing and its quotient by \(\langle\sigma\rangle\) are related by
	\[
		\{uv=t\}\longrightarrow\{xy=t^3\},\qquad (u,v)\longmapsto(u^3,v^3),
	\]
	and we smooth the cover by gluing the annuli in \(\{uv=t\}\) into the complement of disks around \(R\) and \(S\) on \(X\).

	For fixed branch points with their exponents, the cube root defining the cover \(X\to\PP^1\) is unique, since \(\Pic^0(\PP^1)=0\).
	Among the three branch points of each exponent, exactly one point is the image of \(R\) or of \(S\). We distinguish this point, and we leave the other two points unordered. Hence the covers \(X\) with a choice of \(R\) and \(S\) form a finite quotient of the space of six ordered distinct points on \(\PP^1\) modulo projectivities, which is irreducible of dimension \(6-3=3\).
\end{proof}

\begin{lemma}\label{lem:boundary-types}
	Table~\ref{tab:one-node} exhausts the strata with one node of the base.
	Only the last row can have an image of dimension three.
\end{lemma}
\begin{proof}

	For a base with one node, let \(g_v\) be the genus of the normalized component at the vertex \(v\) of its dual graph. Then
	\[
		1=\sum_v g_v+b_1(\Gamma_E)=\sum_v g_v+2-\#\mathrm{vertices}(\Gamma_E),
	\]
	where \(\#\mathrm{vertices}(\Gamma_E)=1\) if the edge of \(\Gamma_E\) is a loop and \(\#\mathrm{vertices}(\Gamma_E)=2\) if this edge is separating. Hence a loop gives \(g_v=0\), and a separating edge gives the genera \(1\) and \(0\) of the two vertices. In the latter case, the base consists of an elliptic component and a rational tail. If \(n_{\rm tail}\) is the number of branch points on the rational tail, stability gives \(3\le n_{\rm tail}+1\le5\), and hence \(n_{\rm tail}\in\{2,3,4\}\). Let \(m_j\) be the exponents of the branch points on the tail, let \(s\) be the exponent at the node, and let \(e\) be the order of the inertia group at the node. Then we have
	\[
		s=-\sum_jm_j\bmod3,\qquad e=3/\gcd(3,s).
	\]
	The graph \(\Gamma_C\) has \(3/e\) edges, and its vertices correspond to the connected components of the cover over the normalization of the base.
	The inertia group at a branch point is a nontrivial subgroup of the group \(\langle\sigma\rangle\) of order three, and hence it is equal to \(\langle\sigma\rangle\). Thus the cover of a component can be disconnected only if it is unramified over that component. Hence, if the cover of the elliptic component has \(c\in\{1,3\}\) connected components, then \(\Gamma_C\) has \(1+c\) vertices for a separating node, and it has one vertex for a nonseparating node. Since \(b_1(\Gamma_E)\) is \(0\) and \(1\) in these cases, Lemma~\ref{lem:torus-rank} gives
	\[
		r_{\rm tor}=3/e-c\quad\text{(separating)},\qquad r_{\rm tor}=3/e-1\quad\text{(nonseparating)}.
	\]
	The fourth column follows from Lemma~\ref{lem:component-covers}, applied to the covers of the normalized components. For \(e=3\), the two branches of the node contribute branch points with opposite exponents modulo three, on the same component for a nonseparating node. For \(e=1\), neither contributes a branch point.
	For \(r_{\rm tor}>0\), Lemma~\ref{lem:torus-rank} shows that the image of the stratum lies in \(\AAp^*-\AAp\). The bound in the last column then follows from the description by rational boundary components in \cite[Thm.~3.7, p.~474]{BB}. To bound \(\dim(\AAp^*-\AAp)\), we consider every rational boundary component. If its defining isotropic subspace is \(L'\) of dimension \(d'\) over \(\mathbb Q(\omega)\), then \(d'\in\{1,2\}\), the signature of \((L')^\perp/L'\) is \((2-d',2-d')\), and its domain has dimension \((2-d')^2\le1\).

	For a separating node, the formula for \(s\) shows that the node is unramified exactly when the sum of the exponents on the tail is divisible by three. This happens for \(n_{\rm tail}=2\) with exponents \(1\) and \(2\), and for \(n_{\rm tail}=4\), where this sum is \(6\). For \(n_{\rm tail}=2\) with equal exponents and for \(n_{\rm tail}=3\), the sums \(1+1\), \(2+2\), \(1+1+2\) and \(1+2+2\) are nonzero modulo three, and hence \(e=3\). Since \(\Pic^0(\PP^1)[3]=0\), the cyclic triple cover of the rational tail is determined up to isomorphism by the branch points and their exponents. For \(n_{\rm tail}=4\), the cover of the elliptic component is either a connected \'etale cover or the union of three copies of that component. In the latter case, the norm on the three copies of \(E\) is the sum \(E^3\to E\), whose kernel maps isomorphically onto \(E^2\) by the projection to the first two factors. For a nonseparating node, the normalization of the base is \(\PP^1\). An unramified node gives the sixth row of Table~\ref{tab:one-node}, and a ramified node gives the last row, whose stratum has dimension three by Lemma~\ref{lem:ramified-node}.
	By the bounds above and the bound before Table~\ref{tab:one-node} for the rows with a separating node and \(r_{\rm tor}=0\), every row except the last has an image of dimension at most two in \(\AAp^*\). This proves the second assertion.
\end{proof}

\begin{lemma}\label{lem:nodal-isogeny}
	Let \(C_0\) be the covering curve of an admissible cover in the last row of Table~\ref{tab:one-node}. Let \(X\) be its normalization, and let \(R\) and \(S\) be the two points of \(X\) over its unique node.
	Let \(P_{\rm lim}\) be the limit of the Prym varieties in a smoothing of this cover, with polarization \(\lambda_{\rm lim}\) and automorphism \(\rho_{\rm lim}\), and let \(\sigma_X\) be the automorphism of \(X\) induced by the deck generator \(\sigma\).
	Let \(\pi_X\colon\Jac(X)\to\Jac(X)/\langle[R-S]\rangle\) be the quotient isogeny. There is an isomorphism from \(P_{\rm lim}\) to \((\Jac(X)/\langle[R-S]\rangle)^\vee\) whose composite with \(\lambda_{\Jac(X)}^{-1}\pi_X^\vee\) is an isogeny \(\xi\colon P_{\rm lim}\to\Jac(X)\) satisfying
	\[
		\xi\circ\rho_{\rm lim}=\sigma_X^*\circ\xi,\qquad \lambda_{\rm lim}=\xi^*\lambda_{\Jac(X)},
	\]
	where \(\lambda_{\Jac(X)}\) is the principal polarization of \(\Jac(X)\).
	Under \(\xi_*\), the integral homology of \(P_{\rm lim}\) is a sublattice of index three in \(H_1(X,\ZZ)\), and the alternating form of \(\lambda_{\rm lim}\) is the restriction of the intersection form of \(H_1(X,\ZZ)\).
\end{lemma}
\begin{proof}
	\textit{The generalized Jacobian.}
	A line bundle on \(C_0\) is a line bundle on \(X\) with its fibers at \(R\) and \(S\) identified.
	Let \(\mathscr P\) be the Poincar\'e bundle on \(X\times\Jac(X)\), and let \(\mathscr P_R\) and \(\mathscr P_S\) be the restrictions of \(\mathscr P\) to \(\{R\}\times\Jac(X)\) and \(\{S\}\times\Jac(X)\), respectively.
	We set \(\mathscr M=\mathscr P_R^\vee\otimes\mathscr P_S\).
	Then the fiberwise choices of gluing are the nonzero vectors in \(\mathscr M\).
	Hence the generalized Jacobian \(J_0\) of \(C_0\) is the complement of the zero section in the total space of \(\mathscr M\), and the torus \(\CC^*\subset J_0\) acts on the fibers by scaling.
	In particular, \(J_0\) is an extension of \(\Jac(X)\) by \(\CC^*\), and \(\mathscr M\) represents \(\pm[R-S]\) under the principal polarization of \(\Jac(X)\).
	The difference \(R-S\) has order three, since \(3R\) and \(3S\) are fibers of the quotient map \(X\to X/\langle\sigma\rangle\simeq\PP^1\) and distinct points on \(X\) are not linearly equivalent.
	Every homomorphism of algebraic groups from \(J_0\) to \(\CC^*\) restricts to \(\kappa\mapsto\kappa^n\) on the torus for some integer \(n\).
	By multiplicativity, such a homomorphism is a nowhere vanishing function on the complement of the zero section that is homogeneous of degree \(n\) on the fibers. Such a function is a nowhere vanishing section of \(\mathscr M^{-n}\).
	Since the class of \(\mathscr M\) has order three, the integer \(n\) is divisible by three.

	\textit{N\'eron models and the norm.}
	Let \(\OO_t\) be the local ring of the transverse curve germ \(\Delta'\) fixed before Lemma~\ref{lem:torus-rank} at the given cover. As in that lemma, the N\'eron models of \(J\), \(\Jac(E)\) and \(P\) over \(\OO_t\) are denoted by \(\mathcal N(J)\), \(\mathcal N(\Jac(E))\) and \(\mathcal N(P)\), respectively.
	Since both dual graphs have first Betti number one, Lemmas~\ref{lem:torus-rank} and~\ref{lem:neron-kernel} show that \(\mathcal N(P)\) is an abelian scheme with special fiber \(P_{\rm lim}\). They also show that the special fibers of \(\mathcal N(J)^0\) and \(\mathcal N(\Jac(E))^0\) are \(J_0\) and the generalized Jacobian \(\CC^*\) of a rational curve with one node.
	By the N\'eron mapping property \cite[\S1.2, Def.~1, p.~12]{BLR}, the norm and the pullback extend to these identity components, and the identity \(\Nm f^*=[3]\) holds for the extensions.
	On the special fibers, we obtain \(\Nm_0\circ f_0^*=[3]\) on \(\CC^*\), where \(\Nm_0\colon J_0\to\CC^*\) and \(f_0^*\colon\CC^*\to J_0\) are the restrictions.
	The composite of \(f_0^*\) with the projection \(J_0\to\Jac(X)\) extends to \(\PP^1\) by the valuative criterion of properness, and it is constant, since \(\PP^1\) has no nonzero holomorphic differentials and the invariant differentials on \(\Jac(X)\) span every cotangent space.
	Hence \(f_0^*\) maps \(\CC^*\) to the torus of \(J_0\) by \(\kappa\mapsto\kappa^m\) for some integer \(m\).
	Let \(\kappa\mapsto\kappa^n\) be the restriction of \(\Nm_0\) to the torus.
	Then \(nm=3\), and \(3\mid n\) by the first step. Hence \(n=\pm3\).
	Thus \(\ker\Nm_0\) meets the torus in \(\mu_3\).
	For \(v\in J_0\), a solution \(\kappa\) of \(\kappa^n=\Nm_0(v)\) gives \(\kappa^{-1}v\in\ker\Nm_0\), and hence \(\ker\Nm_0\) maps onto \(\Jac(X)\).
	We obtain the exact sequence
	\[
		1\longrightarrow\mu_3\longrightarrow\ker\Nm_0
		\xrightarrow{\varepsilon}\Jac(X)\longrightarrow0 ,
	\]
	where \(\varepsilon\) is the restriction of the pullback along the normalization map \(X\to C_0\).
	By Lemma~\ref{lem:neron-kernel}, the special fiber of the extension \(i\colon\mathcal N(P)\to\mathcal N(J)^0\) of the inclusion is an isomorphism \(\spmap\colon P_{\rm lim}\to\ker\Nm_0\). Hence \(\xi=\varepsilon\circ\spmap\) is an isogeny of degree three.

	\textit{The dual of \(\varepsilon\).}
	The pullback of \(\mathscr M\) to its own total space has a tautological section, which vanishes nowhere on the complement \(J_0\) of the zero section.
	Since \(\varepsilon\) is the restriction to \(\ker\Nm_0\) of the projection \(J_0\to\Jac(X)\), the line bundle \(\varepsilon^*\mathscr M\) is trivial.
	Hence the class of \(\mathscr M\), which has order three, lies in the kernel of \(\varepsilon^\vee=\varepsilon^*|_{\Pic^0(\Jac(X))}\).
	Since \(\deg\varepsilon^\vee=\deg\varepsilon=3\), this kernel is generated by the class of \(\mathscr M\).
	Thus the isogeny \(\varepsilon^\vee\lambda_{\Jac(X)}\) has kernel \(\langle[R-S]\rangle\).
	Hence there is an isomorphism \(\bar\varepsilon\colon\Jac(X)/\langle[R-S]\rangle\to(\ker\Nm_0)^\vee\) with \(\varepsilon^\vee\lambda_{\Jac(X)}=\bar\varepsilon\,\pi_X\), and \(\pi_X\) is the quotient isogeny in the definition of \(D_9\).

	\textit{A family of theta line bundles.}
	Let \(\mathscr C\) be the total space of the covering curves over \(\OO_t\).
	Since its fibers are stable curves, \(\mathscr C\) is projective over \(\OO_t\) \cite[Thm.~(1.2), p.~77, and its Corollary, p.~78]{DM}.
	Since the branch points are ordered on the chart, the points over the four branch points form sections of \(\mathscr C\) through smooth points of the fibers.
	We denote their sum by \(\mathscr T\), its special fiber by \(T_0\), and the section over the first branch point by \(o_t\). The generic fiber of \(\mathscr T\) is \(T\).
	Since the fibers of \(\mathscr C\) are reduced and connected, its relative Picard functor is the functor of line bundles rigidified along \(o_t\) \cite[\S8.1, pp.~204--206]{BLR}.
	Its subfunctor of line bundles whose degree is zero on each irreducible component of each geometric fiber is represented by \(\mathcal N(J)^0\) \cite[\S9.2, Cor.~13, p.~251, and \S9.5, Thm.~4(b), p.~267]{BLR}.
	Hence the identity morphism of \(\mathcal N(J)^0\) gives a line bundle \(\mathscr P_{\mathscr C}\) on \(\mathscr C\times_{\OO_t}\mathcal N(J)^0\), trivial along \(o_t\), whose restriction to the fiber over each point \(x\) represents \(x\).
	On \(\mathscr C\times_{\OO_t}\mathcal N(P)\), we set
	\[
		\mathscr F=\pr_1^*\OO_{\mathscr C}(\mathscr T)\otimes(1\times i)^*\mathscr P_{\mathscr C}.
	\]
	On each fiber of the projection to \(\mathcal N(P)\), this sheaf has degree \(4\) and Euler characteristic zero.
	With the determinant of cohomology \(\mathcal D\) in the proof of Lemma~\ref{lem:intersection}, we set \(\Xi_{\mathcal N}=\mathcal D(\mathscr F)\) for the projection to \(\mathcal N(P)\).
	The generic fiber of \(\mathscr F\) is the sheaf \(\mathcal F\) in the proof of Lemma~\ref{lem:fixed-classes}, with \(o_t\) in place of \(R_1\).
	By that proof, applied over an algebraic closure of the fraction field of \(\OO_t\), the generic fiber of \(\Xi_{\mathcal N}\) is \(\Xi\), which induces \(\lambda\) by Lemma~\ref{lem:theta-basis}.

	\textit{The special fiber.}
	Let \(\nu\colon X\to C_0\) be the normalization, and let \(o_0\) be the point of \(X\) over the special fiber of \(o_t\).
	We take the Poincar\'e bundle \(\mathscr P\) of the first step to be trivial along \(\{o_0\}\times\Jac(X)\), which does not change \(\mathscr M\).
	Let \(i_0\colon P_{\rm lim}\to J_0\) be the special fiber of \(i\), and let \(\mathscr F_0\) and \(\Xi_{\rm lim}\) be the restrictions of \(\mathscr F\) and \(\Xi_{\mathcal N}\) to the special fibers.
	Since \(T_0\) lies in the smooth locus of \(C_0\), its pullback \(T_X=\nu^*T_0\) is a divisor of degree four on \(X\).
	We set \(\mathscr G=(\nu\times1)^*\mathscr F_0\) and \(\mathscr G(-R)=\mathscr G\otimes\pr_1^*\OO_X(-R)\) on \(X\times P_{\rm lim}\).
	Since \(C_0\times P_{\rm lim}\) is flat over \(C_0\), the normalization sequence of \(C_0\) pulls back to it.
	Its tensor product with \(\mathscr F_0\) and the restriction to \(\{R\}\times P_{\rm lim}\) give the exact sequences
	\[
		0\to\mathscr F_0\to(\nu\times1)_*\mathscr G\to\mathscr L\to0,\qquad
		0\to\mathscr G(-R)\to\mathscr G\to\mathscr L\to0.
	\]
	In both sequences, \(\mathscr L\) is the restriction of \(\mathscr F_0\) to \(\{\nu(R)\}\times P_{\rm lim}\simeq P_{\rm lim}\), regarded as a sheaf on \(\{\nu(R)\}\times P_{\rm lim}\) and on \(\{R\}\times P_{\rm lim}\), respectively.
	All terms are flat over \(P_{\rm lim}\).
	Let \(p_C\) and \(p_X\) be the projections of \(C_0\times P_{\rm lim}\) and \(X\times P_{\rm lim}\) to \(P_{\rm lim}\), respectively.
	Since \(\nu\times1\) is finite, the projection formula gives \(Rp_{C*}((\nu\times1)_*\mathscr G\otimes p_C^*\mathscr N)\simeq Rp_{X*}(\mathscr G\otimes p_X^*\mathscr N)\) for every coherent sheaf \(\mathscr N\) on \(P_{\rm lim}\).
	Hence \((\nu\times1)_*\mathscr G\) and \(\mathscr G\) have the same determinant of cohomology. The two end terms also have the same determinant of cohomology, since both have direct image \(\mathscr L\) and no higher direct images.
	Thus base change and multiplicativity give
	\[
		\Xi_{\rm lim}\simeq\mathcal D(\mathscr F_0)\simeq\mathcal D(\mathscr G)\otimes\mathcal D(\mathscr L)^{-1}\simeq\mathcal D(\mathscr G(-R)).
	\]
	The line bundles \((\nu\times1)^*(1\times i_0)^*\mathscr P_{\mathscr C}\) and \((1\times\xi)^*\mathscr P\) on \(X\times P_{\rm lim}\) are trivial along \(\{o_0\}\times P_{\rm lim}\) and \(X\times\{0\}\).
	Over each point \(p\) of \(P_{\rm lim}\), both represent \(\varepsilon(\spmap(p))=\xi(p)\).
	By \cite[III, Thm.~1.7, p.~88]{MilneAV}, the first is the pullback of \(\mathscr P\) by a morphism that agrees with \(\xi\) on points, and hence by \(\xi\), since \(P_{\rm lim}\) is reduced.
	We set \(\mathscr P(T_X-R)=\mathscr P\otimes\pr_1^*\OO_X(T_X-R)\) on \(X\times\Jac(X)\). Thus we have \(\mathscr G(-R)\simeq(1\times\xi)^*\mathscr P(T_X-R)\), and base change along \(\xi\) gives \(\mathcal D(\mathscr G(-R))\simeq\xi^*\mathcal D(\mathscr P(T_X-R))\).
	Since \(\deg(T_X-R)=3=g(X)-1\), the divisor of the determinant section of \(\mathcal D(\mathscr P(T_X-R))\) is the Cartier divisor \(\tau^*\Theta_X\) \cite[v2, Def.~3.1 and following construction, pp.~9--10]{CMK}.
	Here \(\Theta_X\subset\Pic^3(X)\) is the theta divisor, and \(\tau\colon\Jac(X)\to\Pic^3(X)\) is the isomorphism \(y\mapsto\OO_X(T_X-R)\otimes y\).
	Hence we have \(\mathcal D(\mathscr P(T_X-R))\simeq\OO_{\Jac(X)}(\tau^*\Theta_X)\). Since \(\tau^*\Theta_X\) is a translate of the theta divisor of \(\Jac(X)\), this line bundle induces \(\lambda_{\Jac(X)}\) \cite[III, Thm.~6.6 and its proof, p.~105, and p.~108]{MilneAV}.
	Therefore, we obtain
	\[
		\phi_{\Xi_{\rm lim}}=\xi^\vee\lambda_{\Jac(X)}\xi=\xi^*\lambda_{\Jac(X)}.
	\]

	\textit{The polarization.}
	Since \(\mathcal N(P)\) is projective over the regular local ring \(\OO_t\), its dual abelian scheme \(\mathcal N(P)^\vee\) exists and is the N\'eron model of \(P^\vee\) \cite[\S8.4, Thm.~5(a) and proof of Cor.~6, p.~234, and \S1.2, Prop.~8, p.~15]{BLR}.
	The line bundle \(\Xi_{\mathcal N}\) defines a homomorphism \(\phi_{\Xi_{\mathcal N}}\colon\mathcal N(P)\to\mathcal N(P)^\vee\) whose fibers are the homomorphisms induced by the fibers of \(\Xi_{\mathcal N}\).
	Its generic fiber is \(\lambda\). By the N\'eron mapping property, \(\phi_{\Xi_{\mathcal N}}\) is the extension of \(\lambda\), and its special fiber gives
	\[
		\lambda_{\rm lim}=\phi_{\Xi_{\rm lim}}=\xi^*\lambda_{\Jac(X)}.
	\]

	\textit{Integral homology and equivariance.}
	Since \(\xi\) is an isogeny of degree three, \(\xi_*\) maps \(H_1(P_{\rm lim},\ZZ)\) isomorphically onto a sublattice of index three in \(H_1(\Jac(X),\ZZ)=H_1(X,\ZZ)\).
	By the last display, the alternating form of \(\lambda_{\rm lim}\) is the restriction of that of \(\lambda_{\Jac(X)}\), which is the intersection form.
	By Lemma~\ref{lem:neron-kernel}, we have \(\spmap\circ\rho_{\rm lim}=\sigma_0^*\circ\spmap\), and \(\sigma_0^*\) is the pullback by the automorphism \(\sigma_0\) of \(C_0\) induced by \(\sigma\).
	Since \(\nu\circ\sigma_X=\sigma_0\circ\nu\), we have \(\varepsilon\circ\sigma_0^*=\sigma_X^*\circ\varepsilon\) on \(\ker\Nm_0\), and we obtain
	\[
		\xi\circ\rho_{\rm lim}=\sigma_X^*\circ\xi .
	\]
	Since \(\lambda_{\Jac(X)}\) is symmetric, we obtain \(\varepsilon=\lambda_{\Jac(X)}^{-1}\pi_X^\vee\bar\varepsilon^\vee\) by dualizing the identity \(\varepsilon^\vee\lambda_{\Jac(X)}=\bar\varepsilon\,\pi_X\) of the step on the dual of \(\varepsilon\).
	Hence the composite of the isomorphism \(\bar\varepsilon^\vee\spmap\colon P_{\rm lim}\to(\Jac(X)/\langle[R-S]\rangle)^\vee\) with \(\lambda_{\Jac(X)}^{-1}\pi_X^\vee\) is \(\xi\), and \(\bar\varepsilon^\vee\spmap\) is the isomorphism in the lemma.
\end{proof}

\begin{proposition}\label{prop:boundary}
	Exactly one stratum \(B_{\rm ram}\) with one node of the base has an image of dimension three in \(\AAp\). On this stratum, the base is irreducible and the cover is totally ramified over the node. The image of this stratum under \(\overline{\PPm}\) is dense in \(D_9\).
\end{proposition}
\begin{proof}
	The stratum \(B_{\rm ram}\) is the stratum in the last row of Table~\ref{tab:one-node}. By Lemma~\ref{lem:boundary-types}, every other stratum in the table has an image of dimension at most two in the Baily--Borel compactification \(\AAp^*\). By Lemma~\ref{lem:ramified-node}, every pair of points \(R\) and \(S\) of a cover \(X\) over branch points with different exponents can be glued and smoothed equivariantly. By Lemma~\ref{lem:nodal-isogeny}, the limit of the Prym varieties is the domain of the dual \(\pi_{RS}\) of \(\Jac(X)\to\Jac(X)/\langle[R-S]\rangle\), with the pullback of the principal polarization and the induced automorphism. Hence the image itself consists of the triples \((\dom\pi_{RS},\pi_{RS}^*\lambda_{\Jac(X)},\rho_{\rm lim})\) as \((X,R,S)\) varies. Its closure in \(\AAp\) is \(D_9\) by Definition~\ref{def:divisor-nine}.

	By Lemma~\ref{lem:ramified-node}, the covers \(X\) with a choice of \(R\) and \(S\) form an irreducible family of dimension three. We fix a point \((P,\lambda,\rho)\) in the image. Since the polarization is pulled back from \(\Jac(X)\), the kernel of the isogeny is a line \(K_0\) in \(K=\ker\lambda\simeq\FF_3^2\), which leaves \(\#\PP^1(\FF_3)=4\) candidates. For the quotient map \(\varphi_0\colon P\to P/K_0\), there is at most one principal polarization \(\lambda_0\) on \(P/K_0\) with \(\varphi_0^\vee\lambda_0\varphi_0=\lambda\), since \(\varphi_0\) and \(\varphi_0^\vee\) are invertible in \(\Hom\otimes\mathbb Q\).
	The classical Torelli theorem \cite[Thm.~12.1, p.~202]{MilneJV} then determines \(X\). Since \(\Aut(X)\) is finite with \(\#\Aut(X)\le84(g(X)-1)=252\) by the Hurwitz bound, there are finitely many choices of the deck generator and of the points \(R\) and \(S\). Thus the fibers of the map from this family to \(\AAp\) are finite. The closure \(D_9\) of the image of this irreducible family in \(\AAp\) is irreducible, and the finiteness of the fibers gives
	\[
		\dim D_9=\dim B_{\rm ram}=3 .
	\]
\end{proof}

\begin{theorem}\label{th:main-body}
	The Prym map induces an isomorphism of complex algebraic varieties
	\[
		\HH \ \simeq\ \AAp- D_9 .
	\]
	The divisor \(D_9\) is irreducible. Its closure in the Baily--Borel compactification \(\AAp^*\) is \(\AAp^*-\PPm(\HH)\).
\end{theorem}
\begin{proof}
	By Theorem~\ref{th:open}, \(\PPm(\HH)\) is open in \(\AAp\), which is open in \(\AAp^*\), and hence the complement \(\AAp^*-\PPm(\HH)\) is closed in \(\AAp^*\).
	By Proposition~\ref{prop:extended-prym-map}, this complement is the image of \(\overline{\HH}-\HH\) under \(\overline{\PPm}\).
	It therefore contains the image of the stratum \(B_{\rm ram}\).
	By Proposition~\ref{prop:boundary}, this image is dense in \(D_9\), and hence the complement contains the closure \(\overline D_9\) of \(D_9\) in \(\AAp^*\).
	By Proposition~\ref{prop:boundary} and Lemma~\ref{lem:ramified-node}, \(D_9\) is the closure of the image of an irreducible family, and hence \(D_9\) and \(\overline D_9\) are irreducible.
	Conversely, let \(Z\) be an irreducible component of \(\AAp^*-\PPm(\HH)\).
	By Lemma~\ref{lem:affine}, \(Z\) has codimension one in the fourfold \(\AAp^*\).
	A stable graph of genus one with four markings has at most \(3g-3+n=4\) edges, and each edge has at most three lifts and only three possible monodromy exponents.
	Thus \(\overline{\HH}-\HH\) has a finite stratification \(\bigcup_j\Sigma_j\) according to the map between the dual graphs of the cover and the base, the genera of the components, the marked points and the inertia groups at the nodes.
	Since \(\overline{\HH}\) is finite over \(\overline M_{1,4}/Q\) and each node of the base gives one smoothing parameter, a stratum has dimension at most two when the base has at least two nodes.
	By irreducibility, \(Z\) is contained in the closure of \(\overline{\PPm}(\Sigma_j)\) for some \(j\), and hence \(3=\dim Z\le\dim\overline{\PPm}(\Sigma_j)\le\dim\Sigma_j\).
	Thus the base curves in \(\Sigma_j\) have exactly one node, and Lemma~\ref{lem:boundary-types} shows that \(\Sigma_j\subseteq B_{\rm ram}\).
	Hence \(Z\subseteq\overline D_9\), and the irreducibility of \(\overline D_9\) gives \(Z=\overline D_9\).
	Thus we have \(\AAp^*-\PPm(\HH)=\overline D_9\).
	Since \(D_9\) is closed in \(\AAp\) and \(\PPm(\HH)\subset\AAp\), we have \(\AAp-\PPm(\HH)=\overline D_9\cap\AAp=D_9\).
	Since \(\PPm\) is an open immersion by Theorem~\ref{th:open}, this yields the assertion.
\end{proof}

\begin{definition}
	In the component with ordered exponents \((1,1,2,2)\) of the stack of balanced admissible \(\ZZ/3\)-covers in this section, let \(\mathscr H_{\rm ord}\) be the open substack of covers with smooth covering curve and smooth base curve. The element \(1\in\ZZ/3\) specifies \(\sigma\). The two factors of \(\mathrm{Sym}_2\times\mathrm{Sym}_2\) permute the markings in \(D_1\) and \(D_2\), respectively. The stack of covers with these orderings forgotten is
	\[
		\mathscr H=[\mathscr H_{\rm ord}/(\mathrm{Sym}_2\times\mathrm{Sym}_2)] .
	\]
\end{definition}
For \(x\in\mathscr H(\CC)\), we take the fundamental group \(\pi_1(\mathscr H^{\rm an},x)\) of the underlying topological stack. Its elements are based homotopy classes of maps \((S^1,1)\to(\mathscr H^{\rm an},x)\), with an identification at the base point \cite[\S2.1, pp.~603--604, and Rem.~2.11, p.~607]{ES}.

\begin{corollary}\label{cor:prym-monodromy}
	Let \(x\in\mathscr H(\CC)\), and let \(H_1(P_x,\ZZ)\simeq\Lambda\) be a marking carrying the polarization pairing to \(e\) and \(\rho_*\) to multiplication by \(\omega\). The monodromy on this lattice is surjective:
	\[
		\mu_{\mathrm{mon}}\colon \pi_1(\mathscr H^{\mathrm{an}},x)\longrightarrow\mathrm U(H,\ZZ[\omega])=\Gamma .
	\]
	The induced action on \(I_{2,2}\) has image \(\Gamma/\mu_6\), where \(\mu_6=\ZZ[\omega]^\times\) acts by scalars on \(\Lambda\).
\end{corollary}
\begin{proof}
	As in Section~\ref{sec:spaces}, we have \(\rho_*=r\) on \(H_1(P,\ZZ)\subset H_1(C,\ZZ)\). Parallel transport and the isomorphisms of covers in Section~\ref{sec:spaces} preserve the polarization pairing and intertwine \(r\). In the chosen marking, the identities of that section give
	\[
		h=e(\,\cdot\,,r\,\cdot\,)+(1+\omega)e,\qquad
		e=2\Im h/\sqrt3 ,
	\]
	and hence an integral automorphism preserves \(e\) and \(r\) if and only if it is a \(\ZZ[\omega]\)-linear isometry of \(h\). Hence
	\[
		\Aut(\Lambda,e,r)=\Gamma,\qquad \Image\mu_{\mathrm{mon}}\subseteq\Gamma.
	\]

	An invertible matrix fixing every plane in \(\CC^4\) fixes every line, since each line is the intersection of two planes. Hence the kernel of the action of \(\mathrm{GL}_4(\CC)\) on \(\Gr(2,\CC^4)\) consists of the scalar matrices. An element fixing every point of \(I_{2,2}\) fixes every point of the connected Grassmannian \(\Gr(2,\CC^4)\) by the identity theorem, since the negative planes form an open set. Therefore, the kernel of the action of \(\Gamma\) on \(I_{2,2}\) is
	\[
		\Gamma\cap(\mathrm U(1)I)=\ZZ[\omega]^\times I=\mu_6 I.
	\]
	We set \(\mathrm P\Gamma=\Gamma/\mu_6\).

	For the holomorphic quotient map \(\pi_\Gamma\colon I_{2,2}\to\AAp\), we set
	\[
		I^\circ=I_{2,2}-\left(\pi_\Gamma^{-1}(D_9)\ \cup\
		\bigcup_{1\ne g\in\mathrm P\Gamma}\Fix(g)\right).
	\]
	For \(1\ne g\in\mathrm P\Gamma\), the fixed locus \(\Fix(g)\) of \(g\) in \(I_{2,2}\) is a proper analytic subset since the action of \(\mathrm P\Gamma\) is faithful, and so is \(\pi_\Gamma^{-1}(D_9)\) since \(\pi_\Gamma\) is surjective and \(D_9\ne\AAp\). The union is locally finite by proper discontinuity (Section~\ref{sec:spaces}). Since the negative planes form a matrix ball in \(\CC^4\) \cite[Ch.~2, \S2.3, Thm.~3.1, p.~76]{Neretin} and a locally finite union of proper analytic subsets has real codimension at least two, the complement \(I^\circ\) is open, dense and path-connected. It is a union of fibers of \(\pi_\Gamma\), since conjugation permutes the fixed loci, and \(\mathrm P\Gamma\) acts on it freely and properly discontinuously. Hence \(\pi_\Gamma\) restricts to a normal covering of \(\pi_\Gamma(I^\circ)\) with deck group \(\mathrm P\Gamma\) \cite[Prop.~1.40(a)--(b), p.~72]{Hatcher}.

	For a smooth separated Deligne--Mumford stack of finite type over \(\CC\), passage to the analytic and underlying topological stacks commutes with formation of the coarse space \cite[\S2.3, pp.~606--607]{ES}. This applies to \(\mathscr H\), whose coarse space is \(\HH\), as shown earlier in this section. Let \(c_{\HH}\colon \mathscr H^{\rm an}\to\HH^{\rm an}\simeq\AAp- D_9\) be the map to the coarse space, where the isomorphism is given by Theorem~\ref{th:main}. The open substack \(\mathscr U=c_{\HH}^{-1}(\pi_\Gamma(I^\circ))\) has the connected coarse space \(\pi_\Gamma(I^\circ)\) \cite[\S2.1, p.~603]{ES}. The stacks \(\mathscr H^{\rm an}\) and \(\mathscr U\) are path-connected, since their path components have open inverse images in their atlases by complex manifolds and hence give disjoint open subsets of their connected coarse spaces. We take \(x\in\mathscr U\) for now. The atlas of \(\mathscr U\) is locally path-connected, as required by \cite[Def.~3.2, p.~1344]{Noohi}, and the manifold \(\pi_\Gamma(I^\circ)\) is semilocally simply connected. Hence \cite[Cor.~8.2, p.~1359]{Noohi} gives the surjection
	\[
		c_{\HH*}\colon\pi_1(\mathscr U,x)\twoheadrightarrow\pi_1(\pi_\Gamma(I^\circ),c_{\HH}(x)).
	\]

	For \(y\in\mathscr U\), a marking \(m\colon H_1(P_y,\ZZ)\to\Lambda\) sends the subspace of dimension two that gives the period of \(P_y\) as in Section~\ref{sec:spaces} to a point \(W_m\) of \(I_{2,2}\), and we have \(W_{gm}=gW_m\) for \(g\in\Gamma\). Since the stabilizer in \(\Gamma\) of a point of \(I^\circ\) is \(\mu_6\), the markings modulo \(\mu_6\) correspond bijectively to the points of \(\pi_\Gamma^{-1}(c_{\HH}(y))\).
	Isomorphisms of covers preserve \(H_1(P_y,\ZZ)\) and its Hodge structure. Hence, under this correspondence, transport of markings modulo \(\mu_6\) along paths in \(\mathscr U\) is path lifting in the normal covering \(I^\circ\to\pi_\Gamma(I^\circ)\) along their images.
	For a loop \(\ell\) based at \(x\), let \(T_\ell\) be the transport along \(\ell\) followed by the identification of the final fiber with the initial fiber. Then \(\mu_{\mathrm{mon}}([\ell])=m_xT_\ell m_x^{-1}\), which is also denoted by \(\mu_{\mathrm{mon}}(\ell)\), is a homomorphism when the concatenation \(\ell_2\ell_1\) traverses \(\ell_1\) first. The lift of \(c_{\HH}\circ\ell\) starting at \(W_{m_x}\) ends at \(\mu_{\mathrm{mon}}(\ell)^{-1}W_{m_x}\).
	Since \(I^\circ\) is path-connected, every \(gW_{m_x}\) with \(g\in\Gamma\) is the endpoint of the lift of some loop at \(c_{\HH}(x)\). By the surjectivity of \(c_{\HH*}\), this loop is homotopic to \(c_{\HH}\circ\ell\) for a loop \(\ell\) in \(\mathscr U\) at \(x\). The lifts of these two loops starting at \(W_{m_x}\) have the same endpoint, and hence \(g\in\mu_{\mathrm{mon}}(\ell)^{-1}\mu_6\). Thus we have \((\Image\mu_{\mathrm{mon}})\mu_6=\Gamma\).

	For a point \(y\) of a topological stack, the inertia homomorphism sends \(\varsigma\in\Aut(y)\) to the constant path with endpoint identifications \(1\) and \(\varsigma\) \cite[\S7.2, p.~1355, and proof of Thm.~9.1, p.~1362]{Noohi}. Since transport along the constant path is the identity, in a marking \(m_y\) our convention gives
	\[
		\mu_{\mathrm{mon}}(\ell_\varsigma)=m_y\varsigma_*m_y^{-1},
	\]
	where \(\ell_\varsigma\) is this loop. On classes of divisors of degree zero, \(\varsigma_*\) sends the class of each divisor to the class of its image under \(\varsigma\), and \(\varsigma_*\) preserves \(H_1(P_y,\ZZ)\). For \(\varsigma=\sigma^{-1}\), the map \(\varsigma_*\) is \(r\). Thus, as \(\varsigma\) runs through the deck group, the matrices \(\mu_{\mathrm{mon}}(\ell_\varsigma)\) run through \(m_y\langle r\rangle m_y^{-1}=\langle\omega I\rangle\). To show \(-I\in\Image\mu_{\mathrm{mon}}\), we choose four distinct points \(u\), \(-u\), \(v\) and \(-v\) on an elliptic curve \(E\) and set
	\[
		D_1=[u]+[-u]\sim[v]+[-v]=D_2,\qquad L=\OO_E(D_2).
	\]
	Then we have \(L^3\simeq\OO_E(D_1+2D_2)\) and \(a=0\). By Lemma~\ref{lem:hyperelliptic-involution}, \(\iota\) lifts \(\iota_E\) and commutes with \(\sigma\), and \(\iota_E\) preserves both branch divisors. Since \(L=\OO_E(D_2)\), we have \(\iota_E^*L\simeq L\). Thus the pair \((\iota,\iota_E)\) is an automorphism of the corresponding object of \(\mathscr H\). The action of this pair on \(P\) is \([-1]_P\). Hence, for the automorphism \(\varsigma\) given by this pair, the loop \(\ell_\varsigma\) acts by \(-I\). Since \(\omega I\) and \(-I\) are central, the change of base point along a path conjugates these two values of \(\mu_{\mathrm{mon}}\) without changing them. Consequently, we have
	\[
		\mu_6=\langle\omega I,-I\rangle\subseteq\Image\mu_{\mathrm{mon}},\qquad
		\Image\mu_{\mathrm{mon}}=(\Image\mu_{\mathrm{mon}})\mu_6=\Gamma .
	\]
	For any \(x'\in\mathscr H^{\rm an}\) with a marking of \(H_1(P_{x'},\ZZ)\), we transport this marking along a path \(\gamma\colon x'\to x\). Then \(\mu_{\mathrm{mon},x'}([\ell])=\mu_{\mathrm{mon},x}([\gamma\ell\gamma^{-1}])\) for loops at \(x'\), and change of base point is an isomorphism. Hence we have \(\Image\mu_{\mathrm{mon},x'}=\Gamma\).
	The loop associated with \(\sigma^{-1}\) acts by \(r\ne 1\) on \(H_1(P_x,\ZZ)\) and maps to a constant loop on \(\HH\). Hence the integral local system does not descend to \(\HH\).
\end{proof}

\section*{Funding}
The author was supported by JST SPRING, Grant Number JPMJSP2119.

\end{document}